\documentclass[notitlepage,11pt,reqno]{amsart}
\usepackage[foot]{amsaddr}
\usepackage{amssymb,nicefrac,bm,upgreek,mathtools,verbatim}
\usepackage[final]{hyperref}
\usepackage[mathscr]{eucal}
\IfFileExists{dsfont.sty}{\usepackage{dsfont}}{\let\mathds\mathbb}
\IfFileExists{ulem.sty}{\usepackage[normalem]{ulem}}{}
\usepackage{amsopn}

\usepackage[margin=1in]{geometry}
\allowdisplaybreaks

\newcommand{\stkout}[1]{\ifmmode\text{\sout{\ensuremath{#1}}}\else\sout{#1}\fi}

\newtheorem{lemma}{Lemma}[section]
\newtheorem{theorem}{Theorem}[section]
\newtheorem{prop}{Proposition}[section]
\newtheorem{corollary}{Corollary}[section]

\newtheorem{claim}{Claim}[section]
\theoremstyle{definition}
\newtheorem{defn}{Definition}[section]

\newtheorem{example}{Example}[section]

\theoremstyle{remark}
\newtheorem{remark}{Remark}[section]
\numberwithin{equation}{section}
\numberwithin{theorem}{section}
\numberwithin{equation}{section}

\hypersetup{
	colorlinks=true,
	citecolor=mblue,
	linkcolor=mblue,
	urlcolor = mblue,
	anchorcolor = blue,
	frenchlinks=false,
	pdfborder={0 0 0},
	naturalnames=false,
	hypertexnames=false,
	breaklinks}

\IfFileExists{amsrefs.sty}{\usepackage[abbrev,msc-links,nobysame]{amsrefs}}{}
\usepackage[capitalize,nameinlink]{cleveref}

\crefname{section}{Section}{Sections}
\crefname{subsection}{Subsection}{Subsections}
\crefname{condition}{Condition}{Conditions}
\crefname{hypothesis}{Hypothesis}{Conditions}
\crefname{assumption}{Assumption}{Assumptions}
\crefname{lemma}{Lemma}{Lemmas}
\crefname{fact}{Fact}{Facts}
\crefname{corollary}{Corollary}{Corollaries}
\crefname{theorem}{Theorem}{Theorems}
\crefname{claim}{Claim}{Claims}

\Crefname{figure}{Figure}{Figures}

\crefformat{equation}{\textup{#2(#1)#3}}
\crefrangeformat{equation}{\textup{#3(#1)#4--#5(#2)#6}}
\crefmultiformat{equation}{\textup{#2(#1)#3}}{ and \textup{#2(#1)#3}}
{, \textup{#2(#1)#3}}{, and \textup{#2(#1)#3}}
\crefrangemultiformat{equation}{\textup{#3(#1)#4--#5(#2)#6}}%
{ and \textup{#3(#1)#4--#5(#2)#6}}{, \textup{#3(#1)#4--#5(#2)#6}}%
{, and \textup{#3(#1)#4--#5(#2)#6}}

\Crefformat{equation}{#2Equation~\textup{(#1)}#3}
\Crefrangeformat{equation}{Equations~\textup{#3(#1)#4--#5(#2)#6}}
\Crefmultiformat{equation}{Equations~\textup{#2(#1)#3}}{ and \textup{#2(#1)#3}}
{, \textup{#2(#1)#3}}{, and \textup{#2(#1)#3}}
\Crefrangemultiformat{equation}{Equations~\textup{#3(#1)#4--#5(#2)#6}}%
{ and \textup{#3(#1)#4--#5(#2)#6}}{, \textup{#3(#1)#4--#5(#2)#6}}%
{, and \textup{#3(#1)#4--#5(#2)#6}}

\crefdefaultlabelformat{#2\textup{#1}#3}
\newcommand{\vertiii}[1]{{\left\vert\kern-0.25ex\left\vert\kern-0.25ex\left\vert #1
		\right\vert\kern-0.25ex\right\vert\kern-0.25ex\right\vert}}

\newcommand{\N}{\mathds{N}}

\newcommand{\Q}{\mathbb Q}
\newcommand{\R}{\mathbb R}

\newcommand{\abs}[1]{\lvert#1\rvert}
\newcommand{\norm}[1]{\lVert#1\rVert}

\usepackage{color}
\definecolor{dmagenta}{rgb}{.4,.1,.5}
\definecolor{dblue}{rgb}{.0,.0,.5}
\definecolor{mblue}{rgb}{.0,.0,.55}
\definecolor{ddblue}{rgb}{.0,.0,.4}
\definecolor{dred}{rgb}{.7,.0,.0}
\definecolor{dgreen}{rgb}{.0,.5,.0}
\definecolor{Eeom}{rgb}{.0,.0,.5}

\newif\ifmarkrepairs
\markrepairsfalse
\makeatletter
\DeclareRobustCommand{\rev}[1]{{\ifmarkrepairs\color{dred}\def\@linkcolor{dred}\def\@citecolor{dred}\fi#1}}
\makeatother
\begin{document}
	\title[ Limits of pseudometric spaces]
	{ Limits of pseudometric spaces: preservation of properties and applications to Hausdorff stability}
	
	\author[Savvas Andronicou]{Savvas Andronicou$^*$ $^\dag$}
	\address{$^*$University of Cyprus, Department of Mathematics \& Statistics, P.O. Box 20537,
		Nicosia, CY- 1678 CYPRUS}
	\email{andronikou.savvas@ucy.ac.cy}
	
	\author[Emmanouil Milakis]{Emmanouil Milakis$^*$}
	\email{emilakis@ucy.ac.cy}
	\thanks{$^\dag${Corresponding author}}
	
	
	
	\begin{abstract}
\rev{Let $d_s$ be a family of pseudometrics on a set $X$, indexed by $s\in(0,s_0)$, where $0<s_0\leq\infty$, and let $d_s$ converge pointwise or uniformly to $\tilde d$ on $X\times X$ as $s\to0^+$. We give sufficient conditions for properties of the family to pass to $(X,\tilde d)$. These conditions concern convergence of sequences, closure, accumulation, interior, boundary and isolated points of a subset of $X$, continuity of functions, density, separability, completeness, compactness, connectedness and path-connectedness. We then establish conditions under which density, separability and compactness pass to a Hausdorff limit of sets.}

		%
	\end{abstract}
\maketitle
	\section{Introduction}
	In recent decades, the study of limits of metric structures has emerged as a fundamental theme in analysis and geometry, driven by the need to understand when properties such as convergence, continuity, or compactness are preserved under perturbations of the distance function. While the classical theory of Gromov–Hausdorff convergence provides a robust framework for comparing distinct metric spaces \rev{\cite{alattar2024,gromov1981}}, a more elementary yet equally pertinent question arises when a single set \(X\) is endowed with a family of pseudometrics \((d_s)_{s\in S}\) \rev{converging pointwise or uniformly} to a limit \(\tilde{d}\). In this article, we establish sufficient conditions ensuring that topological and metric notions — ranging from convergence of sequences and topological properties of subsets (limit points, accumulation points, interior, boundary, and isolated points) to continuity of functions, density, separability, completeness, compactness, connectedness, and path-connectedness — survive this passage to the limit. These results form the core theoretical foundation of our work.
	
	As a natural application of the aforementioned theory, we then turn our attention to stability problems involving Hausdorff convergence of sets. Specifically, we develop within the framework of a fixed metric space \( (X,\rho) \) some stability results on several properties, such as \(\rho\)-{\em density}, \(\rho\)-{\em separability}, \(\rho\)-{\em total boundedness}, \(\rho\)-{\em completeness}, \(\rho\)-{\em compactness} and \(\rho\)-{\em nowhere-density}, under the Hausdorff \(d_H^{\left(\rho \right) }\)-convergence of a sequence of sets \( (D_n)_{n\in\mathbb{N}}\subset \mathcal{K}_{\rho}(X) \) to a set \( D_0\in\mathcal{K}_{\rho}(X) \). To be precise, the Hausdorff convergence is with respect to the induced \emph{Hausdorff} pseudometric \( d_H^{\left( \rho\right) }:\mathcal{K}_{\rho}(X)\times\mathcal{K}_{\rho}(X)\to\mathbb{R} \), where \( \mathcal{K}_{\rho}(X) \) is the collection of non-empty, bounded subsets of \( (X,\rho) \) (see Definition \ref{def_hausdorff}). In particular, we prove that \rev{these properties} can be transferred to the \(d_H^{\left(\rho \right) }\)-limit set \( D_0 \) \rev{when} the sequence \( (D_n)_{n\in\mathbb{N}} \) satisfies suitable sufficient conditions.
	
	Finally, we study how the previous stability results with respect to a fixed induced pseudometric space \(\left(\mathcal{K}_{\rho}(X),d_H^{\left( \rho\right) } \right) \), can be incorporated into the convergence theory of pseudometric spaces developed in the initial section of the article, providing answers to the following questions:
	\begin{itemize}
		\item [(i)] Are there any sufficient conditions on the sequence \((D_n)_{n\in\mathbb{N}}\) that guarantee that the \(d_H^{\left( d_{s^*}\right) }\)-limit set \(D_0\) \rev{will be a }\(\tilde{d}\)-dense subset of \(X\)?
		\item [(ii)]  Are there any sufficient conditions on the sequence \((D_n)_{n\in\mathbb{N}}\) that guarantee that the \(d_H^{\left( d_{s^*}\right) }\)-limit set \(D_0\) \rev{will be a }\(\tilde{d}\)-compact subset of \(X\)?
		\item [(iii)] Are there any sufficient conditions on the sequence \((D_n)_{n\in\mathbb{N}}\) that guarantee that the \(d_H^{\left( d_{s^*}\right) }\)-limit set \(D_0\) \rev{will be a }\(\tilde{d}\)-separable subset of \(X\)?
	\end{itemize}
	
\rev{Gromov--Hausdorff convergence compares spaces up to isometry. The stability questions studied in \cite{alattar2024} concern compact finite-dimensional Alexandrov spaces. In variational analysis, convergence of epigraphs, level sets and solution sets enters related stability questions \cite{beer1992,karuna2019,larrouy2025}. Here the underlying set is fixed, the distances vary, and the sets $D_n$ converge in a specified Hausdorff pseudometric. We seek hypotheses on these distances and sets which ensure that individual properties pass to the limit.}
\rev{In particular, Karuna and Lalitha \cite{karuna2019} study external and internal stability of solution sets via Painlev\'e--Kuratowski convergence under assumptions on the objectives. The comparisons below concern density, compactness and separability of subsets under a fixed Hausdorff pseudometric and the passage to the limiting metric on the same ambient set.}
	
The motivation of this work comes from a free boundary problem in hybrid geometry that involves fully nonlinear degenerate elliptic obstacle problems in formulations similar to steady-state optimal switching problems. The mathematical formulation of systems of fully nonlinear degenerate elliptic obstacle problems with Dirichlet boundary conditions provides a powerful toolbox for analyzing complex engineering, financial, and biological systems where continuous spatial evolution intersects with discrete decision-making. This hybrid architecture natively models optimal switching problems on bounded domains, where a system evolves continuously within a given state under a specific trajectory cost but can choose to \rev{switch} to a different operating regime, such as switching industrial production modes, altering a robot's mechanical configuration, or rebalancing an asset portfolio, by paying a fixed switching penalty.  \rev{The resulting stability question concerns both the switching geometry and its path-connected components. Applying the results below requires convergence of the induced distances and the hypotheses of the transfer theorem for the particular property under consideration.}

	\section*{Motivation}

In  \cite{AM1},  we studied the existence and uniqueness of viscosity solutions for systems of second-order, fully nonlinear, degenerate elliptic obstacle problems subject to Dirichlet boundary conditions. The core problem involves a system of variational-type inequalities with interconnected obstacles, formulated for a bounded domain $\Omega \subset \mathbb{R}^n$, \rev{$\Omega_L:=(0,L)\times\Omega$ with $L>0$}, and $i \in \{1, 2, ..., m\}$ as $$\min \left\{ F(y, x, u_i(y, x), \rev{D_xu_i(y,x),D_x^2u_i(y,x)}), u_i(y, x) - \max_{j \neq i} [u_j(y, x) - c_{ij}(y, x)] \right\} = 0.$$ This system is subject to \rev{the prescribed values on the face $y=0$ and on the lateral boundary, namely} $u_i(0, x) = g_i(x)$ for $x \in \bar{\Omega}$ and $u_i(y, x) = f_i(y, x)$ for $(y, x) \in (0, L) \times \partial\Omega$, where $F$ denotes a general second-order fully nonlinear or quasilinear partial differential operator, and $c_{ij}$ represents the switching costs between states. Mathematically, this specific structure arises directly from the theory of optimal switching problems on bounded domains, such as modeling an industrial production facility that dynamically splits its operations across $m$ different modes. More precisely, in \cite{AM1} we established comparison principles under specific structural assumptions on the operator $F$ and the switching cost functions $c_{ij}$ to guarantee uniqueness and then we proved the existence of a viscosity solution using a Perron-type method by constructing appropriate upper and lower barrier functions.

\rev{We describe a possible connection between limits of pseudometrics, optimal switching systems and free boundary problems. The switching regions determine which transitions are admissible. A choice of running and switching costs then assigns a length to each admissible path. To apply the abstract results, we must identify a common state space on which the resulting distances are finite and symmetric, prove their convergence, and check the hypotheses for the property under study.}

Let $\Omega \subset \mathbb{R}^n$ be a bounded domain and let $I=\{1,\dots,m\}$ denote the set of operating modes. For each parameter $s\in(0,s_0)$, consider a family of fully nonlinear degenerate elliptic operators
\[
\rev{F_i^{(s)}(x,r,p,M)},
\]
together with switching costs
\[
c_{ij}^{(s)}:\overline{\Omega}\to[0,\infty)
\]
and study the system
\[
\min\left\{
F_i^{(s)}[u_i^{(s)}],
u_i^{(s)}-\max_{j\neq i}(u_j^{(s)}-c_{ij}^{(s)})
\right\}=0,
\qquad i\in I
\]
\rev{where $u^{(s)}=(u_1^{(s)},\ldots,u_m^{(s)})$ is the vector of value functions} associated with the switching problem. The parameter $s\in(0,s_0)$ \rev{indexes} perturbations, approximations, or environmental noise applied to the system. At a point $x\in\Omega$, the quantity $u_i^{(s)}(x)$ measures the value of remaining in mode $i$. The expression $u_j^{(s)}(x)-c_{ij}^{(s)}(x)$
represents the value of switching from mode $i$ to mode $j$, paying switching cost $c_{ij}^{(s)}(x)$. Consequently, the \rev{obstacle condition}
$u_i^{(s)}(x)
=
u_j^{(s)}(x)-c_{ij}^{(s)}(x)$
means that switching from mode $i$ to mode $j$ is optimal at the point $x$. This observation naturally generates a free boundary structure. For every pair $i\neq j$, define the switching region
\[
\Sigma_{ij}^{(s)}
=
\left\{
x\in\Omega:
u_i^{(s)}(x)
=
u_j^{(s)}(x)-c_{ij}^{(s)}(x)
\right\}
\]
while for the total switching we set
\[
\Sigma^{(s)}
=
\bigcup_{i\neq j}\Sigma_{ij}^{(s)}.
\]
\rev{For mode $i$, the strict continuation region is
\[
 C_i^{(s)}=\{x\in\Omega:u_i^{(s)}(x)>\max_{j\ne i}(u_j^{(s)}(x)-c_{ij}^{(s)}(x))\}.
\]
\rev{Assume that the continuous value functions satisfy the obstacle inequalities pointwise. Then} $C_i^{(s)}=\Omega\setminus\bigcup_{j\ne i}\Sigma_{ij}^{(s)}$. Outside one interface $\Sigma_{ij}^{(s)}$, a switch to another mode may still be optimal. The complement of $\Sigma^{(s)}$ is the region of strict continuation in every mode. The relative boundary $\partial_\Omega\Sigma^{(s)}$}
acts as a free boundary separating regions of optimal continuation from regions of optimal switching. Thus the PDE system itself determines a geometric decomposition of the domain. To interpret this decomposition geometrically, define the hybrid state space
\[
X=\overline{\Omega}\times I
\]
where a point $(x,i)\in X$ represents a spatial location together with an operating mode. The switching problem then induces a geometry on this new hybrid phase space.  A hybrid path connecting $(x,i)$ to $(y,j)$ consists of a finite sequence of absolutely continuous spatial trajectories together with a sequence of operating modes. More precisely, let
\[
0=t_0<t_1<\cdots<t_N=1
\]
be a partition of the interval $[0,1]$. For each $k$, let
\[
\gamma_k:[t_{k-1},t_k]\to\overline{\Omega}
\]
be absolutely continuous, and let
\[
\alpha_k\in I
\]
denote the mode used along that segment. The path begins at $\gamma_1(t_0)=x,$
ends at
$\gamma_N(t_N)=y,$
\rev{has $\alpha_1=i$ and $\alpha_N=j$, and satisfies $\gamma_k(t_k)=\gamma_{k+1}(t_k)=z_k$ for $1\le k<N$. Consecutive segments in the same mode may be merged.} The free boundary appears when one sets up admissible switches. \rev{For $\alpha_k\ne\alpha_{k+1}$, a switch from} $\alpha_k$ to $\alpha_{k+1}$ at a point $z_k$ is declared admissible if and only if
$z_k\in\Sigma_{\alpha_k\alpha_{k+1}}^{(s)},$
therefore the PDE solution determines which jumps between modes are geometrically allowed. The free boundary is no longer merely a set where the obstacle becomes active; it becomes a geometric switching interface governing admissible trajectories in the hybrid space. \rev{Let the running density be continuous, with}
\[
w_s:\overline{\Omega}\times I\to(0,\infty),
\]
and define the cost of a hybrid path $\Gamma$ by
\[
\mathcal{L}_s(\Gamma)
=
\sum_{k=1}^N
\int_{t_{k-1}}^{t_k}
w_s(\gamma_k(r),\alpha_k)
|\gamma_k'(r)|
\,dr
+
\sum_{k=1}^{N-1}
c_{\alpha_k\alpha_{k+1}}^{(s)}(z_k).
\]
The first term measures the geometric cost of spatial motion, while the second term measures the cost of switching between modes. Then it seems natural to define the \rev{switching distance by}
\[
d_s((x,i),(y,j))
=
\inf_{\Gamma}
\mathcal{L}_s(\Gamma),
\]
\rev{where the infimum is taken over admissible finite-cost paths between the indicated states, with $\inf\varnothing=+\infty$. Nonnegativity follows from the assumptions on both costs. The constant path without switches has zero cost. For states $a,b,c$ with $d_s(a,b)$ and $d_s(b,c)$ finite, choose paths with costs less than these infima plus $\varepsilon/2$ each. Concatenate them at $b$ and rescale time linearly on each half of $[0,1]$. A change of variable preserves each length integral, so the concatenated cost is the sum of the two costs. Taking the infimum and letting $\varepsilon\downarrow0$ gives $d_s(a,c)\le d_s(a,b)+d_s(b,c)$. If either term on the right is infinite the inequality still holds in the extended real line.

A reverse path has the same cost when each switch on the path is admissible in reverse and the reverse costs agree. Indeed, reversing the spatial segments preserves their lengths, and reversing the path a second time gives the opposite inequality for the infima. Symmetric costs alone do not ensure reversible switches. At a point of $\Sigma_{ij}^{(s)}\cap\Sigma_{ji}^{(s)}$, adding the two coincidence identities gives $c_{ij}^{(s)}+c_{ji}^{(s)}=0$. With nonnegative costs both terms vanish. For example, with two modes, $u_1=0$, $u_2=1$ and $c_{12}=c_{21}=1$, one has $\Sigma_{12}=\Omega$ and $\Sigma_{21}=\varnothing$. These constant functions satisfy the displayed system for zero operators.

The geometry combines continuous motion with switches on the admissible interfaces. The set of states reachable at finite cost from $(x,i)$ is}
\[
A_s(x,i)
=
\{
(y,j)\in X:
d_s((x,i),(y,j))<\infty
\}.
\]
\rev{Under reversible admissibility with symmetric costs, finite reachability is an equivalence relation. Restricting the distance to one equivalence class gives a finite pseudometric there. A comparison in $s$ requires a common set of states on which these conditions hold for every parameter being compared. If every pair is reachable on $X$, each accessibility class is all of $X$. In the directed model the sets $A_s(x,i)$ describe forward reachability.

Consider convergence of the data on the common spatial domain. For the operators, take local uniform convergence on compact subsets of the domain of $(x,r,p,M)$, where $M$ is the Hessian variable. For the costs, solutions and running densities, suppose the convergence is uniform on their stated spatial domains. In this sense assume that}
$
F_i^{(s)}\to F_i$, $c_{ij}^{(s)}\to c_{ij}$,  $u_i^{(s)}\to u_i$, $w_s\to w$
\rev{as $s\to0^+$. Define the limiting cost and admissible paths using the limiting data. Reversibility and finite accessibility must also hold on the common state space for this limiting construction to yield a finite pseudometric $\tilde d$.}

A natural analytical problem is then the following: under which assumptions does
\[
d_s\xrightarrow{\mathrm{uniform}}\tilde d
\]
on $X\times X$?  A rigorous theory would proceed in several stages. The approach \rev{would consist of} proving stability of viscosity solutions (using comparison principles, compactness arguments, and Perron-type constructions),  convergence of the free boundaries (for instance Hausdorff convergence of the switching regions, stability of coincidence sets, persistence of connected components, and nondegeneracy properties) and finally the "geometric" part of studying  convergence of the switching pseudometrics themselves. This typically requires compactness of admissible paths and recovery sequence constructions analogous to those appearing in variational convergence theories. The main difficulty is that the geometry itself depends on the PDE solution, because admissible jumps are determined by the free boundary. Thus changes in the viscosity solution alter the switching geometry, which in turn changes the family of admissible paths, which finally changes the metric itself. \rev{Establishing these properties of the switching paths and distances remains a separate problem.}
\rev{For example, $g_s\equiv s$ converges uniformly to zero on $\Omega$, although each zero set is empty and the limit zero set is $\Omega$. Thus uniform convergence of the obstacle gaps alone gives no Hausdorff convergence of their coincidence sets.}

\rev{If the common switching distances converge, the results below apply under their respective hypotheses. For example, the connectedness results use monotonicity and equivalence of the approximating pseudometrics. The existence of such a family and the convergence of its accessibility classes for the obstacle system require separate proofs. This is the proposed connection with the viscosity-solution theory of \cite{AM1}.}

	\section*{Pointwise-Uniform limits of pseudometric spaces}
	First we begin with some basic definitions regarding the concept of \emph{pseudometric space} and the notion of \emph{pointwise} and \emph{uniform limit} of pseudometric spaces.
	\begin{defn}[Pseudometric space]
		A \emph{pseudometric space} is a pair $ (X,d) $ where $ X $ is an arbitrary set and $ d:X\times X\to\R $ is a map that satisfies the following axioms
		\begin{itemize}
			\item $\forall x,y\in X,\ d(x,y)\geq 0$
			\item $\forall x\in X,\ d(x,x)=0 $
			\item $ \forall x,y\in X,\ d(x,y)=d(y,x) $
			\item $\forall x,y,z\in X,\ d(x,z)\leq d(x,y)+d(y,z)$
		\end{itemize}
		In this case, the map $ d:X\times X\to\R $ is called a \emph{pseudometric} on  the set $X  $.
	\end{defn}
\rev{Unless otherwise specified, let $S=(0,s_0)$ with $0<s_0\le\infty$. For $0<\tilde s\le s_0$ write $I_{\tilde s}=(0,\tilde s)$. In examples an explicitly stated parameter set governs the whole example, including its endpoints. All limits in $s$ below are taken through $S$ as $s\to0^+$.}
	\begin{defn}[Pointwise convergence of a family of pseudometrics]
		Let $ (X,d_s)_{s\in S} $ be a family of pseudometric spaces and $ \tilde{d}:X\times X\to\R $ be a map. We say that the family $ (d_s)_{s\in S} $ converges \emph{pointwise} to the map $ \tilde{d} $ on $ X\times X $ (we denote this as $ d_s\xrightarrow{\text{pw.}}\tilde{d} $ on $X$) iff \rev{the following holds.}
		\begin{gather}
			\forall\epsilon>0,\forall \left(x,y\right) \in X^2,\exists\delta=\delta\left( \epsilon,\left(x,y \right) \right) >0,\forall s\in (0,\delta)\cap S,\ \abs{d_s(x,y)-\tilde{d}(x,y)}<\epsilon\nonumber.
		\end{gather}
		We say that the family of pseudometrics $(d_s)_{s\in S} $ converges \emph{pointwise} on $X$, iff there exists a map $ \tilde{d}:X\times X\to\R $ such that $d_s\xrightarrow{\text{pw.}}\tilde{d}$ on $X$.
	\end{defn}
	\begin{defn}[Uniform convergence of a family of pseudometrics]
		Let $ (X,d_s)_{s\in S} $ be a family of pseudometric spaces and $ \tilde{d}:X\times X\to\R $ be a map. We say that the family $ (d_s)_{s\in S} $ converges \emph{uniformly} to the map $ \tilde{d} $ on $ X\times X $ (we denote this as $ d_s\xrightarrow{\text{uf.}}\tilde{d} $ on $X$) iff \rev{the following holds.}
		\begin{gather}
			\forall\epsilon>0,\exists\delta=\delta(\epsilon)>0,\forall s\in (0,\delta)\cap S,\forall x,y\in X,\ \abs{d_s(x,y)-\tilde{d}(x,y)}<\epsilon\nonumber.
		\end{gather}
		We say that the family of pseudometrics $(d_s)_{s\in S} $ converges \emph{uniformly} on $X$, iff there exists a map $ \tilde{d}:X\times X\to\R $ such that $d_s\xrightarrow{\text{uf.}}\tilde{d}$ on $X$.
	\end{defn}
	As we can see from the definitions above, the notion of uniform convergence of pseudometrics, is stronger than the notion of pointwise convergence. We move to the next result that \rev{guarantees} that the pointwise (or uniform) limit of pseudometrics on $ X $, is actually a pseudometric on $ X. $
		Next we present two examples of families of pseudometric spaces that converge uniformly.
	\begin{example}
		Let $d:X\times X\to\R$ be any pseudometric. We define the following family of pseudometrics $d_s:X\times X\to\R$ with $d_s(x,y):= s \min\left\lbrace 1, d(x,y) \right\rbrace$. We can easily verify that $d_s\xrightarrow{\text{uf.}}\tilde{d}$ on $X$, where $\tilde{d}$ is identically the zero map, \rev{which is a pseudometric} on $X$.
	\end{example}
	\begin{example}
		Let $\left(\rho_n \right)_{n\in\N} $ be a sequence of pseudometrics on $X$ \rev{bounded above by $1$} (we can take for example $\rho'_n:=\min\left\lbrace 1,\rho_n \right\rbrace $ ). Next we define the family of pseudometrics $\left( d_s\right)_{s\in S},\ S:=(0,1) $ with
		\begin{gather}
			d_s(x,y):=\sum_{n=1}^{\left[ \frac{1}{s}\right] } \frac{1}{2^n}\rho_n(x,y),
		\end{gather}
		where $\left[ \frac{1}{s}\right] $ is the integer part of $\frac{1}{s}$. We see that as $s$ is getting smaller, the $\left[ \frac{1}{s}\right] $ becomes bigger, adding more terms. It is proved that $ d_s\xrightarrow{\text{uf.}}d$ on $X$, where $d:X\times X\to\R$ is defined as 
		\begin{gather}
			d(x,y):=\sum_{n=1}^{+\infty } \frac{1}{2^n}\rho_n(x,y).
		\end{gather}
\rev{Indeed, $0\le d(x,y)-d_s(x,y)\le\sum_{n>\lfloor1/s\rfloor}2^{-n}=2^{-\lfloor1/s\rfloor}$, uniformly in $x,y$.}
		From the theory, we know that the map $d$ is also a pseudometric on $X$.
	\end{example}
	\begin{prop}\label{prop_1}
		Let $ (X,d_s)_{s\in S} $ be a family of pseudometric spaces such that $ d_s\xrightarrow{\text{pw.}}\tilde{d} $ on $ X\times X. $ Then $ (X,\tilde{d}) $ is a pseudometric space.
	\end{prop}
	\begin{proof}
		We prove that the map $ \tilde{d}:X\times X\to\R $ satisfies the \rev{axioms of a pseudometric}.\\
		Let $ x,y,z\in X $. 
		\begin{itemize}
			\item We define the function $ f:S\to\R $ with $ f(s):=d_s(x,y),\ s\in S $. \rev{Since} for every $ s\in S $ the map $ d_s:X\times X\to\R $ \rev{is a pseudometric}, it follows from the axiom of non-negativity, that $ f(s):=d_s(x,y)\geq 0,\ \forall s\in S $. Therefore, it holds that\footnote{A classical result on \rev{real-valued} functions defined on a pseudometric space, is the following:\\
				Let $ (X,d) $ be a pseudometric space, $ u\in\R $,  $ g:A\subset X\to\R $ be a \rev{real-valued} function and $ \rev{x_0\in X} $ be an accumulation point of $ A $ such that the limit $ \lim_{x\to x_0}g(x):=l\in\R\cup\{\pm\infty\} $, (i.e., the lim\rev{there exists} in the extended $ \R $). If for every  $ \delta>0 $ there exists $ x\in B_{d}(x_0,\delta)\cap \left( A\setminus\{x_0\}\right) $ such that, $ g(x)\geq u  $, then $ l\geq u $. }  $\tilde{d}(x,y)=\lim_{s\to 0^+}f(s)\geq 0.$
			\item \rev{We have} 
			\begin{gather}
				\tilde{d}(x,x)=\lim_{s\to 0^+}d_s(x,x)=^{\left( d_s\ \text{pseudometric}\right) }\lim_{s\to 0^+} 0=0\nonumber.
			\end{gather}
			Therefore, $ \tilde{d}(x,x)=0. $
			\item \rev{We have}
			\begin{gather}
				\tilde{d}(x,y)=\lim_{s\to 0^+}d_s(x,y)=^{\left( d_s\ \text{pseudometric}\right) }\lim_{s\to 0^+} d_s(y,x)=\tilde{d}(y,x)\nonumber.
			\end{gather}
			Therefore, $ \rev{\tilde{d}(x,y)}=\tilde{d}(y,x). $
			\item Since for every $ s\in S, $ $ d_s:X\times X\to\R $ \rev{is a pseudometric} on $ X $, it follows that $ d_s(x,z)\leq d_s(x,y)+d_s(y,z).  $ Moreover, since $ d_s\xrightarrow{\text{pw.}}\tilde{d} $ on $ X\times X, $ the limits $ \tilde{d}(x,z)=\lim_{s\to 0^+}d_s(x,z),\\ \tilde{d}(x,y)=\lim_{s\to 0^+}d_s(x,y)$ and $ \tilde{d}(y,z)=\lim_{s\to 0^+}d_s(y,z) $ exist, and we have 
			\begin{gather}
        \begin{aligned}
 \tilde d(x,z)&=\lim_{\rev{s\to0^+}}d_s(x,z)
 \le\lim_{s\to0^+}\bigl(d_s(x,y)+d_s(y,z)\bigr)\\
 &=\lim_{s\to0^+}d_s(x,y)+\lim_{s\to0^+}d_s(y,z)
 =\tilde d(x,y)+\tilde d(y,z).
 \end{aligned}\nonumber
			\end{gather}
		\end{itemize}
		Consequently, the map $ \tilde{d}:X\times X\to\R $ \rev{is a pseudometric} on $ X. $
	\end{proof}
	\begin{remark}
		\rev{Observe that} a pointwise limit of \emph{metrics} \rev{on a given set} $ X $ is not \rev{necessarily} a metric on $ X $. \rev{Indeed,} from Proposition \ref{prop_1}, the map $\tilde{d}$ will be a pseudometric on $X$.  Take for example, $X:=\R$, where we define $d_s(x,y):=s\abs{x-y},\ \forall x,y\in X,\ \forall s\in S$. Then, $d_s\xrightarrow{\text{pw.}}\tilde{d}$ on $X$, where $\tilde{d}$ is identically the zero map, which is not a metric on $X$. \rev{Even uniform convergence of metrics does not imply that} the limit map will be a metric on $X$. For example, we set $X:=\{a,b\}$ \rev{with $a\ne b$}, and set $\rev{d_s(a,b)=d_s(b,a):=s},\ d_s(a,a):=0=:d_s(b,b),\ \forall s\in S:=(0,1).$ We see that in this case, again \rev{the family consists} of \rev{metrics that converge uniformly} to the zero map $\tilde{d}$, which is not a metric on $X$.
	\end{remark}
	
		\begin{prop}\label{prop_uniform_norm}
		Let $ \left( X,\rho_{\norm{\cdot}_s}\right)_{s\in S} $ be a family of metric spaces induced by the norms $\norm{\cdot}_s $ on \rev{a vector space $X$ over $\mathbb F=\R$ or $\mathbb F=\mathbb C$}, such that $ \rho_{\norm{\cdot}_s}\xrightarrow{\text{uf.}}\tilde{d} $ on $ X\times X. $ Then $ (X,\tilde{d}) $ \rev{is a metric space whose metric} $\tilde{d} $ is induced by a norm on $X$.
	\end{prop}
	\begin{proof}
		We define $\norm{\cdot}_{*}:X\to\R$ with
		\begin{gather}
			\norm{x}_{*}:=\tilde{d}\left(x,0 \right):=\lim_{s\to 0^{+}}\norm{x}_s,\ \forall x\in X. 
		\end{gather}
		\begin{claim}\label{norm_proof}
			The map $\norm{\cdot}_{*}:X\to\R$ is a norm on $X$.
		\end{claim}
		\begin{proof}(of Claim \ref{norm_proof})
			We prove that the map $\norm{\cdot}_{*}:X\to\R$ fulfills the axioms of a norm on $X$. 
			\begin{itemize}
				\item[(i)] For all $x\in X$, we obtain $\norm{x}_{*}=\lim_{s\to 0^{+}}\norm{x}_s\geq 0,$ since for all $s\in S$ the maps $\norm{\cdot}_s$ are norms on $X$, therefore, $\norm{x}_s\geq 0,\ \forall s\in S. $ Additionally, if $x=0_X$, \rev{we obtain} that $\norm{0_X}_s=0,\ \forall s\in S$, therefore $\norm{0_X}_{*}=0$.
				\item[(ii)] For all $\rev{\lambda\in\mathbb F}$ and $x\in X$, we obtain
				\begin{gather}
					\norm{\lambda x}_{*}=\lim_{s\to 0^+}\norm{\lambda x}_s\rev{\overset{\mathrm{hom.}}{=}}\lim_{s\to 0^+}\abs{\lambda}\norm{x}_s=\abs{\lambda}\lim_{s\to 0^+}\norm{x}_s=\abs{\lambda}\norm{x}_{*}.
			\end{gather}
				\item[(iii)] For all $x,y\in X,$
				\begin{align}
					\norm{x+y}_{*}=\lim_{s\to 0^+}\norm{x+y}_s&\leq^{\left( \norm{\cdot}_s\ \text{norm}\right) }\lim_{s\to 0^+}\left( \norm{x}_s+\norm{y}_s\right)\nonumber\\ 
					&=\lim_{s\to 0^+}\norm{x}_s+\lim_{s\to 0^+}\norm{y}_s=\norm{x}_{*}+\norm{y}_{*}.
				\end{align}
				\item[(iv)] We prove now that, for all $x\in X$, if $\norm{x}_{*}=0$, then $x=0_X.$ Equivalently, if $x\neq 0_X$, then $\norm{x}_{*}>0.$ Indeed, let $x\neq 0_X$, and we assume that $\norm{x}_{*}=0.$ \rev{Since} $\rho_{\norm{\cdot}_s}\xrightarrow{\text{uf.}}\tilde{d}$ on $X$, it follows that for $\epsilon=1$, there exists $\delta(\epsilon)>0$ such that for all $ s\in \left( 0,\delta\right)\cap S  $ and for all $\tilde{x},y\in X$ the following holds
				\begin{gather}
					\left| \rho_{\norm{\cdot}_{s}}\left(\tilde{x},y \right)-\tilde{d}\left(\tilde{x},y \right)  \right| <1.\nonumber
				\end{gather}
				In particular, for a fixed $s_0\in(0,\delta)\cap S$ and $\tilde{x}:=\lambda x$ with $\lambda\geq\frac{1}{\norm{x}_{s_0}}$ and $y:=0_X$, we obtain,
				\begin{align}
					1>\left| \rho_{\norm{\cdot}_{s_0}}\left(\tilde{x},y \right)-\tilde{d}\left(\tilde{x},y \right) \right| &=\left| \norm{\lambda x}_{s_0}-\tilde{d}\left(\lambda x,0_X \right) \right|  \nonumber\\
					&=\left|\  \abs{\lambda}\ \norm{x}_{s_0}-\norm{\lambda x}_{*}  \right|\nonumber\\
					&=^{(ii)}\left|\ \abs{\lambda}\ \norm{x}_{s_0}-\abs{\lambda}\ \norm{x}_{*}  \right|=^{\left( \norm{x}_{*}=0\right) } \abs{\lambda} \norm{x}_{s_0}.\nonumber
				\end{align}
				Therefore, it holds that $\abs{\lambda}<\frac{1}{\norm{x}_{s_0}}$, which is a contradiction since $\abs{\lambda}=\lambda\geq\frac{1}{\norm{x}_{s_0}}$. Therefore, it is necessary to have \rev{$\norm{x}_{*}>0$ for $x\ne0_X$.}
			\end{itemize}
			From the previous analysis, we conclude that the map $ \norm{\cdot}_{*}:X\to\R$ is a norm on $X$.
		\end{proof}
		Now, we notice that the map $\tilde{d}$ is a metric induced by the norm $\norm{\cdot}_{*}$. Indeed,
		\begin{gather}
			\tilde{d}(x,y)=\lim_{s\to 0^{+}}\norm{x-y}_s=\norm{x-y}_{*},\ \forall x,y\in X.\nonumber
		\end{gather}
	\end{proof}
	\begin{remark}
		If we violate the \rev{assumption} of uniform convergence in Proposition \ref{prop_uniform_norm}, and replace that condition with the weaker condition of pointwise convergence, then it is not generally true that the pseudometric  $ \tilde{d} $ will be induced by a norm on $X$. For example, if we take $X:=\R^2$ and define the family $d_s:X\times X\to\R,\ s\in S:=(0,1)$ as
		\begin{gather}
			\rev{d_s}\left(\left(x_1,x_2 \right) ,\left( y_1,y_2\right)  \right):=\sqrt{\left(x_1-y_1\right)^2+s\left(x_2-y_2 \right)^2   },\nonumber 
		\end{gather}
		we infer that $\left(d_s \right)_{s\in(0,1)} $ is a family of metrics on $X$, (that are induced by the norms $\norm{\left(x_1,x_2 \right)}_s:=\left( x^2_1+s\ x^2_2\right)^{\frac{1}{2}} ,\ \forall x:=\left(x_1,x_2 \right)\in X,\ \forall s \in S,$) which converges pointwise to the map $\tilde{d}:X\times X\to\R,\ \tilde{d}(x,y):=\abs{x_1-y_1}$ which is not induced by a norm on $X$, \rev{and is induced by the seminorm $(x_1,x_2)\mapsto |x_1|$ on $X$}.
	\end{remark}

	 As an application of the Proposition $ \ref{prop_1}$, is the following result which is \rev{related to} the \emph{p-product pseudometric space}.
	\begin{corollary}[Product pseudometric]\label{cor_1}
		Let $ \mathcal{F}:=\left\lbrace \left( X_i,\rho^{(i)}_s\right)_{s\in S} :\ i\in\{1,2,\dots,k\} \right\rbrace  $ be a set of families of pseudometric spaces. We define, for each $ s\in S $ the \emph{p-product pseudometric space} $ \left( \prod_{i=1}^{k}X_i, d^{(s)}_p \right)  $, \rev{where $p\in[1,\infty]$. For $p<\infty$, put}
		\begin{gather}
			d^{(s)}_p:\prod_{i=1}^{k}X_i\times \prod_{i=1}^{k}X_i\to\R\nonumber\ \text{with}\ 
			d^{(s)}_p\left(\left( x_1,x_2,\dots,x_k\right) ,\left(y_1,y_2,\dots,y_k \right)  \right):=\left(\sum^{k}_{i=1}\rho^{(i)}_s\left( x_i,y_i\right)^p  \right)^{\frac{1}{p}}.  
		\end{gather}
		If for every $ i\in\{1,2,\dots,k\} $, we have $ \rho^{(i)}_s\xrightarrow{\text{pw.}}\tilde{\rho}_i $ on $ X_i\times X_i, $ then the pair $ \left( \prod_{i=1}^{k}X_i,\tilde{d}_p \right)  $ is \rev{a pseudometric space, where for finite $p$}
		\begin{gather}
			\tilde{d}_p:\prod_{i=1}^{k}X_i\times\prod_{i=1}^{k}X_i\to\R\nonumber\ \text{with}\
			\tilde{d}_p\left(\left( x_1,x_2,\dots,x_k\right) ,\left(y_1,y_2,\dots,y_k \right)  \right):=\left(\sum^{k}_{i=1}\tilde{\rho}_i\left( x_i,y_i\right)^p  \right)^{\frac{1}{p}}.  
		\end{gather}
\rev{For $p=\infty$ and $x=(x_i)$, $y=(y_i)$, put
\[
 d^{(s)}_\infty(x,y)=\max_{1\le i\le k}\rho_s^{(i)}(x_i,y_i),\qquad
 \tilde d_\infty(x,y)=\max_{1\le i\le k}\tilde\rho_i(x_i,y_i).
\]
The product pseudometrics converge pointwise for all $p\in[1,\infty]$. If the coordinate pseudometrics converge uniformly, the product pseudometrics also converge uniformly.}
	\end{corollary}
	\begin{proof}
		Since for every $ i\in\{1,2,\dots,k\} $, we have $ \rho^{(i)}_s\xrightarrow{\text{pw.}}\tilde{\rho}_i $ on $ X_i\times X_i, $ we can easily conclude that $ d^{(s)}_p\xrightarrow{\text{pw.}}\tilde{d}_p $ on $ \prod_{i=1}^{k}X_i\times\prod_{i=1}^{k}X_i. $ \rev{In particular,} since for every $ s\in S, $ the map $ d^{(s)}_p:\prod_{i=1}^{k}X_i\times\prod_{i=1}^{k}X_i\to\R $ \rev{is a pseudometric}, it follows from Proposition \ref{prop_1}, that $ \tilde{d}_p:\prod_{i=1}^{k}X_i\times\prod_{i=1}^{k}X_i\to\R $ \rev{is a pseudometric} as well.
\rev{If a factor $X_i$ is empty the product is empty and convergence there is immediate. Suppose all factors are nonempty. For finite $p$, the triangle inequality for the product follows by applying the coordinate triangle inequalities and Minkowski's inequality in $\mathbb R^k$. For $p=\infty$, taking maxima in the coordinate inequalities gives
\[
 d^{(s)}_\infty(x,z)\le d^{(s)}_\infty(x,y)+d^{(s)}_\infty(y,z).
\]
Symmetry and the diagonal identity follow coordinatewise. Put $e_i(s)=\sup_{u,v\in X_i}|\rho_s^{(i)}(u,v)-\tilde\rho_i(u,v)|$. Under uniform coordinate convergence these quantities are finite for all sufficiently small $s$ and tend to zero. The reverse triangle inequality for the $\ell^p$ norm gives
\[
 \sup_{x,y}\big|d^{(s)}_p(x,y)-\tilde d_p(x,y)\big|
 \le \left(\sum_{i=1}^k e_i(s)^p\right)^{1/p}\quad(1\le p<\infty).
\]
For $p=\infty$, the bound is $\max_i e_i(s)$, since $|\max_i a_i-\max_i b_i|\le\max_i|a_i-b_i|$. Finiteness of $k$ makes both bounds tend to zero.}
	\end{proof}


	\begin{defn}[Monotone family of pseudometrics]
	Let $ (X,d_s)_{s\in S} $ be a family of pseudometric spaces. We say that the family $\left(d_s \right)_{s\in S} $ is \emph{increasing} (respectively \emph{decreasing}), iff
	\begin{gather}
		\forall x,y\in X,\forall s_1,s_2\in S, s_1<s_2\implies d_{s_1}(x,y)\leq d_{s_2}(x,y)\nonumber\\
		\left( \text{respectively}, \forall x,y\in X,\forall s_1,s_2\in S, s_1<s_2\implies d_{s_1}(x,y)\geq d_{s_2}(x,y)\right). \nonumber
	\end{gather}
	A family of pseudometrics is called \emph{monotone}, \rev{if and only if it is increasing} or decreasing.
	\end{defn}
	We provide two simple examples of monotone families of pseudometrics.
	\begin{example}
		 Let $d:X\times X\to\R$ be a pseudometric. Then, the families $d_s: X\times X\to\R$ with $d_s(x,y):=\frac{1}{s}d(x,y)$ and  $g_s: X\times X\to\R$ with $g_s(x,y):=s\ d(x,y)$ are decreasing and increasing respectively.
	\end{example}
	Moreover, from the above definition and the convergence theory of real-valued functions, we infer that every monotone family of pseudometrics $\left(d_s \right)_{s\in S} $ induces pointwise a function that has a limit in the \rev{nonnegative extended real line $[0,+\infty]$}. \rev{In particular,} for every $x,y\in X$, there exists a \rev{real-valued} function $f_{x,y}:S\to\rev{[0,\infty)}$ with $f_{x,y}(s):=d_s(x,y),\ s\in S$ such that
	\begin{gather}
		\lim_{s\to 0^+}f_{x,y}(s)=\begin{cases}
			\sup_{s\in S}d_s\left(x,y \right),\ \text{if}\ \left(d_s \right)_{s\in S}\ \text{decreasing}\nonumber\\
			\inf_{s\in S}d_s\left(x,y \right),\ \text{if}\ \left(d_s \right)_{s\in S}\ \text{increasing}.\nonumber 
		\end{cases}
	\end{gather}
\rev{If $(d_s)_{s\in S}$ is monotone and converges pointwise or uniformly to $\tilde d$ on $X\times X$, then $\tilde d(x,y)=\lim_{s\to0^+}f_{x,y}(s)$ for every $x,y\in X$.}
	
\rev{Monotonicity alone does not ensure pointwise or uniform convergence to a finite pseudometric. }For example, for the family $d_s: X\times X\to\R$ with $d_s(x,y):=\frac{1}{s}d(x,y)$, where $d:X\times X\to\R $ is \rev{a fixed nonzero pseudometric} on $X,$ we infer that $\left( d_s\right)_{s\in S} $ is not pointwise convergent on $X$, since \rev{$d_s(x,y)\to+\infty$ whenever $d(x,y)>0$. Such a pair exists, whereas for $d(x,y)=0$ one has $d_s(x,y)=0$ for every $s$}. Moreover, even if we consider an increasing family of metrics $\left(\rho_{\norm{\cdot}_s} \right)_{s\in S} $ on the vector space $X$, induced by the norms $\left(\norm{\cdot}_s \right)_{s\in S}  $ on $X$, it is not generally true that $\rho_{\norm{\cdot}_s}\xrightarrow{\text{uf.}}\tilde{d}$. For example, we can take the increasing family of norms $\norm{\cdot}_s:=(1+s)\abs{\cdot},\ s\in S:=(0,1)$ on $X:=\R$, and observe that the induced family of metrics $\rho_{\norm{\cdot}_s}\left( x,y\right):=(1+s)\abs{x-y},\ \forall x,y\in X,\ s\in S, $ converges only pointwise (and not uniformly) to $\tilde{d}:X\times X\to\R,\ \tilde{d}(x,y):=\abs{x-y}$ on $X$.
	
	 On the other hand, if we suppose that $d:X\times X\to\R$ is bounded on $X$, (for example if we set $X=\R$ and $d(x,y):=\min\left\lbrace 1,\abs{x-y}\right\rbrace $), for the family $d_s(x,y):=\rev{(1-s)d(x,y),\ s\in S=(0,1)}$, \rev{we verify that the family} $\left(d_s \right)_{s\in S} $ is decreasing and uniformly convergent to $d$ on $X$.
	
	\section*{Sequences in pseudometric spaces}
	\begin{defn}[\rev{Convergence of a sequence in a pseudometric space}]
		Let $ (X,d) $ be a pseudometric space, $ (x_n)_{n\in\N}\subset X $ be a sequence and $ x_0\in X. $ We say that the point $ x_0 $ is a $ d- $limit of the sequence $ (x_n)_{n\in\N} $ (we denote it as $ x_n\xrightarrow{d}x_0 $) iff
		\begin{gather}
			\forall\epsilon>0,\exists n_0=n_0(\epsilon)\in\N,\forall n\geq n_0,\ d(x_n,x_0)<\epsilon.
		\end{gather}
	\end{defn}
	\begin{prop}\label{prop_2}
		Let $ (X,d_s)_{s\in S} $ be a family of pseudometric spaces such that $ d_s\xrightarrow{\text{uf.}}\tilde{d} $ on $ X\times X $, $ (x_n)_{n\in\N}\subset X $ and $ x_0\in X. $ If \rev{one of the following conditions holds}:
		\begin{itemize}
			\item[(i)] \rev{There exists}  $ s^*\in I_{\tilde{s}} $ such that $ x_n\xrightarrow{d_{s^*}}x_0 $ and $ (d_s)_{s\in I_{\tilde{s}}} $ is an increasing family of pseudometrics  (or there exists $ s^*\in S $ such that $ \tilde{d}(x_0,y)\leq d_{s^*}(x_0,y),\ \forall y\in X $ and $ x_n\xrightarrow{d_{s^*}}x_0 $)
			\item[(ii)] $ \forall\delta>0,\ \exists s_{\delta}\in (0,\delta)\cap S,\ x_n\xrightarrow{d_{s_{\delta}}}x_0 $ 
		\end{itemize}
		then $  x_n\xrightarrow{\tilde{d}}x_0 $.
	\end{prop}
	\begin{remark}
		If the assumption $(i)$ holds, we do not need $ d_s\xrightarrow{\text{uf.}}\tilde{d} $ on $ X\times X $, but only $ d_s\xrightarrow{\text{pw.}}\tilde{d} $ on $ X\times X $.
	\end{remark}
	\begin{proof}
		\begin{itemize}
			\item[(i)] Let $ \epsilon>0. $ Since $ x_n\xrightarrow{d_{s^*}}x_0 $, there exists $ n_0(\epsilon)\in\N $ such that, for all $ n\geq n_0,\ d_{s^*}(x_n,x_0) <\epsilon.$ From the fact that $ (d_s)_{s\in I_{\tilde{s}}} $ is an increasing family of pseudometrics, it follows that $ \tilde{d}(x,y)=\inf_{s\in I_{\tilde{s}}}d_s(x,y),\ \forall x,y\in X. $ \rev{Thus, for all} $ n\geq n_0, $
			\begin{gather}
				\tilde{d}(x_n,x_0)\leq d_{s^*}(x_n,x_0)<\epsilon.
			\end{gather}
\rev{Under the alternative hypothesis in (i), apply the assumed comparison directly with $y=x_n$ and use symmetry to obtain the same inequality.}
			Therefore, $ x_n\xrightarrow{\tilde{d}}x_0. $
			\item[(ii)] Let $ \epsilon>0. $ \rev{Since} $ \rev{d_s}\xrightarrow{\text{uf.}}\tilde{d} $ on $ X\times X$, \rev{there is a uniform estimate}
			\begin{gather}
				\exists\delta(\epsilon)>0,\ \forall s\in (0,\delta)\cap S,\forall x,y\in X, \abs{d_s(x,y)-\tilde{d}(x,y)}<\frac{\epsilon}{2}\label{prop_2_rel_1}.
			\end{gather}
			From the assumption, there exists $ s_{\delta}\in (0,\delta)\cap S $ such that $ x_n\xrightarrow{d_{s_{\delta}}}x_0 $. Therefore, 
			\begin{gather}
				\exists n_0(\epsilon)\in\N,\ \forall n\geq n_0, d_{s_{\delta}}(x_n,x_0)<\frac{\epsilon}{2}\label{prop_2_rel_2}.
			\end{gather}
			Combining $ \left( \ref{prop_2_rel_1}\right)  $ and $ \left( \ref{prop_2_rel_2}\right)  $, \rev{we obtain that} for every $n\geq n_0,  $
			\begin{gather}
				\tilde{d}(x_n,x_0)<^{(\ref{prop_2_rel_1})}d_{s_{\delta}}(x_n,x_0)+\frac{\epsilon}{2}<^{(\ref{prop_2_rel_2})}\frac{\epsilon}{2}+\frac{\epsilon}{2}=\epsilon.
			\end{gather}
			Consequently, $ x_n\xrightarrow{\tilde{d}}x_0. $
		\end{itemize}
	
	\end{proof}
	As an application of Proposition \ref{prop_2}, we provide the following example.
	\begin{example}
		\rev{On $\R$ consider the family of pseudometrics} $d_s(x,y):=(1+s)\min\left\lbrace 1,\abs{x-y}\right\rbrace$ \rev{for $x,y\in\R$ and $s\in S=(0,1)$}. We see that $\left( d_s\right)_{s\in S} $ is an increasing family of pseudo\rev{metrics that converge uniformly} to $\tilde{d}(x,y):=\min\left\lbrace 1,\abs{x-y}\right\rbrace$ on $\R$. For $s^*:=\frac{1}{2}$ and $x_n:=\frac{1}{n}, n\in\N$ \rev{we obtain} that $x_n\xrightarrow{d_{s^*}}0$. Moreover, \rev{for every $\delta>0$, setting $s_\delta=\tfrac12\min\{1,\delta\}\in(0,\delta)\cap S$}, \rev{we obtain} again that $x_n\xrightarrow{d_{s_{\delta}}}0$. Therefore, the assumptions $(i),(ii)$ of Proposition \ref{prop_2} are fulfilled.
	\end{example}
	\begin{prop}\label{prop_3}
		Let $ (X,d_s)_{s\in S} $ be a family of pseudometric spaces such that $ d_s\xrightarrow{\text{pw.}}\tilde{d} $ on $ X\times X $, $ (x_n)_{n\in\N}\subset X $ and $ x_0\in X. $ If $ x_n\xrightarrow{\tilde{d}}x_0  $ and one of the following conditions holds:
		\begin{itemize}
			\item[(i)] $ \exists s^*\in S,\ d_{s^*}(x_0,y) \leq\tilde{d}(x_0,y),\ \forall y\in X$
			\item[(ii)] The family $ (d_s)_{s\in I_{\tilde{s}}} $ is decreasing, where $ I_{\tilde{s}}:=(0,\tilde{s})\subset S $ with $ \tilde{s}\in(0,\infty]. $ \rev{That is,}
			\begin{gather}
				\forall s_1,s_2\in I_{\tilde{s}},\ \forall x,y\in X, s_1<s_2\longrightarrow d_{s_1}(x,y)\geq d_{s_2}(x,y),
			\end{gather}
		\end{itemize}
		then
		\begin{itemize}
			\item If the assumption $ (i) $ holds, then $ x_n\xrightarrow{d_{s^*}}x_0. $
			\item If the assumption $ (ii) $ holds, then $ x_n\xrightarrow{d_{s}}x_0, \forall s\in I_{\tilde{s}}.  $
		\end{itemize}
	\end{prop}
	\begin{proof}
		Initially, we suppose that the assumption $ (i) $ holds. We consider \rev{arbitrarily an} $ \epsilon>0. $ Due to the fact that $ x_n\xrightarrow{\tilde{d}}x_0, $ it follows that
		\begin{gather}
			\exists n_0(\epsilon)\in\N,\ \forall n\geq n_0,\ \tilde{d}(x_n,x_0)<\epsilon\label{prop_3_rel_1}.
		\end{gather}
		At the same time, \rev{from the assumption} $ (i) $ \rev{we obtain} that, $ \forall n\geq n_0 $
		\begin{gather}
			d_{s^*}(x_n,x_0)\leq \tilde{d}(x_n,x_0)<^{(\ref{prop_3_rel_1})}\epsilon.
		\end{gather}
		Therefore, $ x_n\xrightarrow{d_{s^*}}x_0. $ Next, we suppose that the assumption $ (ii) $ holds. First, we observe that for every $ x,y\in X $ fixed, the following holds
		\begin{gather}
			\tilde{d}(x,y):=\lim_{s\to 0^+}d_s(x,y)=\lim_{s\to 0^+,\ s\in I_{\tilde{s}}}d_s(x,y)=^{(\text{assum.} (ii))}\sup_{s\in I_{\tilde{s}}}d_s(x,y).
		\end{gather}
		\rev{Consequently,} $ \forall s\in I_{\tilde{s}},\ \forall x,y\in X,\ \tilde{d}(x,y)\geq d_s(x,y). $ For every  $ s\in I_{\tilde{s}} $ we apply the previous procedure as we did for the assumption $ (i) $ and \rev{we obtain} that, for every $ s\in I_{\tilde{s}},\ x_n\xrightarrow{d_s}x_0. $
	\end{proof}
	\begin{corollary}\label{cor_2}
		Let $ (d_s)_{s\in S} $ be a family of equivalent pseudometrics on $ X, $ such that $ d_s\xrightarrow{\text{uf.}}\tilde{d} $ on $ X\times X $. If $ (d_s)_{s\in I_{\tilde{s}} } $ is a decreasing family of pseudometrics, then for every $  s\in S, $ the pseudometric $ d_s $ is \rev{equivalent to} $ \tilde{d} $.
	\end{corollary}
	\begin{proof}
		Let $ d_{s^*} $ be a pseudometric such that $ s^*\in I_{\tilde{s}}. $ \rev{Since} from the assumption, $  (d_s)_{s\in I_{\tilde{s}} } $  is a decreasing family of pseudometrics, it follows that $ \forall x,y\in X,\ d_{s^*}(x,y) \leq\tilde{d}(x,y)$. We will prove that the $ d_{s^*} $ pseudometric is \rev{equivalent to} $ \tilde{d} $ using the sequential criterion.\footnote{Let $ X $ be a set, and $ \rho_1,\rho_2 $ be two pseudometrics on $ X $. The notation $ \rho_1\sim\rho_2 $ \rev{means that the two induced topologies coincide. Since balls of radii $1/n$ form a local base at each point, this is equivalent to the condition that} for every sequence $ (x_n)_{n\in\N}\subset X $ and $ x_0\in X, $ the following holds
			\begin{gather}
				x_n\xrightarrow{\rho_1} x_0 \Longleftrightarrow x_n\xrightarrow{\rho_2} x_0\nonumber.
		\end{gather}}
		Let $ (x_n)_{n\in\N}\subset X $ and $ x_0\in X $. Let us suppose that $ x_n\xrightarrow{\tilde{d}} x_0. $ \rev{Then from Proposition} \ref{prop_3} $ (i) $, \rev{we obtain} that $ x_n\xrightarrow{d_{s^*}}x_0. $  Now, let us suppose that $ x_n\xrightarrow{d_{s^*}}x_0 $. We consider \rev{an arbitrary} $ \delta>0. $ We will prove that, there exists $ \hat{s}\in(0,\delta)\cap S $ such that $ x_n\xrightarrow{d_{\hat{s}}}x_0. $ Indeed, we select $ \hat{s}\in (0,\min\{s^*,\delta\}) \subset (0,\delta)\cap S.$ From the assumption, we know that $ d_{\hat{s}}\sim d_{s^*}, $ therefore $ x_n\xrightarrow{d_{\hat{s}}}x_0. $ \rev{Using Proposition} \ref{prop_2}(ii), \rev{we obtain} that $ x_n\xrightarrow{\tilde{d}}x_0. $ \rev{Consequently,} $ d_{s^*}\sim\tilde{d}. $ \rev{Since} for every $ s\in S,\ d_s\sim d_{s^*} $ and $   d_{s^*}\sim\tilde{d},  $ \rev{it follows that} for every $  s\in S,\  d_s\sim\tilde{d}. $ 
	\end{proof}
	Next, we provide an example of a decreasing family of equivalent pseudometrics on $X$.
	\begin{example}
		Let $\rho:X\times X\to\R$ be a fixed pseudometric on $X$. We define the family of pseudometrics $d_s:X\times X\to\R,\ s\in S:=(0,1)$ with $d_s(x,y):=(1-s)\min\left\lbrace1,\rho(x,y) \right\rbrace. $ We observe that $\left( d_s\right)_{s\in S} $ \rev{is a decreasing family} of pseudometrics on $X$, with $d_s\xrightarrow{\text{uf.}}\min\left\lbrace 1,\rho \right\rbrace $ on $X$. Moreover, for every $s_1,s_2\in S,\ d_{s_1}=\frac{1-s_1}{1-s_2}d_{s_2}$. Therefore, $d_{s_1}\sim d_{s_2},\ \forall s_1,s_2\in S.$ We verify that the result of Corollary \ref{cor_2} holds trivially, i.e., the pseudometric $\tilde{d}:=\min\left\lbrace 1,\rho\right\rbrace $ is \rev{equivalent to} all $d_s,\  s\in S.$
	\end{example}
	
	\section*{Topology in pseudometric spaces}
	\begin{defn}[Topological points of a set]
		Let $ (X,d) $ be a pseudometric space, $ A\subset X,\ x_0\in X $. We define the following:
		\begin{itemize}
			\item For $ \delta>0, $ we define the \emph{open ball} with centre $ x_0 $ and radius $ \delta $ to be the following set 
			\begin{gather}
				B_{d}(x_0,\delta):=\left\lbrace z\in X:\ d(z,x_0)<\delta \right\rbrace\nonumber 
			\end{gather}
			\item The point $ x_0 $ is called \rev{a \emph{limit point} (a point of the closure)} of $ A $ (we denote it as $ x_0\in \overline{A}^{(d)} $) iff,
			\begin{gather}
				\forall\epsilon>0,\ B_d(x_0,\epsilon)\cap A\neq\emptyset\nonumber
			\end{gather} 
			\item  The point $ x_0 $ \rev{is called an \emph{accumulation point}} of $ A $ (we denote it as $ x_0\in acc(A)^{(d)} $) iff,
			\begin{gather}
				\forall\epsilon>0,\ B_d(x_0,\epsilon)\cap \left( A\setminus\left\lbrace x_0 \right\rbrace \right) \neq\emptyset\nonumber
			\end{gather} 
			\item The point $ x_0 $ \rev{is called an \emph{interior point}} of $ A $ (we denote it as $ x_0\in int(A)^{(d)} $) iff, 
			\begin{gather}
				\exists\delta>0,\ B_d(x_0,\delta)\subset A\nonumber
			\end{gather}
			\item The point $ x_0 $ \rev{is called an \emph{isolated point}} of $ A $ (we denote it as $ x_0\in iso(A)^{(d)} $) iff,
			\begin{gather}
				\exists\delta>0, B_d(x_0,\delta)\cap A=\left\lbrace x_0\right\rbrace\nonumber
			\end{gather}
		\end{itemize}
\rev{The boundary of $A$ is $\partial A^{(d)}=\overline{A}^{(d)}\cap\overline{X\setminus A}^{(d)}$.}
	\end{defn}
	\begin{defn}[Open and closed set in pseudometric spaces]
		Let $ (X,d) $ be a pseudometric space, $ A\subset X $.
		\begin{itemize}
			\item The set $ A $ is called $ d-$\emph{open} iff 
			\begin{gather}
				\forall x\in A,\exists\delta_x>0, B_d(x,\delta_x)\subset A\nonumber
			\end{gather}
			\item The set $ A $ is called $ d-$\emph{closed} iff the set $ X\setminus A $ is $ d-$open.
		\end{itemize}
	\end{defn}
	\begin{prop}\label{topo_1}
		Let $ (X,d_s)_{s\in S} $ be a family of pseudometric spaces such that $ d_s\xrightarrow{\text{uf.}}\tilde{d} $ on $ X\times X,\ A\subset X,\ x_0\in X. $ Then the following hold:
		\begin{itemize}
			\item[(i)] If the following condition holds
			\begin{gather}
				\forall\delta>0,\exists s_{\delta}\in S\cap(0,\delta),\  x_0\in\overline{A}^{(d_{s_{\delta}})},\nonumber
			\end{gather}
			then $ x_0\in\overline{A}^{(\tilde{d})}$.
			\item[(ii)] If the following condition holds
			\begin{gather}
				\forall\delta>0,\exists s_{\delta}\in S\cap(0,\delta),\  x_0\in acc(A)^{(d_{s_{\delta}})},\nonumber
			\end{gather}
			then $ x_0\in acc(A)^{(\tilde{d})}$.
			\item[(iii)] \begin{itemize}
				\item[(a)] If there exists $ (r_s)_{s\in S}\subset(0,\infty) $, such that $ \rev{\lim_{s\to 0^+}r_s=} r^*>0 $ and $ B_{d_s}(x_0,r_s)\subset A,\ \forall s\in S, $ then $ x_0\in int(A)^{(\tilde{d})}. $
				\item[(b)] If there exists $ s^*\in S $ such that $ x_0\in  int(A)^{(d_{s^*})} $ and the following condition holds
				\begin{gather}
					\forall\delta>0,\exists s_{\delta}\in I_{s^*}\cap (0,\delta),\ \forall y\in X,\ d_{s^*}(x_0,y)\leq d_{s_{\delta}}(x_0,y),\nonumber
				\end{gather}
				then $ x_0\in  int(A)^{(\tilde{d})}. $
				\item[(c)] If $ x_0\in int(A)^{(\tilde{d})}, $ \rev{then there exists} $ \delta>0 $ such that $ x_0\in int(A)^{(d_s)},\ \forall s\in (0,\delta)\cap S. $
			\end{itemize}
			\item[(iv)] If the following condition holds
			\begin{gather}
				\forall\delta>0,\exists s_{\delta}\in S\cap(0,\delta),\  x_0\in \partial A^{(d_{s_{\delta}})},\nonumber
			\end{gather}
			then $ x_0\in\partial A^{(\tilde{d})}. $
			\item[(v)] \begin{itemize}
				\item[(a)] If there exists $ (r_s)_{s\in S}\subset(0,\infty) $, such that $ \rev{\lim_{s\to 0^+}r_s=} r^*>0$, and $ B_{d_s}(x_0,r_s)\cap A=\{x_0\}$ \rev{for every $s\in S$}, then $ x_0\in iso(A)^{(\tilde{d})}. $
				\item[(b)] If there exists $ s^*\in S $ such that $ x_0\in  iso(A)^{(d_{s^*})} $ and the following condition holds
				\begin{gather}
					\forall\delta>0,\exists s_{\delta}\in I_{s^*}\cap (0,\delta),\ \forall y\in X,\ d_{s^*}(x_0,y)\leq d_{s_{\delta}}(x_0,y),\nonumber
				\end{gather}
				then $ x_0\in  iso(A)^{(\tilde{d})}, $ where $ I_{s^*}:=(0,s^*) $.
				\item[(c)] If $ x_0\in iso(A)^{(\tilde{d})}, $ then there exists $ \delta>0 $ such that, for all $ s\in (0,\delta)\cap S $, it holds $ x_0\in iso(A)^{(d_s)}.  $
			\end{itemize} 
		\end{itemize}
	\end{prop}
	\begin{remark}
		For the assumptions $(iii)(a), (iii)(b)$ and \rev{(v)(a)} we do not need $d_s\xrightarrow{\text{uf.}}\tilde{d}$, it is sufficient to hold $d_s\xrightarrow{\text{pw.}}\tilde{d}$.
	\end{remark}
	\begin{proof}
		\begin{itemize}
			\item[(i)] 
			Let $ \epsilon>0 $. \rev{Since} $ d_s\xrightarrow{\text{uf.}}\tilde{d} $ on $ X\times X $, it holds that
			\begin{gather}
				\exists \delta(\epsilon)>0,\ \forall s\in (0,\delta)\cap S,\forall x,y\in X,\ \abs{d_s(x,y)-\tilde{d}(x,y)}<\frac{\epsilon}{2}\label{topo_1_rel_1}.
			\end{gather}
	From the assumption, there exists $ s_{\delta}\in(0,\delta)\cap S $ such that  $ x_0\in\bar{A}^{(d_{s_{\delta}})}  $. Therefore, $ B_{d_{s_{\delta}}}\left(x_0,\frac{\epsilon}{2} \right)\cap A\neq \emptyset.  $ Let $ z\in  B_{d_{s_{\delta}}}\left(x_0,\frac{\epsilon}{2} \right)\cap A. $ Thus $ d_{s_{\delta}}(z,x_0)<\epsilon/2 $ and $ z\in A. $ Then
	\begin{gather}
		\tilde{d}(z,x_0)<^{(\ref{topo_1_rel_1})}d_{s_{\delta}}(z,x_0)+\frac{\epsilon}{2}<\frac{\epsilon}{2}+\frac{\epsilon}{2}=\epsilon.
	\end{gather}
	\rev{Consequently,} $ z\in B_{\tilde{d}}(x_0,\epsilon)\cap A.$ Since $ \epsilon>0 $ \rev{was arbitrary}, we proved that, for every $ \epsilon>0,\ B_{\tilde{d}}(x_0,\epsilon)\cap A\neq\emptyset, $ i.e., $ x_0\in \bar{A}^{(\tilde{d})}. $
			\item[(ii)] Let $ \epsilon>0 $. \rev{Since} $ d_s\xrightarrow{\text{uf.}}\tilde{d} $ on $ X\times X $ it holds that
			\begin{gather}
				\exists \delta(\epsilon)>0,\ \forall s\in (0,\delta)\cap S,\forall x,y\in X,\ \abs{d_s(x,y)-\tilde{d}(x,y)}<\frac{\epsilon}{2}\label{topo_1_rel_2}.
			\end{gather}
			From the assumption, there exists $ s_{\delta}\in(0,\delta)\cap S $ such that  $ x_0\in acc(A)^{(d_{s_{\delta}})}  $. Therefore, $ B_{d_{s_{\delta}}}\left(x_0,\frac{\epsilon}{2} \right)\cap \left(A\setminus\{x_0\}\right) \neq \emptyset.  $ Let $ z\in  B_{d_{s_{\delta}}}\left(x_0,\frac{\epsilon}{2} \right)\cap \left(A\setminus\{x_0\}\right). $ Thus $ d_{s_{\delta}}(z,x_0)<\epsilon/2 $ and $ z\in A\setminus\{x_0\}. $ Then
			\begin{gather}
				\tilde{d}(z,x_0)<^{(\ref{topo_1_rel_2})}d_{s_{\delta}}(z,x_0)+\frac{\epsilon}{2}<\frac{\epsilon}{2}+\frac{\epsilon}{2}=\epsilon.
			\end{gather}
			\rev{Consequently,} $ z\in B_{\tilde{d}}(x_0,\epsilon)\cap\left(A\setminus\{x_0\}\right).$ Since $ \epsilon>0 $ \rev{was arbitrary}, we proved that for every $ \epsilon>0,\ B_{\tilde{d}}(x_0,\epsilon)\cap \left(A\setminus\{x_0\}\right)\neq\emptyset, $ i.e., $ x_0\in acc(A)^{(\tilde{d})}. $
			
			\item[(iii)] \begin{itemize}
				\item[(a)] We claim that $ B_{\tilde{d}}(x_0,r^*)\subset A. $ Indeed, let $ z\in B_{\tilde{d}}(x_0,r^*).  $ Thus, $ \tilde{d}(z,x_0)<r^*. $ Equivalently, $ \lim_{s\to 0^+}d_s(z,x_0)<\lim_{s\to 0^+}r_s. $ Therefore, there exists $ \delta>0 $ such that $ \forall s\in (0,\delta)\cap S,\ d_s(z,x_0)<r_s.  $ \rev{In particular,} we select $ s^*\in (0,\delta)\cap S, $ thus it holds that $ d_{s^*}(z,x_0)<r_{s^*}. $ \rev{That is,} $ z\in B_{d_{s^*}}(x_0,r_{s^*})\subset A $ (see assumption). From the last, we infer that $ z\in A. $ Consequently, $ B_{\tilde{d}}(x_0,\rev{r^*})\subset A$. \rev{It follows that we} conclude that $ x_0\in int(A)^{(\tilde{d})}. $
				\item[(b)] Let $ x_0\in int (A)^{(d_{s^*})} $ for $ s^*\in S. $ Therefore, there exists  $ r_{s^*}>0 $ such that $ B_{d_{s^*}}(x_0,r_{s^*})\subset A. $ We claim that $ B_{\tilde{d}}(x_0,r_{s^*}) \subset A,$ i.e., $ x_0\in \rev{\operatorname{int}(A)^{(\tilde d)}}. $ Indeed, let $ z\in B_{\tilde{d}}(x_0,r_{s^*}), $ thus,
				\begin{gather}
					\tilde{d}(z,x_0)=\lim_{s\to 0^+}d_s(z,x_0)<r_{s^*}.
				\end{gather}
			From the last, \rev{it follows that} there exists $ \delta>0 $ such that $ d_s(z,x_0)<r_{s^*},\ \forall s\in (0,\delta)\cap S. $ From the assumption, there exists $ s_{\delta}\in I_{s^*}\cap (0,\delta) $ such that $ d_{s^*}(x_0,y)\leq d_{s_{\delta}}(x_0,y),\ \forall y\in X. $ \rev{In particular,}
			\begin{gather}
				d_{s^*}(z,x_0)\leq d_{s_{\delta}}(z,x_0)<^{(s_{\delta}\in (0,\delta)\cap S)}r_{s^*}.
			\end{gather} 
		From the above, we obtain that $ z\in B_{d_{s^*}}(x_0,r_{s^*})\subset A. $ Therefore, $ B_{\tilde{d}}(x_0,r_{s^*})\subset A. $
				\item[(c)] Let $ x_0\in int(A)^{(\tilde{d})}. $ \rev{That is,} there exists $ r_{x_0}>0 $ such that $ B_{\tilde{d}}\left( x_0,r_{x_0}\right)\subset A.  $ \rev{Since} $ d_s\xrightarrow{\text{uf.}}\tilde{d} $ on $ X\times X, $ it follows that
				\begin{gather}
					\exists\delta>0,\forall s\in (0,\delta)\cap S,\forall x,y\in X,\abs{d_s(x,y)-\tilde{d}(x,y)}<\frac{r_{x_0}}{2}\label{topo_1_iii_3}.
				\end{gather}
			Now let $ s\in (0,\delta)\cap S $ be \rev{an arbitrary} index. We proceed to prove that $ B_{d_s}\left(x_0,\frac{r_{x_0}}{2} \right) \subset A. $ Indeed, let $ z\in B_{d_s}\left(x_0,\frac{r_{x_0}}{2} \right),  $ i.e., $ d_s(z,x_0)<\frac{r_{x_0}}{2} $. Then, we observe that 
			\begin{gather}
				\tilde{d}(z,x_0)<^{(\ref{topo_1_iii_3})}d_s(z,x_0)+\frac{r_{x_0}}{2}<\frac{r_{x_0}}{2}+\frac{r_{x_0}}{2}=r_{x_0}.
			\end{gather}
		Therefore, $ z\in B_{\tilde{d}}(x_0,r_{x_0})\subset A $. From the last, we infer that $ B_{d_s}\left(x_0,\frac{r_{x_0}}{2} \right)\subset A. $ Since $ s\in (0,\delta)\cap S  $ was \rev{chosen arbitrarily}, \rev{we obtain} that $ x_0\in int(A)^{(d_s)},\ \forall s\in (0,\delta)\cap S.  $
			\end{itemize}
			
			\item[(iv)] From the assumption \rev{we obtain} that for every $ \delta>0 $, there exists $ s_{\delta}\in (0,\delta)\cap S $ such that $ x_0\in \bar{A}^{(d_{s_{\delta}})}\cap \overline{X\setminus A}^{\left( d_{s_{\delta}}\right) } $. Using the Proposition $ \ref{topo_1} (i) $, we infer that $ x_0\in\bar{A}^{(\tilde{d})}\cap \overline{X\setminus A}^{\left( \tilde{d}\right) }=\partial A^{(\tilde{d})}.  $
			
			\item[(v)] \begin{itemize}
				\item[(a)]  Since $ B_{d_s}(x_0,r_s)\cap A=\{x_0\},\ \forall s\in S, $ it follows that
				\begin{gather}
					x_0\in A\ \text{and}\ B_{d_s}(x_0,r_s)\cap \left( A\setminus\{x_0\}\right)=\emptyset,\ \forall s\in S\label{topo_1_rel_v(a)_1}. 
				\end{gather}
			We claim that $ K:=B_{\tilde{d}}(x_0,r^*)\cap \left(A\setminus\{x_0\} \right)=\emptyset.  $ Indeed, let $ K\neq\emptyset. $ \rev{That is,} there exists $ z\in A\setminus\{x_0\} $ such that $ \tilde{d}(z,x_0)<r^*. $ Equivalently, $ \lim_{s\to 0^+}d_s(z,x_0) <\lim_{s\to 0^+}r_s$. Therefore, there exists $ \delta>0 $ such that $ d_s(z,x_0)<r_s,\ \forall s\in(0,\delta)\cap S. $ \rev{We choose arbitrarily} $ s^*\in(0,\delta)\cap S $ and \rev{we obtain} that $ d_{s^*}(z,x_0)<r_{s^*}. $ Consequently, $ z\in B_{d_{s^*}}(x_0,r_{s^*})\cap \left( A\setminus\{x_0\}\right),  $ which \rev{contradicts} $ (\ref{topo_1_rel_v(a)_1}). $ \rev{It follows that we} conclude that $ x_0\in iso (A)^{(\tilde{d})}. $
			\item[(b)] Let $ x_0\in iso(A)^{d_{s^*}}, $ thus there exists $ \epsilon_{x_0}>0 $ such that $ B_{d_{s^*}}(x_0,\epsilon_{x_0})\cap A=\{x_0\}. $ \rev{In particular,} it holds that
				\begin{gather}
					x_0\in A\ \text{and}\ B_{d_{s^*}}(x_0,\epsilon_{x_0})\cap \left( A\setminus\{x_0\}\right) =\emptyset\label{topo_1_rel_v(b)_1}.
				\end{gather}
			\rev{Since} $ d_s\xrightarrow{\text{uf.}}\tilde{d} $ on $ X\times X $, it follows that 
			\begin{gather}
				\exists\delta\left(\epsilon_{x_0} \right)>0,\forall s\in (0,\delta)\cap S,\forall x,y\in X,\ \abs{d_s(x,y)-\tilde{d}(x,y)}<\frac{\epsilon_{x_0}}{2} \label{topo_1_rel_v(b)_2}.
			\end{gather}
		We claim now that $ K:=B_{\tilde{d}}\left( x_0,\frac{\epsilon_{x_0}}{2}\right) \cap \left(A\setminus\{x_0\} \right)=\emptyset.  $ Let us suppose the opposite of what we seek to prove, i.e., $ K\neq\emptyset. $ Therefore, there exists $ z\in A\setminus\{x_0\} $ such that $ \tilde{d}(z,x_0) <\frac{\epsilon_{x_0}}{2}.$ Moreover, from the assumption, there exists $ s_{\delta}\in I_{s^*}\cap (0,\delta) $ such that $ d_{s_{\delta}}(x_0,y) \geq d_{s^*}(x_0,y),\ \forall y\in X$. Thus
		\begin{gather}
			d_{s^*}(z,x_0)\leq d_{s_{\delta}}(z,x_0)<^{(\ref{topo_1_rel_v(b)_2})}\tilde{d}(z,x_0)+\frac{\epsilon_{x_0}}{2}<\frac{\epsilon_{x_0}}{2}+\frac{\epsilon_{x_0}}{2}=\epsilon_{x_0}.
		\end{gather}
		From the above, \rev{we deduce that} $ z\in B_{d_{s^*}}(x_0,\epsilon_{x_0})\cap \left( A\setminus\{x_0\} \right)  $ which \rev{contradicts} $ (\ref{topo_1_rel_v(b)_1}). $ Consequently, $ x_0\in iso(A)^{(\tilde{d})}. $
		\item[(c)] Let $ x_0\in iso(A)^{(\tilde{d})}, $ thus there exists $ \epsilon_{x_0}>0 $ such that $ B_{\tilde{d}}(x_0,\epsilon_{x_0})\cap A=\{x_0\}. $ \rev{In particular,} it holds that
		\begin{gather}
			x_0\in A\ \text{and}\  B_{\tilde{d}}(x_0,\epsilon_{x_0})\cap \left( A\setminus\{x_0\}\right) =\emptyset\label{topo_1_rel_v(c)_1}.
		\end{gather}
	\rev{Since} $ d_s\xrightarrow{\text{uf.}}\tilde{d} $ on $ X\times X $, it follows that 
	\begin{gather}
		\exists\delta\left(\epsilon_{x_0} \right)>0,\forall s\in (0,\delta)\cap S,\forall x,y\in X,\ \abs{d_s(x,y)-\tilde{d}(x,y)}<\frac{\epsilon_{x_0}}{2} \label{topo_1_rel_v(c)_2}.
	\end{gather}
We claim now that: $ \forall s\in (0,\delta)\cap S,\ K_s:=B_{d_s}\left( x_0,\frac{\epsilon_{x_0}}{2}\right)\cap \left( A\setminus\{x_0\}\right)=\emptyset.   $ \rev{Suppose} that there exists $ s_0\in (0,\delta)\cap S $ such that $ K_{s_0}\neq\emptyset. $ \rev{Now let} $ z\in K_{s_0}, $ i.e., $ z\in A\setminus\{x_0\} $ such that $ d_{s_0}(z,x_0) <\frac{\epsilon_{x_0}}{2}$. \rev{From the above we obtain} that
\begin{gather}
	\tilde{d}(z,x_0)<^{(\ref{topo_1_rel_v(c)_2})}d_{s_0}(z,x_0)+\frac{\epsilon_{x_0}}{2}<\frac{\epsilon_{x_0}}{2}+\frac{\epsilon_{x_0}}{2}=\epsilon_{x_0}.
\end{gather}
Consequently, $ z\in B_{\tilde{d}}(x_0,\epsilon_{x_0}) \cap \left(A\setminus\{x_0\} \right) $ which \rev{contradicts} $ (\ref{topo_1_rel_v(c)_1}). $ Therefore, $ x_0\in iso (A)^{(d_{s})},\ \forall s\in (0,\delta)\cap S. $
			\end{itemize}
		\end{itemize}
	\end{proof}
	Next we provide a series of examples that fulfill the assumptions of Proposition \ref{topo_1}.
	\begin{example}

			\begin{itemize}
				
				\item We define the family of pseudometrics $d_s:\R\times \R\to\R,\ s\in S:=(0,1)$ with $d_s(x,y):=(s+1)\ \min\left\lbrace 1,\abs{x-y} \right\rbrace  $. We see that $d_s\xrightarrow{\text{uf.}} \tilde{d}$ on $\R$, where $\tilde{d}(x,y):=\min\left\lbrace 1,\abs{x-y} \right\rbrace $.
				\begin{itemize}
					\item  An example that fulfills the assumptions $(i), (ii)$ of Proposition \ref{topo_1}, is the following: We can take as $A:=\left\lbrace\frac{1}{n}:\ n\in\N \right\rbrace $ and $x_0:=0$. We verify that for $ x_n:=\frac{1}{n}\xrightarrow{d_{s}}0$, for all $s\in S$. Since $x_n\in A\setminus\{0\},$ it follows that $x_0\in acc(A)^{(d_s)}\subset\overline{A}^{d_{s}},\ \forall s\in S$. Therefore, \rev{for each $0<\delta<1$ take $s_\delta=\delta/2$. For $\delta\ge1$ take $s_\delta=1/2$}.
					
					\item An example that fulfills the assumption $(iii)(a)$ of Proposition \ref{topo_1}, is the following: We can take as $A:=(-2,2)$ and $x_0:=0$ and define $r_s:=1+\frac{s}{2},\ s\in S$. It is clear that $r_s\xrightarrow{s\to 0^+}1>0$. Moreover 
					\begin{gather}
						B_{d_s}\left( 0,r_s\right):=\left\lbrace x\in\R:\ (1+s)\min\left\lbrace  1,\abs{x} \right\rbrace<1+\frac{s}{2} \right\rbrace  
					\end{gather}
					\rev{Since} $1+\frac{s}{2}<1+s,\ \forall s\in S$, it follows that $x\in B_{d_s}\left( 0,r_s\right) $,  iff $\abs{x}<\frac{1+\frac{s}{2}}{1+s}<1$. \rev{That is,} $B_{d_s}\left( 0,r_s\right)\subset (-1,1)\subset A.$ 
				\end{itemize}
				\item We define the family of pseudometrics $d_s:\R\times \R\to\R,\ s\in S:=(0,1)$ with $d_s(x,y):=(2-s)\ \min\left\lbrace 1,\abs{x-y} \right\rbrace  $. We see that $d_s\xrightarrow{\text{uf.}} \tilde{d}$ on $\R$, where $\tilde{d}(x,y):=2 \min\left\lbrace 1,\abs{x-y} \right\rbrace $.
				\begin{itemize}
					\item  An example that fulfills the assumption $(iii)(b)$ of Proposition \ref{topo_1}, is the following:  We can take as $A:=(-1,1)$ and $x_0:=0$. It holds that $x_0$ is an interior point of $A$ with respect to $d_{\frac{1}{2}}.$ Indeed
					\begin{gather}
\rev{B_{d_{1/2}}(0,1/2)=\{x\in\R:(2-1/2)\min\{1,|x|\}<1/2\}=\{x\in\R:|x|<1/3\}\subset A.}
					\end{gather}
					Furthermore, for every $\delta>0,$ we select $s_{\delta}\in \left(0, \min\left\lbrace \delta,\frac{1}{4}\right\rbrace  \right) $. Then for all $x,y\in \R$, it holds that
					\begin{gather}
						d_{\frac{1}{2}}(x,y)=\left(2-\frac{1}{2} \right) \min\left\lbrace 1,\abs{x-y}\right\rbrace \leq \left(2-s_{\delta}\right) \min\left\lbrace 1,\abs{x-y}\right\rbrace= d_{s_{\delta}}(x,y),
					\end{gather}
					since $s_{\delta}<\frac{1}{4}.$
					\item An example that fulfills the assumption $(v)(b)$ of Proposition \ref{topo_1}, is the following:  We can take as $A:=\left\lbrace 0,2 \right\rbrace $ and $x_0:=0$. We select $s^*:=\frac{1}{2}.$ Then $x_0\in iso(A)^{\left(d_{s^*} \right) }$. Indeed,
					\begin{gather}
\rev{B_{d_{1/2}}(0,1)=\{x\in\R:(2-1/2)\min\{1,|x|\}<1\}=\{x\in\R:|x|<2/3\},}
					\end{gather}
					where we can see that $B_{d_{\frac{1}{2}}}\left(0,1 \right)$ does not include $2,$ therefore $x_0\in iso(A)^{\left(d_{s^*} \right) }.$ \rev{Since} $(d_s)_{s\in S}$ is decreasing, for every $\delta>0,$ we can select $s_{\delta}\in \left(0,\min\left\lbrace \delta, s^*\right\rbrace  \right) $, therefore, for all  $ y\in\R,\ d_{s^*}\left(x_0,y \right)\leq d_{s_{\delta}}\left(x_0,y \right).  $
				\end{itemize}

\item \rev{For part (iv) of Proposition \ref{topo_1}, let $S=(0,1)$, let $h(x)=\min\{1,\max\{0,x\}\}$ for $x\in\R$, and set
\[
 d_s(x,y)=|x-y|+s|h(x)-h(y)|,\qquad \tilde d(x,y)=|x-y|.
\]
The function $(x,y)\mapsto|h(x)-h(y)|$ is a pseudometric by the triangle inequality on $\R$. Its sum with the Euclidean metric, after multiplication of the pseudometric by $s>0$, is symmetric, vanishes precisely on the diagonal, and satisfies the triangle inequality. Since $0\le h\le1$, we have $|d_s(x,y)-\tilde d(x,y)|\le s$ for all $x,y$, proving uniform convergence.

Take $A=[0,\infty)$ and $x_0=0$. For each $s\in S$ and $r>0$, the point $0$ belongs to $B_{d_s}(0,r)\cap A$, so $0\in\overline A^{(d_s)}$. Put $z_r=-r/2$. Then $z_r\in\R\setminus A$ and $h(z_r)=h(0)=0$, whence $d_s(0,z_r)=r/2<r$. Thus $0\in\overline{\R\setminus A}^{(d_s)}$ as well, and consequently $0\in\partial A^{(d_s)}$ for every $s\in S$. Given $\delta>0$, take $s_\delta=\tfrac12\min\{1,\delta\}$. This gives $0\in\partial A^{(d_{s_\delta})}$ for the required parameter.}

				\item An example that fulfills the assumption $(v)(a)$ of Proposition \ref{topo_1}, is the following: We define the family of pseudometrics (\rev{in fact, metrics}) $d_s:\R\times \R\to\R,\ s\in S:=\left( 0,\frac{1}{2}\right) $ with 
				\begin{gather}
					d_s(x,y):=\begin{cases}
						0,\ x=y\nonumber\\
						\abs{x-y}+s,\ x\neq y\nonumber.
					\end{cases}
				\end{gather}
				We see that $d_s\xrightarrow{\text{uf.}} \tilde{d}$ on $\R$, where $\tilde{d}(x,y):=\abs{x-y}$. We can take as $A:=\left\lbrace 0,1\right\rbrace $ and $x_0:=0$. We define $r_s:=\frac{1}{2}, \forall s\in \left( 0,\frac{1}{2}\right), $ therefore, $r_s\xrightarrow{s\to 0^+}\frac{1}{2}>0.$ We observe that, for all $s\in \left(0,\frac{1}{2} \right), B_{d_s}\left( 0,r_s\right)\cap A=\left\lbrace x_0 \right\rbrace.   $ Indeed,
				\begin{gather}
					B_{d_s}\left( 0,r_s\right)=\left\lbrace x\in \R:\ d_s\left(0,x \right)<r_s  \right\rbrace=\left\lbrace x\in \R\setminus\{0\}:\ \abs{x}<\frac{1}{2}-s  \right\rbrace\cup\{0\},
				\end{gather} 
				where we can see that $B_{d_s}\left( 0,r_s\right) $ \rev{does not} include $1, $ therefore, $B_{d_s}\left( 0,r_s\right)\cap A=\{0\}.$
			\end{itemize}
		\end{example}
		
	\begin{prop}[Sequential criterion for interior points]\label{topo_2}
		Let $ (X,d_s)_{s\in S} $ be a family of pseudometric spaces such that $ d_s\xrightarrow{\text{uf.}}\tilde{d} $ on $ X\times X,\ x_0\in X,\ A\subset X. $
		\begin{itemize}
			\item[(i)] If there exists $ s^*\in S$ such that,
			\begin{itemize}
				\item [(a)]$ \ d_{s^*}(x_0,y) \leq \tilde{d}(x_0,y),\ \forall y\in X$
				\item[(b)] For every sequence $ (x_n)_{n\in\N}\subset X, $ if $ x_n\xrightarrow{d_{s^*}}x_0, $ \rev{then there exists} $ n_0\in\N $ such that $ x_n\in A,\ \forall n\geq n_0 $
			\end{itemize}
			then, $ x_0\in int(A)^{(\tilde{d})}. $
			\item[(ii)] If $ x_0\in int(A)^{(\tilde{d})} $ and $ (d_s)_{s\in I_{\tilde{s}}} $ is an \rev{increasing family} of pseudometrics, then for every sequence $ (x_n)_{n\in\N}\subset X, $ \rev{the following holds.}
			\begin{gather}
\rev{\forall s\in I_{\tilde{s}},\quad \bigl(x_n\xrightarrow{d_s}x_0\ \Longrightarrow\ (\exists n_0\in\N)(\forall n\ge n_0)\ x_n\in A\bigr).}
			\end{gather}
		\end{itemize}
	\end{prop}
	\begin{remark}
		If the assumption $(ii)$ holds, then we do not need $d_s\xrightarrow{\text{uf.}}\tilde{d}$, it is sufficient to hold $d_s\xrightarrow{\text{pw.}}\tilde{d}$.
	\end{remark}
	\begin{proof}
		\begin{itemize}
			\item [(i)] For what we seek to prove, it is sufficient\footnote{We apply the sequential criterion for interior points in pseudometric spaces. \rev{In particular,}\\
			Let $ (X,d) $ be a pseudometric space, $ A\subset X $ and $ x_0\in X $. Then $ x_0\in int(A) $, iff for every $ d- $convergent sequence $ (x_n)_{n\in\N} \subset X$ to the point $ x_0 $, it holds that $ (x_n)_{n\in\N} $ \rev{is eventually in} $ A. $  } to prove that, every $ \tilde{d}- $convergent sequence $ (x_n)_{n\in\N}\subset X $ to point $ x_0 $, \rev{is eventually in} $ A. $ Indeed, let $ x_n\xrightarrow{\tilde{d}}x_0\in X. $ From the assumption $ (a),$ \rev{using Proposition} \ref{prop_3} \rev{we obtain} that $ x_n\xrightarrow{d_{s^*}}x_0. $ Then using the assumption $ (b) $, \rev{we obtain} the desired result.
			\item[(ii)] Let $ x_0\in int(A)^{(\tilde{d})}$ and $ s^*\in I_{\tilde{s}} $ such that $ x_n\xrightarrow{d_{s^*}}x_0. $ \rev{It follows that} for \rev{an arbitrary}   $ \epsilon>0, $ there exists $ n_0\in\N $ such that $ d_{s^*}(x_n,x_0)<\epsilon,\ \forall n\geq n_0. $ \rev{Using Proposition} \ref{prop_2}(i) \rev{we obtain}, $ x_n\xrightarrow{\tilde{d}}x_0. $ From the fact that $ x_0\in int(A)^{(\tilde{d})}, $ we obtain using the sequential criterion for interior points in pseudometric spaces, that the sequence $ (x_n)_{n\in\N} $ \rev{is eventually in} $ A. $
		\end{itemize}
	\end{proof}
	\begin{prop}[Sequential criterion for limit points and accumulation points]\label{topo_3}
		Let $ (X,d_s)_{s\in S} $ be a family of pseudometric spaces such that $ d_s\xrightarrow{\text{pw.}}\tilde{d} $ on $ X\times X,\ x_0\in X, A\subset X. $
		The following hold.
		\begin{itemize}
			\item[(i)] If $ x_0 $ is $\tilde{d}-$limit ($ \tilde{d}-$accumulation) point of $ A $ and $ (d_s)_{s\in I_{\tilde{s}}} $ is a decreasing family of pseudometrics, then there exist $ s^*\in I_{\tilde{s}} $ and a sequence $ (x_n)_{n\in\N}\subset A\  \left( (x_n)_{n\in\N}\subset A\setminus\{x_0\} \right)  $ such that $ x_n\xrightarrow{d_{s^*}}x_0. $
			\item[(ii)] If $ x_0 $ is $\tilde{d}-$limit ($ \tilde{d}-$accumulation) point of $ A $ \rev{and there exists} $ s^*\in S $ such that $ d_{s^*}(x_0,y)\leq \tilde{d}(x_0,y),\ \forall y\in X, $ then there exists a sequence $ (x_n)_{n\in\N}\subset A$ \rev{(in $A\setminus\{x_0\}$ in the accumulation case)} such that $ x_n\xrightarrow{d_{s^*}}x_0. $ Thus $ x_0 $ is $ d_{s^*}- $limit point \rev{(respectively, a $d_{s^*}$-accumulation point)} of $ A.$ 
			\item[(iii)] If $ (d_s)_{s\in I_{\tilde{s}}} $ is an increasing family of pseudometrics and there exist $ s^*\in I_{\tilde{s}} $ and a sequence $ (x_n)_{n\in\N}\subset A\  \left( (x_n)_{n\in\N}\subset A\setminus\{x_0\} \right)  $ such that $ x_n\xrightarrow{d_{s^*}}x_0, $ then $ x_0 $ is $ \tilde{d}- $limit point ($ \tilde{d}- $accumulation point) of $ A. $
			\end{itemize}
	\end{prop}
	\begin{proof}
		\begin{itemize}
			\item [(i)] Let us suppose that $ x_0 $ is $ \tilde{d}- $limit point of $ A. $ Therefore, from the sequential criterion for limit points in pseudometric spaces\footnote{Let $ (X,d) $ be a pseudometric space, $ A\subset X $ and $ x_0\in X. $ Then, $ x_0 $ is a $ d- $limit point ($ d- $accumulation point) of $ A $, iff there exists a sequence $ (x_n)_{n\in\N}\subset A $ ($ (x_n)_{n\in\N}\subset A\setminus\{x_0\} $) such that $ x_n\xrightarrow{d}x_0. $}, there exists a sequence $ (x_n)_{n\in\N}\subset A $ such that $ x_n\xrightarrow{\tilde{d}}x_0. $ Since $ (d_s)_{s\in I_{\tilde{s}}} $ is a decreasing family of pseudometrics, it follows from Proposition \ref{prop_3} that $ x_n\xrightarrow{d_s}x_0,\ \forall s\in I_{\tilde{s}}. $ We select $ s^*\in I_{\tilde{s}} $ and we obtain that $  x_n\xrightarrow{d_{s^*}}x_0 $.
			\item[(ii)] Let $ x_0 $ be a $ \tilde{d}- $limit point of $ A. $ Using the sequential criterion of limit points, we obtain \rev{the} existence of a sequence $ (x_n)_{n\in\N}\subset A $ such that $ x_n\xrightarrow{\tilde{d}}x_0. $ Using the assumption from Proposition \ref{prop_3}, \rev{we obtain} that $ x_n\xrightarrow{d_{s^*}}x_0. $ Furthermore, from the last, using the sequential criterion of limit points, we infer that $ x_0 $ is $ d_{s^*}- $limit point of $ A. $
			\item[(iii)] We suppose that there exists $ s^*\in I_{\tilde{s}} $ and a sequence $ (x_n)_{n\in\N} \subset A$ such that $ x_n\xrightarrow{d_{s^*}}x_0.$ Since $ (d_s)_{s\in I_{\tilde{s}}} $ is an increasing family of pseudometrics, it follows from Proposition \ref{prop_2}(i), that $ x_n\xrightarrow{\tilde{d}}x_0. $ From the sequential criterion for limit points in pseudometric spaces, we conclude that $ x_0\in \bar{A}^{(\tilde{d})}. $
\rev{For the accumulation assertions in (i) and (ii), apply the same sequential criterion to $A\setminus\{x_0\}$ and choose every $x_n$ in this punctured set. The distance comparisons preserve that sequence and its limit. In (iii) the given sequence already lies in $A\setminus\{x_0\}$, so its $\tilde d$-convergence proves accumulation.}
		\end{itemize}
	\end{proof}
	
	\begin{prop}\label{topo_4}
		Let $ (X,d_s)_{s\in S} $ be a family of pseudometric spaces such that $ d_s\xrightarrow{\text{pw.}}\tilde{d} $ on $ X\times X,\ A\subset X. $ If there exists $ s^*\in S $ such that $ A $ is $ d_{s^*}- $open ($  d_{s^*}- $closed) and the following condition holds
		\begin{gather}\label{cond_topo_4}
			\forall\delta>0,\exists s_{\delta}\in I_{s^*}\cap (0,\delta),\ \forall x,y\in X, d_{s^*}(x,y)\leq d_{s_{\delta}}(x,y),
		\end{gather}
		then $ A $ is $ \tilde{d}- $open ($  \rev{\tilde{d}}- $closed), where $ I_{s^*}:=(0,s^*)$.
	\end{prop}
	\begin{proof}
		Let $ A $ be a $ d_{s^*}- $open set. Thus, $ A=int (A)^{(d_{s^*})}. $ To prove that $ A $ is $ \tilde{d}-$open, it is sufficient to prove that $A\subset int(A)^{(\tilde{d})}. $ Indeed, for every $ x\in A, $ we have that  $ x\in int (A)^{(d_{s^*})}.  $ \rev{Using Proposition} \ref{topo_1} $ (iii)(b) $, we infer that $ x\in int(A)^{(\tilde{d})}. $ In a similar way, if $ A $ is $ d_{s^*}- $closed set, equivalently, $ X\setminus A $ is $ d_{s^*}- $open set, we prove that $ X\setminus A $ is $ \tilde{d}-$open set. Thus, $ A $ is $ \tilde{d}-$closed set.
	\end{proof}
	An example that fulfills the assumption of Proposition \ref{topo_4} is the following:
	\begin{example}
		We define the family of pseudometrics (\rev{in fact, metrics}) $d_s:\R\times \R\to\R,\ s\in S:=\left( 0,1\right) $ with $d_s(x,y):=(1-s) \min \left\lbrace 1,\abs{x-y} \right\rbrace $. The set $A:=(0,1)$ is $d_{\frac{1}{2}}-$open and the set $B:=[0,1]$ is  $d_{\frac{1}{2}}-$closed. Indeed, the sets $A$ and $B$ are open and closed respectively to the usual metric $\rho_{\abs{\cdot}}(x,y):=\abs{x-y}$, where this metric is equivalent to the metric $\min\left\lbrace 1, \rho_{\abs{\cdot}}\right\rbrace $. Moreover, since $\left(d_s \right)_{s\in S} $ \rev{is a decreasing family} of pseudometrics (\rev{in fact, metrics}) on $\R$, the condition $(\ref{cond_topo_4})$  holds trivially: for every $\delta>0, $ we select $s_{\delta}\in \left( 0,\min\left\lbrace\delta, \frac{1}{2}\right\rbrace \right) $.
	\end{example}
	\section*{Distance between sets in pseudometric spaces}
	\begin{defn}[Boundedness of a set]
		Let $ (X,d) $ be a pseudometric space, $ A\subset X $ and $ x_0\in X $. We define the following quantities:
		\begin{itemize}
			\item  the \emph{diameter} of the set $ A $ as
			\begin{gather}
				\rev{\operatorname{diam}_d(A)}:=\begin{cases}
					\sup\left\lbrace d(x,y):\ x,y\in A\right\rbrace,\ A\neq\emptyset\nonumber\\
					0,\ A=\emptyset\nonumber 
				\end{cases}
			\end{gather}
			\item the \emph{distance} of point $ x_0 $ from the set $ A $ as
			\begin{gather}
				dist_d(x_0,A):=\inf\left\lbrace d(x_0,z):\ z\in A \right\rbrace \nonumber
			\end{gather}
\rev{We use $\inf\varnothing=+\infty$, so $\operatorname{dist}_d(x_0,\varnothing)=+\infty$.}
		\end{itemize}
		Moreover, the set $ A $ is called $ d-$\emph{bounded} iff there exists $ K>0 $ such that\footnote{Equivalently, there exists $ K>0,\ \forall x,y\in A, d(x,y)\leq K. $} $ diam_d(A)\leq K. $
	\end{defn}
	\begin{prop}\label{dist_prop_1}
		Let $ (X,d_s)_{s\in S} $ be a family of pseudometric spaces such that $ d_s\xrightarrow{\text{pw.}}\tilde{d} $ on $ X\times X $ and $ A\subset X. $ If there exists a sequence $ (s_n)_{n\in\N}\subset S $ such that $ s_n\xrightarrow{n\to\infty}0 $ and  $ A $ is $ d_{s_n}- $bounded for all $ n\in\N, $ with 
		\begin{gather}
			d_{s_n}(x,y)\leq K_{s_n},\ \forall x,y\in A\ \text{such that}\ \lim_{n\to \infty}K_{s_n}=\tilde{K}\in\R_+\nonumber
		\end{gather}
		then $ A $ is $ \tilde{d}- $bounded.
	\end{prop}
	\begin{proof}
		Let $ x,y\in A $ \rev{chosen arbitrarily}. Then, from the assumption \rev{we have} $ d_{s_n}(x,y)\leq K_{s_n},\ \forall n\in\N. $ From the fact that $ d_s\xrightarrow{\text{pw.}}\tilde{d} $ on $ X\times X, $ it holds that for all $x,y\in X,$
		\begin{gather}
			\tilde{d}(x,y)=\lim_{s\to 0^+}d_s(x,y)=\lim_{n\to\infty}d_{s_n}(x,y)\leq^{\text{(assump.)}}\lim_{n\to\infty}K_{s_n}=\tilde{K}
		\end{gather}
	Due to the fact that $ x,y\in A $ are \rev{chosen arbitrarily}, we conclude that $ \tilde{d}(x,y)\leq\tilde{K},\ \forall x,y\in A, $ thus the set $ A $ is $ \tilde{d}-$bounded.
	\end{proof}
	
	\begin{prop}\label{dist_prop_2}
		Let $ (X,d_s)_{s\in S} $ be a family of pseudometric spaces such that $ d_s\xrightarrow{\text{pw.}}\tilde{d} $ on $ X\times X $ and $ A\subset X. $ If $ (d_s)_{s\in I_{\tilde{s}}} $ is an increasing family of pseudometrics and $ A $ is $ d_{s^*}-$ bounded for $ s^*\in I_{\tilde{s}} $, then $ A $ is $ \tilde{d}-$bounded.
	\end{prop}
	\begin{proof}
		Since $ A $ is $ d_{s^*}- $bounded, there exists $ M>0, $ such that $ \forall x,y\in A,\ d_{s^*}(x,y)\leq M. $ Moreover, from the fact that $ (d_s)_{s\in I_{\tilde{s}}} $ is an \rev{increasing family of pseudometrics}, \rev{we have} 
		\begin{gather}
			\forall s\in I_{\tilde{s}},\ s\leq s^*\Longrightarrow d_s(x,y)\leq d_{s^*}(x,y)\leq M,\ \forall x,y\in A.
		\end{gather}
		\rev{Now let} $ x,y\in A $ \rev{chosen arbitrarily}. \rev{We have} 
		\begin{gather}
			\tilde{d}(x,y)=\lim_{s\to 0^+}d_s(x,y)=\lim_{s\to 0^+,\ s\in I_{\tilde{s}}\cap(0,s^*)}d_s(x,y)\leq M.
		\end{gather}
		Consequently, since $ x,y $ were \rev{chosen arbitrarily}, we proved that $ \forall x,y\in A, \tilde{d}(x,y)\leq M. $ Therefore, $ A $ is $ \tilde{d}- $bounded.
	\end{proof}
	We provide an example that fulfills the assumption of Propositions \ref{dist_prop_1}, \ref{dist_prop_2}.
	\begin{example}
		We define the family of pseudometrics (\rev{in fact, metrics}) $d_s:\R\times \R\to\R,\ s\in S:=\left( 0,1\right) $ with $d_s(x,y):=(s+1) \min \left\lbrace 1,\abs{x-y} \right\rbrace $. We see that the family $\left( d_s \right) $ converges uniformly to $\tilde{d}(x,y):= \min \left\lbrace 1,\abs{x-y} \right\rbrace$. For set $A:=[0,1]$ we observe that, for all $x,y\in A, d_{s}(x,y)\leq s+1$. \rev{Thus,} $A$ is $d_s-$bounded. \rev{In particular,} setting $s_n:=\frac{1}{n},\ n\in\N_{\geq 2}$ and $K_{s_n}:=\frac{1}{n}+1,\  n\in\N_{\geq 2}$, we obtain that $s_n\xrightarrow{n\to\infty}0$ and $K_{s_n}\xrightarrow{n\to\infty}1. $ Therefore, the assumption of Proposition \ref{dist_prop_1} is satisfied. Furthermore, we see that the family $\left( d_s \right) $ is increasing and $A$ is $d_{s^*}-$bounded, for every $s^*\in S$. Therefore, the assumption of Proposition \rev{\ref{dist_prop_2}} is satisfied.
	\end{example}
The next proposition, gives an opposite result, i.e., from the $ \tilde{d}-$boundedness of a given set $ A $, \rev{we obtain} the $ d_s-$boundedness of the set $ A, $ provided that the converging family $ (d_s)_{s\in I_{\tilde{s}}} $, is decreasing. 
	\begin{prop}\label{dist_prop_2_2}
		Let $ (X,d_s)_{s\in S} $ be a family of pseudometric spaces such that $ d_s\xrightarrow{\text{pw.}}\tilde{d} $ on $ X\times X $ and $ A\subset X. $ If $ (d_s)_{s\in I_{\tilde{s}}} $ is a decreasing family of pseudometrics and $ A $ is $ \tilde{d}-$bounded, then $ A $ is $ d_s-$bounded for every $ s\in I_{\tilde{s}}. $
	\end{prop}
\begin{proof}
	Since $ (d_s)_{s\in I_{\tilde{s}}}  $ is a decreasing family of pseudometrics, \rev{we have} for every $ s\in I_{\tilde{s}} $ and every $ x,y\in A $
	\begin{gather}
		d_s(x,y)\leq\sup\left\lbrace d_s(x,y):\ s\in I_{\tilde{s}} \right\rbrace=^{\left( (d_s)_{s\in I_{\tilde{s}}}\ \text{decrea.}\right) }\lim_{s\to 0^+}d_s(x,y)=\tilde{d}(x,y)\leq^{(A\ \text{bound.})} M
	\end{gather}
Therefore, $ A $ is $ d_s-$bounded.
\end{proof}
	Next, we work on the \emph{Besicovitch Covering Property} (BCP). This notion originates from the work of Besicovitch (\cite{b_4},\cite{b_5}). In the sequel, we prove that, if a member $ d_{s^*} $ of the family of pseudometrics $ (d_s)_{s\in I_{\tilde{s}}}, $ satisfies the (BCP), then under appropriate conditions, \rev{it follows that} for every $ \tilde{d}-$bounded set $ A $ and for every family $ \mathcal{B} $ of appropriate $\tilde{d}-$open balls, there exist subfamilies $ \mathcal{F},\mathcal{K}\subset\mathcal{B} $ \rev{such that the first covers $A$ and the second has bounded multiplicity.} Initially, we give the definition of the (BCP).
	\begin{defn}[Besicovitch Covering Property]
		Let $ (X,d) $ be a pseudometric space. We say that $ (X,d) $ satisfies the Besicovitch Covering Property (BCP), if there exists a constant $ C_0\in\N $ such that \rev{the following holds.}\\
		For every $ A\subset X $ $ d- $bounded and for every \rev{indexed family} $ \mathcal{B}:=\left\lbrace B_d\left(x_i,r_i \right):\ i\in I  \right\rbrace  $ \rev{of open balls with $r_i>0$ satisfying}
		\begin{gather}
			\forall x\in A,\exists i\in I,\ x=x_i,\label{besic}
		\end{gather}
	there exists a subfamily $ \mathcal{F}:=\left\lbrace B_d\left(x_i,r_i \right):\ i\in\hat{I}  \right\rbrace\subset\mathcal{B}  $ \rev{finite or countably infinite}, such that the balls in $ \mathcal{F} $ cover $ A $ and every point in $ X, $ belongs to at most $ C_0 $ balls in $ \mathcal{F}. $ That is 
	\begin{gather}
		\chi_A\leq \sum_{B\in\mathcal{F}}\chi_B\leq C_0
		\end{gather}
\rev{For an indexed family the sum is taken over the selected indices, counting each selected index once.}
	\end{defn}
Next, we proceed to the main result, related to the (BCP).
	\begin{prop}
	Let $ (X,d_s)_{s\in S} $ be a family of pseudometric spaces such that $ d_s\xrightarrow{\text{pw.}}\tilde{d} $ on $ X\times X $. We suppose that there exists $ s^*\in I_{\tilde{s}} $ such that:
	\begin{itemize}
		\item [(i)] The pseudometric space $ (X,d_{s^*}) $ satisfies the (BCP).
		\item [(ii)] The pseudometrics $ d_{s^*} $ and $ \tilde{d} $ are Lipschitz equivalent, i.e., there exists $c_1,c_2>0,\ \forall x,y\in X,\ c_1 d_{s^*}(x,y)\leq \tilde{d}(x,y)\leq c_2 d_{s^*}(x,y)$. 
	\end{itemize}
Then, there exists $ C_0\in\N $, such that for every $ \tilde{d}-$bounded set $ A\subset X $ and for every family $ \mathcal{B}:=\left\lbrace B_{\tilde{d}}\left(x_i,r_i \right):\ i\in I \right\rbrace  $ which satisfies $ (\ref{besic}) $, the following hold:\\
There exist subfamilies $ \mathcal{F},\mathcal{K}\subset \mathcal{B} $ finite or countably infinite, such that:
\begin{itemize}
	\item The subfamily $ \mathcal{F} $ covers the set $ A $
	\item Every point $ x\in X $ belongs to at most $ C_0 $ balls in $ \mathcal{K}. $
\end{itemize}
That is,
\begin{gather}
	\chi_A\leq\sum_{B\in\mathcal{F}}\chi_B\ \text{and}\ \sum_{B\in\mathcal{K}}\chi_B \leq C_0\label{bess_result}
\end{gather}
	\end{prop}
\rev{The two subfamilies are selected independently. The assertion permits $\mathcal K$ to be empty. The covering and multiplicity bounds in \eqref{bess_result} apply to the indicated, possibly different, index sets.}
\begin{proof}
	Let $ A\subset X $ be $ \tilde{d}- $bounded and let $ \mathcal{B}:=\left\lbrace B_{\tilde{d}}\left(x_i,r_i \right):\ i\in I \right\rbrace   $ be \rev{an arbitrary family} of $ \tilde{d}-$ open balls that satisfies the $ (\ref{besic}.) $ Since $ d_{s^*}$ is Lipschitz \rev{equivalent to} $\tilde{d} $, it holds that $ A $ is $ d_{s^*}-$bounded as well. Moreover, we extract \footnote{\rev{The following assertion holds} for Lipschitz equivalent pseudometrics: Let $ X $ be an arbitrary set and $ d_1, d_2 $ two Lipschitz equivalent pseudometrics on $ X. $ Then, for all $x\in X$ and for all $\epsilon>0$, there exist $\delta_1,\delta_2,\tilde{\delta}_1,\tilde{\delta}_2>0$ \rev{such that both chains of inclusions hold}:
		\begin{itemize}
			\item[(i)] $B_{d_1}\left( x,\delta_1\right)\subset B_{d_2}\left(x,\epsilon \right)\subset B_{d_1}\left(x,\delta_2 \right)   $
			\item[(ii)] $B_{d_2}\left( x,\tilde{\delta}_1\right)\subset B_{d_1}\left(x,\epsilon \right)\subset B_{d_2}\left(x,\tilde{\delta}_2 \right).   $
	\end{itemize}} the following families of $ d_{s^*}-$open balls
	\begin{gather}
		\tilde{\mathcal{B}}:=\left\lbrace B_{d_{s^*}}\left(x_i,\tilde{r}_i \right):\ i\in I  \right\rbrace\ \text{and}\ \hat{\mathcal{B}}:=\left\lbrace B_{d_{s^*}}\left(x_i,\hat{r}_i \right):\ i\in I  \right\rbrace\nonumber\\
		\text{where}\ B_{d_{s^*}}\left(x_i,\hat{r}_i \right) \subset B_{\tilde{d}}\left(x_i,r_i \right) \subset B_{d_{s^*}}\left(x_i,\tilde{r}_i \right),\ \forall i\in I.\label{bess_2}
	\end{gather}
\rev{Indeed, take $\hat r_i=r_i/c_2$ and $\tilde r_i=r_i/c_1$. The upper comparison places the inner ball inside $B_{\tilde d}(x_i,r_i)$, and the lower comparison places the latter inside the outer ball. Both indexed families retain the given centers.}
We observe that the families $ 	\tilde{\mathcal{B}} $ and $ \hat{\mathcal{B}} $ satisfy $ (\ref{besic}). $ Now, using the fact that $ (X,d_{s^*}) $ satisfies the (BCP), there exists a constant natural number $ C_0\in\N $, such that for both families, $ 	\tilde{\mathcal{B}} $ and $ \hat{\mathcal{B}} $, there exist finite or countably infinite subfamilies $ \hat{\mathcal{F}}:=\left\lbrace B_{d_{s^*}}\left(x_i,\hat{r}_i \right):\ i\in\hat{I}  \right\rbrace \subset \hat{\mathcal{B}} $ and $ \tilde{\mathcal{K}}:=\left\lbrace B_{d_{s^*}}\left(x_i,\tilde{r}_i \right):\ i\in\tilde{I}  \right\rbrace \subset\tilde{\mathcal{B}} $ where the following hold: 
\begin{itemize}
	\item [-] The balls in $ \hat{\mathcal{F}} $ cover the set $ A $. That is
	\begin{gather}
		A\subset\bigcup_{i\in\hat{I}}B_{d_{s^*}}\left(x_i,\hat{r}_i \right) \subset^{(\ref{bess_2})} \bigcup_{i\in\hat{I}} B_{\tilde{d}}\left(x_i,r_i \right) \label{bess_3}\\
\rev{\text{Hence}\qquad \chi_A\leq\sum_{i\in\hat I}\chi_{B_{\tilde d}(x_i,r_i)}.}
	\end{gather}
	\item [-] Every point $ x\in X $, belongs to at most $ C_0 $ balls in $ \tilde{\mathcal{K}}$. That is
	\begin{gather}
		\sum_{B\in\tilde{\mathcal{K}}}\chi_B\leq C_0\label{bess_4}
	\end{gather}
\end{itemize}
Next, we set
\begin{gather}
	\mathcal{F}:=\left\lbrace B_{\tilde{d}}\left( x_i,r_i\right):\ i\in \hat{I} \right\rbrace\subset\mathcal{B}\ \text{and}\ \mathcal{K}:= \left\lbrace B_{\tilde{d}}\left( x_i,r_i\right):\ i\in \tilde{I} \right\rbrace\subset\mathcal{B}
\end{gather}
We infer from $ (\ref{bess_3}) $ that the subfamily $ \mathcal{F} $ is a finite or countably infinite cover of $ \tilde{d}- $open balls for the set $ A. $ At the same time, from $ (\ref{bess_2}) $ and $ (\ref{bess_4}) $, we conclude that every $ x\in X $, belongs to at most $ C_0 $ balls in $ \mathcal{K}. $ Consequently, the proof of relations $ (\ref{bess_result}) $ is complete.
\end{proof}

	\begin{prop}\label{dist_prop_3}
		Let $ (X,d_s)_{s\in S} $ be a decreasing family of pseudometric spaces such that $ d_s\xrightarrow{\text{uf.}}\tilde{d} $ on $ X\times X,\ \rev{\varnothing\ne A\subset X} $ and $ x_0\in X. $ We suppose that the following hold
		\begin{itemize}
			\item [(i)] There exists $ s^*\in I_{\tilde{s}} $ such that $ d_{s^*}(x_0,y)\geq L,\forall y\in A. $
			\item[(ii)]  $ \lim_{s\to 0^+}dist_{d_s}(x_0,A)=L\in \R_+ $.
		\end{itemize}
		Then $ dist_{\tilde{d}}(x_0,A)=L $.
	\end{prop}
	\begin{proof}
		Initially, we prove that $ L $ is a lower bound of $ K:=\left\lbrace \tilde{d}(x_0,y):\ y\in A\right\rbrace.  $ Indeed, let $ y\in A $ be \rev{an arbitrary} point. Then
		\begin{gather}
			\tilde{d}(x_0,y)=\lim_{s\to 0^+}d_s(x_0,y)=^{((d_s)_{s\in S}\ \text{decrea.})}\sup_{s\in S}d_s(x_0,y)\geq d_{s^*}(x_0,y)\geq^{(\text{assump.})}L
		\end{gather}
	Since $ y\in A $ \rev{was arbitrari}ly selected, we conclude that $ L $ is a lower bound of $ K. $ In order to prove that $ L=\inf K\equiv dist_{\tilde{d}}(x_0,A) $, it is sufficient to prove that 
	\begin{gather}
		\forall\epsilon>0,\exists y_{\epsilon}\in A,\tilde{d}(x_0,y_{\epsilon})<L+\epsilon
	\end{gather}
	Let $ \epsilon>0. $ From the fact that  $ d_s\xrightarrow{\text{uf.}}\tilde{d} $ on $ X\times X  $, it holds that 
	\begin{gather}
		\exists\delta_1(\epsilon)>0,\forall s\in(0,\delta_1)\cap S,\forall x,y \in X,\abs{d_s(x,y)-\tilde{d}(x,y)}<\frac{\epsilon}{2}\label{dist_rel_1}
	\end{gather}
Moreover, from the assumption, we have $ \lim_{s\to 0^+}dist_{d_s}(x_0,A)=L. $ Therefore,
\begin{gather}
	\exists\rev{\delta_2(\epsilon)}>0,\forall s\in (0,\delta_2)\cap S,\abs{dist_{d_s}(x_0,A)-L}<\frac{\epsilon}{2}\label{dist_rel_2}
\end{gather}
\rev{Fix $s_\epsilon\in(0,\min\{\delta_1,\delta_2\})\cap S$ and put $K_{s_\epsilon}=\{d_{s_\epsilon}(x_0,y):y\in A\}$. By \eqref{dist_rel_2}, $\inf K_{s_\epsilon}=\operatorname{dist}_{d_{s_\epsilon}}(x_0,A)<L+\epsilon/2$. Since $K_{s_\epsilon}$ is nonempty, its elements cannot all be at least $L+\epsilon/2$. Choose $y_\epsilon\in A$ with $d_{s_\epsilon}(x_0,y_\epsilon)<L+\epsilon/2$. For this point \eqref{dist_rel_1} gives}
\begin{gather}
	\tilde{d}(x_0,y_{\epsilon})<^{(\ref{dist_rel_1})}\rev{d_{s_\epsilon}}(x_0,y_{\epsilon})+\frac{\epsilon}{2}<L+\frac{\epsilon}{2}+\frac{\epsilon}{2}=L+\epsilon\nonumber
\end{gather}
From the above analysis, the proof is complete.
	\end{proof}
	An example that fulfills the assumption of Proposition \ref{dist_prop_3}, is the following:
	\begin{example}
		Let $X=\left\lbrace a,b,c\right\rbrace $ and we consider the following family $\left( d_s\right)_{s\in (0,1)} $ of pseudometrics on $X$, 
		\begin{gather}
			d_s\left(x,x \right)=0,\ \forall x\in X\nonumber\\
			d_s(a,b)=1=d_s(b,a),\  d_s(a,c)=2-s=d_s(c,a),\  d_s(b,c)=3-s=d_s(c,b)
		\end{gather}
		We observe that $\left( d_s\right)_{s\in (0,1)} $ \rev{is a decreasing family} of pseudo\rev{metrics that converge uniformly} \rev{to the pseudometric} $\tilde{d}$ on $X$, where  $\tilde{d}$ is defined as 
		\begin{gather}
			\tilde{d}\left(x,x \right)=0,\ \forall x\in X\nonumber\\
			\tilde{d}(a,b)=1=\tilde{d}(b,a),\  \tilde{d}(a,c)=2=\tilde{d}(c,a),\  \tilde{d}(b,c)=3=\tilde{d}(c,b)
		\end{gather}
		For the set $\rev{A:=\{b\}}$ and $x_0:=a$ \rev{we obtain} $\rev{\operatorname{dist}_{d_s}}\left( x_0,A\right)=\inf\left\lbrace d_s\left( a,b\right) \right\rbrace =1\xrightarrow{s\to 0^+}1.  $ Also, we have $d_s(a,b)=1, \forall s\in (0,1)$. Therefore, the assumption of Proposition \ref{dist_prop_3} is satisfied.		
	\end{example}
	
	\begin{prop}\label{dist_prop_4}
		Let $ (X,d_s)_{s\in S} $ be a family of pseudometric spaces such that $ d_s\xrightarrow{\text{uf.}}\tilde{d} $ on $ X\times X,\ A\subset X $ and $ x_0\in X. $ The following hold:
		\begin{itemize}
			\item [(i)] If $ \forall\delta>0,\exists s_{\delta}\in (0,\delta)\cap S, dist_{d_{s_{\delta}}}(x_0,A)=0, $ then $ x_0\in\overline{A}^{(\tilde{d})} $.
			\item [(ii)] If $\forall\delta>0,\exists s_{\delta}\in (0,\delta)\cap S, dist_{d_{s_{\delta}}}(x_0,A\setminus\{x_0\})=0, $ then $ x_0\in acc(A)^{(\tilde{d})} $.
			\item [(iii)] If $ \forall\delta>0,\exists s_{\delta}\in (0,\delta)\cap S, dist_{d_{s_{\delta}}}(x_0,A)=0,\ $ and $ dist_{d_{s_{\delta}}}(x_0,X\setminus A)=0, $ then $ x_0\in\rev{\partial A}^{(\tilde{d})} $.
		\end{itemize}
	\end{prop}
	\begin{proof}
		\begin{itemize}
			\item[(i)] From the assumption $ (i), $ using a \rev{well-known} result\footnote{Let $ (X,d) $ be a pseudometric space, $ \rev{A\subset X} $ and $ x_0\in X. $ Then $ x_0\in \bar{A}^{(d)} $, iff $ dist_d(x_0,A)=0. $} that relates the distance of \rev{a point from a given set to} its closure, \rev{we obtain} that
			\begin{gather}
				 \forall\delta>0,\exists s_{\delta}\in (0,\delta)\cap S, x_0\in \bar{A}^{(d_{s_{\delta}})}
			\end{gather} 
		\rev{Using Proposition} $ \ref{topo_1}\ (i) $, we obtain that $ x_0\in\bar{A}^{(\tilde{d})}. $
			\item[(ii)]From the assumption $ (ii), $ using a \rev{well-known} result\footnote{Let $ (X,d) $ be a pseudometric space, $ \rev{A\subset X} $ and $ x_0\in X. $ Then $ x_0\in acc(A)^{(d)} $, iff $ dist_d(x_0,A\setminus\{x_0\})=0. $} that relates the distance of a given \rev{a point from a given set to} \rev{its set of accumulation points,} \rev{we obtain} that
			\begin{gather}
				\forall\delta>0,\exists s_{\delta}\in (0,\delta)\cap S, x_0\in acc(A)^{(d_{s_{\delta}})}.
			\end{gather} 
			\rev{Using Proposition} $ \ref{topo_1}\ (ii) $, we obtain that $ x_0\in acc(A)^{(\tilde{d})}. $
			\item[(iii)] From the assumption $ (iii), $ using a \rev{well-known} result\footnote{Let $ (X,d) $ be a pseudometric space, $ \rev{A\subset X} $ and $ x_0\in X. $ Then $ x_0\in \partial A^{(d)} $, iff $ dist_d(x_0,A)=0 $ and $ dist_d(x_0,X\setminus A)=0. $} that relates the distance of \rev{a point from a given set to} its boundary, \rev{we obtain} that
			\begin{gather}
				\forall\delta>0,\exists s_{\delta}\in (0,\delta)\cap S, x_0\in \partial A^{(d_{s_{\delta}})}.
			\end{gather} 
			\rev{Using Proposition} $ \ref{topo_1}\ (iv) $, we obtain that $ x_0\in \partial A^{(\tilde{d})}. $
		\end{itemize}
	\end{proof}

	
	\section*{Continuous functions between pseudometric spaces}
	\begin{defn}
		Let $ (X,d), (Y,\rho) $ be pseudometric spaces, $ f:X\to Y $ be a map and $ x_0\in X. $ We call that $ f $ is $ (d,\rho)- $\emph{(pointwise) continuous} at $ x_0, $ iff,
		\begin{gather}
			\forall\epsilon>0,\exists\delta=\delta(x_0,\epsilon)>0,\ \forall x\in X,\ d(x,x_0)<\delta\Longrightarrow \rho\left(f(x),f(x_0) \right)<\epsilon\nonumber
		\end{gather}
	\end{defn}
	\begin{prop}\label{cont_prop_1}
		Let $ (X,d^X_s)_{s\in S_1},(Y,d^Y_s)_{s\in S_2} $ be families of pseudometric spaces such that $ d^X_s\xrightarrow{\text{pw.}} d^X $ on $ X\times X $ and $ d^Y_s\xrightarrow{\text{pw.}} d^Y $ on $ Y\times Y $. Moreover, let $ f:X\to Y $ be a function and $ x_0\in X. $ We assume that there exist, $ s_1\in S_1,\ s_2\in S_2 $, such that the following hold:
		\begin{itemize}
			\item [(i)] $ d^X_{s_1}(x_0,x)\leq d^X(x_0,x),\ \forall x\in X $ and $ d^Y\left( f(x_0),y\right) \leq d^Y_{s_2}\left( f(x_0),y\right) ,\ \forall y\in Y $.
			\item [(ii)] The function $ f $ is $ \left( d^X_{s_1},d^Y_{s_2}\right) - $continuous at $ x_0 $.
		\end{itemize}
		then $ f $ is $ \left( d^X,d^Y\right) -$continuous at $ x_0. $
	\end{prop}
	\begin{proof}
		Let $ \epsilon>0. $ Since $ f:X\to Y $ is $ \left(d^X_{s_1},d^Y_{s_2} \right)-  $continuous at $ x_0, $ it follows that 
		\begin{gather}
			\exists\delta(\epsilon,x_0)>0,\forall x\in B_{d^X_{s_1}}\left(x_0,\delta \right), d_{s_2}^Y\left(f(x),f(x_0) \right)<\epsilon\label{conti_rel_1}  
		\end{gather}
	We notice that, for every $ x\in B_{d^X}\left(x_0,\delta \right)  $, it holds from assumption $ (i) $, that $ x\in B_{d^X_{s_1}} \left(x_0,\delta \right). $ Therefore, from $ (\ref{conti_rel_1}) $ it holds that
	\begin{gather}
		d^Y\left(f(x),f(x_0) \right)\leq^{(i)} d_{s_2}^Y\left(f(x),f(x_0) \right)<^{(\ref{conti_rel_1})} \epsilon
	\end{gather}
Consequently, $ f:X\to Y $ is $ \left(d^X,d^Y \right)-$continuous at $ x_0. $
	\end{proof}
	An example that \rev{fulfills} the assumption of Proposition \ref{cont_prop_1} is the following:
	\begin{example}
		Let us take $X=Y=[0,1]$ and define for $s\in S:=(0,1)$ the following families of pseudometrics:
		\begin{gather}
			d_s^X(x,y):=(1-s)\abs{x-y},\ \forall x,y\in X\nonumber\\
			d_s^Y(x,y):=(1+s)\abs{x-y},\ \forall \rev{x,y\in Y}\nonumber
		\end{gather}
		where we infer that $\left(d_s^X \right)_{s\in S} $ \rev{is a decreasing family} of pseudo\rev{metrics that converges uniformly} to $d^X:=\rho_{\abs{\cdot}}$ on $X$ and $\left(d_s^Y \right)_{s\in S} $ \rev{is an increasing family} of pseudo\rev{metrics that converges uniformly} to $d^Y:=\rho_{\abs{\cdot}}$ on $Y$. Now we consider the function $f:X\to Y$, with $ f(x):=x,\ x\in X$ and we take the point $x_0:=0.$ We verify that $f$ is $\left( d^X_{\frac{1}{2}},d^Y_{\frac{1}{2}}\right)-$continuous at $x_0$. Indeed, since $ d^X_{\frac{1}{2}}\sim d^X$ and $ d^Y_{\frac{1}{2}}\sim d^Y$ and from the fact that  $f $ is $\left( d^X,d^Y\right)-$continuous at $x_0$, we infer that $f$ is $\left( d^X_{\frac{1}{2}},d^Y_{\frac{1}{2}}\right)-$continuous at $x_0$, as well. 
		
	\end{example}
	\begin{corollary}\label{cont_cor}
		Let $ \left( X,d^X_s\right) _{s\in S_1}$, be a decreasing family of pseudometric spaces and $\left( Y,d^Y_s\right) _{s\in S_2} $ be an increasing family of pseudometric spaces such that $ d^X_s\xrightarrow{\text{pw.}} d^X $ on $ X\times X $ and $ d^Y_s\xrightarrow{\text{pw.}} d^Y $ on $ Y\times Y $. Moreover, let $ f:X\to Y $ be a function and $ x_0\in X, $ such that $ f $ is $ \left(d^X_{s_1},d^Y_{s_2} \right)-$continuous at $ x_0 $ for some $ (s_1,s_2)\in S_1\times S_2.$ Then, $ f $ is $\left(d^X,d^Y \right)-$continuous at $ x_0. $ 
	\end{corollary}
	\begin{proof}
		From the assumptions of corollary, \rev{we obtain} that 
		\begin{gather}
			d^X(x,y)=\lim_{s\to 0^+}d_s^X(x,y)=\sup_{s\in S_1}\rev{d_s^X(x,y)}\geq \rev{d_s^X(x,y)},\ \forall s\in S_1,\ \forall x,y\in X\nonumber\\
			d^Y(x,y)=\lim_{s\to 0^+}d_s^Y(x,y)=\inf_{s\in S_2}\rev{d_s^Y(x,y)}\leq \rev{d_s^Y(x,y)},\ \forall s\in S_2,\ \forall x,y\in Y\nonumber
		\end{gather}
	Therefore, $ d^X_{s_1}(x_0,x)\leq d^X(x_0,x),\ \forall x\in X $ and $ d^Y\left( f(x_0),y\right) \leq d^Y_{s_2}\left( f(x_0),y\right) ,\ \forall y\in Y $. As we see now, the assumptions of Proposition \ref{cont_prop_1} are fulfilled, and the proof is complete.
	\end{proof}
	\begin{prop} [Sequential Criterion for pointwise continuity]\label{cont_prop_2}
		Let $ (X,d_s)_{s\in S} $ be a family of pseudometric spaces such that $ d_s\xrightarrow{\text{uf.}}\tilde{d} $ on $ X $. Moreover, let $ (Y,d_Y) $ be a pseudometric space, $ f:X\to Y $ be a function and $ x_0\in X. $
		\begin{itemize}
			\item[(a)] If $ f $ is $ (\tilde{d},d_Y)- $continuous at $ x_0, $ then for every sequence $ (x_n)_{n\in\N}\subset X $
			\begin{gather}
				  \left( \forall \delta>0,\exists s_{\delta}\in(0,\delta)\cap S, x_n\xrightarrow{d_{s_{\delta}}}x_0\right) \Longrightarrow f(x_n)\xrightarrow{d_Y}f(x_0)\nonumber
			\end{gather}
			\item[(b)] If for every sequence $ (x_n)_{n\in\N}\subset X $ \rev{the following condition holds}
			\begin{gather}
\rev{\forall s\in S,\quad \bigl(x_n\xrightarrow{d_s}x_0\ \Longrightarrow\ f(x_n)\xrightarrow{d_Y}f(x_0)\bigr)}\label{cont_rel_1}
			\end{gather}
			and \rev{one of the following conditions holds},
			\begin{itemize}
				\item[(i)] $ \exists s^*\in S,\ d_{s^*}(x_0,y)\leq \tilde{d}(x_0,y),\ \forall y\in X $
				\item[(ii)] The family $ (d_s)_{s\in I_{\tilde{s}}} $ is decreasing, where $ I_{\tilde{s}}:=(0,\tilde{s})\subset S $ with $ \tilde{s}\in(0,\infty] $
			\end{itemize}
			then $ f $ is $ (\tilde{d},d_Y)- $continuous at $ x_0. $
		\end{itemize}
	\end{prop}
	\begin{proof}
		\begin{itemize}
			\item[(a)] Let $ f $ be $ (\tilde{d},d_Y)- $continuous at $ x_0 $ and let $ (x_n)_{n\in\N} $ be \rev{an arbitrary} sequence such that
			\begin{gather}
				\forall \delta>0,\exists s_{\delta}\in(0,\delta)\cap S, x_n\xrightarrow{d_{s_{\delta}}}x_0.
			\end{gather} 
		\rev{Using Proposition} $ \ref{prop_2}(ii) $, we conclude that $ x_n\xrightarrow{\tilde{d}} x_0.$ Consequently, from the sequential criterion for pointwise continuity in pseudometric spaces, we obtain that $ f(x_n)\xrightarrow{d_Y}f(x_0). $ 
			\item[(b)] \rev{Suppose that the condition} $ (\ref{cont_rel_1}) $ holds. We suppose the opposite of what we seek to prove. \rev{That is,} $ f $ is not $ (\tilde{d},d_Y)- $continuous at $ x_0. $ Therefore,
			\begin{gather}
				\exists\epsilon_0>0,\forall\delta>0,\exists x_{\delta}\in X\ \text{such that}\ \tilde{d}(x_{\delta},x_0)<\delta\ \text{and}\ d_Y\left( f(x_{\delta}),f(x_0)\right)\geq \epsilon_0. \label{cont_rel_2}
			\end{gather}
\rev{For each $n\in\N$, take $\delta=1/n$ in \eqref{cont_rel_2} and choose $x_n\in X$ such that
\[
 \tilde d(x_n,x_0)<1/n,\qquad d_Y(f(x_n),f(x_0))\ge\epsilon_0.
\]
The first inequality gives $x_n\xrightarrow{\tilde d}x_0$. Consider the two hypotheses separately.}
		\begin{itemize}
			\item \rev{Suppose that the assumption} $ (i) $ holds. \rev{From Proposition} $ \ref{prop_3}(i) $ it follows that $ x_n\xrightarrow{d_{s^*}}x_0 $. Using now the condition $ (\ref{cont_rel_1}) $, we obtain $ f(x_n)\xrightarrow{d_Y}f(x_0) $ where the last \rev{contradicts} $ (\ref{cont_rel_2}). $
			\item \rev{Suppose that the assumption} $ (ii) $ holds. \rev{From Proposition} $ \ref{prop_3}(ii) $ it follows that $ x_n\xrightarrow{d_{s}}x_0,\ \forall s\in I_{\tilde{s}}. $ Selecting $ \bar{s}\in I_{\tilde{s}}, $ \rev{we obtain} that $ x_n\xrightarrow{d_{\bar{s}}}x_0 $. Repeating the procedure we did in the previous case, we arrive at a contradiction.
		\end{itemize}
	From the above analysis, \rev{we conclude that} $ f $ is $ (\tilde{d},d_Y)- $continuous at $ x_0. $
		\end{itemize}
	\end{proof}
	
	
	\section*{Special Sets in pseudometric spaces}
	\begin{defn}[Special sets in pseudometric spaces]
		Let $ (X,d) $ be a pseudometric space.
		\begin{itemize}
			\item[(i)] \rev{A set $A\subset X$} is called $ d-$\emph{dense} iff $ \overline{A}^{(d)}=X. $
			\item[(ii)] The pseudometric space $ (X,d) $ is called $ d-$\emph{separable} iff there exists a countable\footnote{A set $ A $ is called \emph{countable}, iff it is finite or countably infinite.} set $ A\subset X $ which is $ d-$dense.\\
			In particular, a set $ B\subset X $ is called $ d- $\emph{separable} iff the pseudometric subspace $ (B,d_B) $ is $ d_B- $separable.  
\rev{Here $d_B=d|_{B\times B}$.}
		\end{itemize}
	\end{defn}
	\begin{prop}\label{sp_1_1}
		Let $ (X,d_s)_{s\in S} $ be a increasing family of pseudometric spaces such that $ d_s\xrightarrow{\text{pw.}}\tilde{d} $ on $ X\times X,\ \text{and}\ A\subset X. $ If $A$ is $d_{s^*}-$dense in $X$, for some $s^*\in S$, then $A$ is $\tilde{d}-$dense in $X$.		
	\end{prop}
	\begin{proof}
		It is sufficient to prove that $ X\subset \bar{A}^{\left(\tilde{d}\right)} $. Let $ x_0\in X $ be \rev{chosen arbitrarily}. Since  $A$ is $d_{s^*}-$dense in $X$, there exists $\left(x_n \right)_{n\in\N}\subset A $, such that $x_n\xrightarrow{d_{s^*}}x_0$. Using now Proposition \ref{prop_2} (i), it follows that $x_n\xrightarrow{\tilde{d}}x_0$. \rev{That is,} $x_0\in \overline{A}^{\left(\tilde{d}\right)}$. Therefore, $ \overline{A}^{\left(\tilde{d}\right)}=X$.
	\end{proof}
	\begin{corollary}\label{incr_separability}
		Let $ (X,d_s)_{s\in S} $ be a increasing family of pseudometric spaces such that $ d_s\xrightarrow{\text{pw.}}\tilde{d} $ on $ X\times X,\ \text{and}\ A\subset X. $ If $X$ is $d_{s^*}-$separable, for some $s^*\in S$, then $X$ is $\tilde{d}-$separable.
	\end{corollary}
	\begin{proof}
		Let $\left(X,d_{s^*} \right) $ be a separable, for some $s^*\in S$. Then, there exists $A\subset X$ countable and $d_{s^*}-$dense. Using Proposition \ref{sp_1_1}, we infer that  $A$ is $\tilde{d}-$dense in $X$. Therefore, $\left(X,\tilde{d} \right) $ is separable.
	\end{proof}
	\begin{prop}\label{sp_1}
		Let $ (X,d_s)_{s\in S} $ be a family of pseudometric spaces such that $ d_s\xrightarrow{\text{uf.}}\tilde{d} $ on $ X\times X,\ \text{and}\ A\subset X. $ If the following condition holds,
		\begin{gather}
			\forall\delta>0,\exists s_{\delta}\in (0,\delta)\cap S,\ A\ \text{is}\ d_{s_{\delta}}-\text{dense in}\ X,
		\end{gather}
		then $ A $ is $ \tilde{d} $-dense in $ X. $
	\end{prop}
	\begin{proof}
		It is sufficient to prove that $ X\subset \bar{A}^{(\tilde{d})} $. Let $ x_0\in X $ be \rev{chosen arbitrarily}. From the assumption, it holds that
		\begin{gather}
			\forall\delta>0,\exists s_{\delta}\in (0,\delta)\cap S,\ \bar{A}^{(d_{s_{\delta}})}=X
		\end{gather}
		therefore, for every $ \delta>0, $ there exists $ s_{\delta}\in (0,\delta)\cap S $ such that $ x_0\in \bar{A}^{(d_{s_{\delta}})}. $ \rev{Using Proposition} $ \ref{topo_1}(i) $, it follows that $ x_0\in \bar{A}^{\tilde{d}}.  $ Consequently, $ X\subset \bar{A}^{(\tilde{d})}, $ thus $ A $ is $ \tilde{d}- $dense in $ X. $
	\end{proof}
	
	\begin{prop}\label{sp_2}
		Let $ (X,d_s)_{s\in S} $ be a family of pseudometric spaces such that $ d_s\xrightarrow{\text{uf.}}\tilde{d} $ on $ X\times X$. If there exists $ s^*\in S $ such that the pseudometric space $ (X,d_{s^*}) $ is separable and for every $ \delta>0, $ there exists $ s_{\delta}\in(0,\delta)\cap S $ such that $ d_{s_{\delta}}\sim d_{s^*}, $ then $ (X,\tilde{d}) $ is separable pseudometric space.
	\end{prop}
	\begin{proof}
		Let $ (X,d_{s^*}) $ be a separable metric space. Therefore, there exists a countable set $ A\subset X $ which is $ d_{s^*}- $ dense in $ X $. Since for every $ \delta>0, $ there exists $ s_{\delta}\in(0,\delta)\cap S $ such that $ d_{s_{\delta}}\sim d_{s^*}$ and in addition, \rev{density} is preserved under equivalent pseudometrics, \rev{we obtain that} for every $ \delta>0, $ there exists $ s_{\delta}\in(0,\delta)\cap S $ such that the set $ A $ is $ d_{s_{\delta}}-$dense in $ X. $ Applying now the Proposition \ref{sp_1}, \rev{we obtain} that $ A $ is $ \tilde{d}-$dense in $ X $ as well. Consequently, we proved that $ X $ contains a countable and $ \tilde{d}-$dense subset, thus $ (X,\tilde{d}) $ is separable.
	\end{proof}
	An example that fulfills the assumptions of Propositions \ref{sp_1}, \ref{sp_2} is the following:
	\begin{example}
		\rev{Fix $X=\R$ and define} the family $d_s:\R\times\R\to\R,\ s\in S:=(0,1)$ as $d_s(x,y):=\abs{x-y},$ if $s\in S$ is irrational and $d_s(x,y):=\rev{\abs{x-y}+s\,\mathbf{1}_{\{x\ne y\}},} $ if $s\in S$ is rational. We infer that $d_s$ converges uniformly to $\tilde{d}:=\rho_{\abs{\cdot}}$ on $\R$. We consider the set $\rev{A:=\Q}$ which is dense with respect to $\tilde{d}.$ Then, for every $\delta>0$, we select an irrational number $s_{\delta}\in (0,\delta)\cap S$, where we infer that the set $A$ is $d_{s_{\delta}}-$dense, since $d_{s_{\delta}}=\tilde{d}. $ Therefore, the assumption of Proposition \ref{sp_1} is satisfied. Moreover, we see that for an irrational number $s^*\in S$, that $\left( X, d_{s^*}\right)  $ is separable and again using the argument of the density of irrational numbers, we infer that for every $\delta>0$, there exists $s_{\delta}$ irrational in $(0,\delta)\cap S$ such that $d_{s_{\delta}}\sim d_{s^*}$ since $d_{s_{\delta}}=d_{s^*}. $ Therefore, the assumption of Proposition \ref{sp_2} is satisfied.
\rev{The indicator $\mathbf{1}_{\{x\ne y\}}$ is the discrete metric. Its nonnegative multiple can be added to the usual distance without violating the triangle inequality. Thus every $d_s$ is a metric, and $\sup_{x,y}|d_s(x,y)-|x-y||\le s$. For rational $s$ the ball of radius $s$ at an irrational point misses $\Q$, whereas for irrational $s$ density is ordinary Euclidean density.}
	\end{example}
	\section*{Cauchy sequences and completeness in pseudometric spaces}
	\begin{defn}[Cauchy sequences and \rev{completeness}]
		Let $ (X,d) $ be a pseudometric space and $ (x_n)_{n\in\N}\subset X $ be a sequence.
		\begin{itemize}
			\item The sequence $ (x_n)_{n\in\N} $ is called $ d- $\emph{Cauchy} iff
			\begin{gather}
				\forall\epsilon>0, \exists n_0=n_0(\epsilon)\in\N,\forall n,m\geq n_0, d(x_n,x_m)<\epsilon\nonumber
			\end{gather}
			\item The pseudometric space $ (X,d) $ is \rev{called $d$-\emph{complete} if and only if every} $ d- $Cauchy sequence is $ d- $convergent.\\
			In particular, \rev{a subset $A$ of $X$ is called $d$-complete if and only if} the pseudometric subspace $ (A,d_A) $ is $ d_A- $complete.
		\end{itemize}
	\end{defn}
	\begin{prop}\label{prop_Cau_0}
		Let $ (X,d_s)_{s\in S} $ be a family of pseudometric spaces such that $ d_s\xrightarrow{\text{uf.}}\tilde{d} $ on $ X\times X $ and $ (x_n)_{n\in\N}\subset X. $ If the following condition holds
		\begin{gather}
			\forall\delta>0,\exists s^*\in(0,\delta)\cap S,\ (x_n)_{n\in\N}\ d_{s^*}-\text{Cauchy},
		\end{gather}
		then $  (x_n)_{n\in\N} $ is $ \tilde{d} $-Cauchy.
	\end{prop}
	\begin{proof}
		Let $ \epsilon>0. $ \rev{Since} $ \rev{d_s}\xrightarrow{\text{uf.}}\tilde{d} $ on $ X\times X$, \rev{there is a uniform estimate}
		\begin{gather}
			\exists\delta(\epsilon)>0,\ \forall s\in (0,\delta)\cap S,\forall x,y\in X, \abs{d_s(x,y)-\tilde{d}(x,y)}<\frac{\epsilon}{2}\label{prop_Cau_rel_1}
		\end{gather}
		From the assumption, there exists $ s^*\in (0,\delta)\cap S $ such that $ \ (x_n)_{n\in\N}$ is $ d_{s^*}-$Cauchy. Therefore, 
		\begin{gather}
			\exists n_0(\epsilon)\in\N,\ \forall n,m\geq n_0, d_{s^*}(x_n,x_m)<\frac{\epsilon}{2}\label{prop_Cau_rel_2}
		\end{gather}
		Combining $ \left( \rev{\ref{prop_Cau_rel_1}}\right)  $ and $ \left( \rev{\ref{prop_Cau_rel_2}}\right)  $, \rev{we obtain that} for every $n,m\geq n_0,  $
		\begin{gather}
			\tilde{d}(x_n,x_m)<^{(\ref{prop_Cau_rel_1})}d_{s^*}(x_n,x_m)+\frac{\epsilon}{2}<^{(\ref{prop_Cau_rel_2})}\frac{\epsilon}{2}+\frac{\epsilon}{2}=\epsilon
		\end{gather}
		Consequently, $ \ (x_n)_{n\in\N} $ is $  \tilde{d}-$Cauchy.
	\end{proof}
	An example that fulfills the assumption of Proposition \ref{prop_Cau_0}, is the following:
	\begin{example}
		Let $X=\R$. We define the following family $\left(d_s \right)_{s\in S}, S:=(0,1] $ of pseudometrics on $X$,
		\begin{gather}
			d_s(x,y):=\begin{cases}
				\min\left\lbrace 1,\abs{x-y} \right\rbrace,\ \rev{s=1/k\text{ for some }k\in\N}\nonumber\\
				 \min\left\lbrace 1,\abs{x-y} \right\rbrace+s \rho(x,y),\ \text{otherwise}\nonumber
			\end{cases}
		\end{gather} 
		where $\rho:X\times X\to\R$ is the discrete metric. We observe that $\left(d_s \right)_{s\in S} $ converges uniformly to $\tilde{d}(x,y):=\min\left\lbrace 1,\abs{x-y} \right\rbrace $ on $X.$ Moreover, considering the sequence $x_n:=\frac{1}{n},\ n\in\N$, we obtain that $(x_n)_{n\in\N}$ is $d_{\frac{1}{k}}-$Cauchy, $k\in\N$. Therefore, for every $\delta>0$, we select \rev{sufficiently large} $k\in\N$ such that $s_{\delta}=\frac{1}{k}<\delta$. 
	\end{example}
	Next we provide an inverse type result, in the sense that we consider a sequence to be Cauchy with respect to the limit pseudometric $\tilde{d}.$
	\begin{prop}\label{prop_Cau}
		Let $ (X,d_s)_{s\in S} $ be a family of pseudometric spaces such that $ d_s\xrightarrow{\text{pw.}}\tilde{d} $ on $ X\times X $, $ (x_n)_{n\in\N}\subset X $ with $ (x_n)_{n\in\N}\ \tilde{d}- $Cauchy. If \rev{one of the following conditions holds}:
		\begin{itemize}
			\item[(i)] $ \exists s^*\in S,\ d_{s^*}(x,y) \leq\tilde{d}(x,y),\ \forall x,y\in X$
			\item[(ii)] The family $ (d_s)_{s\in I_{\tilde{s}}} $ is decreasing, where $ I_{\tilde{s}}:=(0,\tilde{s})\subset S $ with $ \tilde{s}\in(0,\infty]. $ \rev{That is,}
			\begin{gather}
				\forall s_1,s_2\in I_{\tilde{s}},\ \forall x,y\in X, s_1<s_2\Longrightarrow d_{s_1}(x,y)\geq d_{s_2}(x,y)\nonumber
			\end{gather}
		\end{itemize}
		then
		\begin{itemize}
			\item If the assumption $ (i) $ holds, then $ \rev{(x_n)_{n\in\N}\text{ is }d_{s^*}-} $Cauchy
			\item If the assumption $ (ii) $ holds, then $ \rev{(x_n)_{n\in\N}\text{ is }d_s}$- Cauchy, $\forall s\in I_{\tilde{s}}  $
		\end{itemize}
	\end{prop}
	\begin{proof}
		Initially, we suppose that the assumption $ (i) $ holds. We consider \rev{arbitrarily an} $ \epsilon>0. $ Due to the fact that $ (x_n)_{n\in\N} $ is $ \tilde{d}-$ Cauchy, it follows that
		\begin{gather}
			\exists n_0(\epsilon)\in\N,\ \forall n,m\geq n_0,\ \tilde{d}(x_n,x_m)<\epsilon\label{prop_Cau_2_rel_1}
		\end{gather}
		At the same time, from the assumption $ (i) $ \rev{we obtain} that, $ \forall n,m\geq n_0 $
		\begin{gather}
			d_{s^*}(x_n,x_m)\leq \tilde{d}(x_n,x_m)<^{(\ref{prop_Cau_2_rel_1})}\epsilon
		\end{gather}
		Therefore, $  (x_n)_{n\in\N}  $ is $ d_{s^*}- $Cauchy. Next, we suppose that the assumption $ (ii) $ holds. First, we observe that for every $ x,y\in X $ fixed, the following holds
		\begin{gather}
			\tilde{d}(x,y):=\lim_{s\to 0^+}d_s(x,y)=\lim_{s\to 0^+,\ s\in I_{\tilde{s}}}d_s(x,y)=^{(\text{assum.} (ii))}\sup_{s\in I_{\tilde{s}}}d_s(x,y)
		\end{gather}
		\rev{Consequently,} $ \forall s\in I_{\tilde{s}},\ \forall x,y\in X,\ \tilde{d}(x,y)\geq d_s(x,y). $ For every  $ s\in I_{\tilde{s}} $ we apply the previous procedure as we did for the assumption $ (i) $ and \rev{we obtain} that, for every $ s\in I_{\tilde{s}},$ the sequence $ (x_n)_{n\in\N} $ is $ d_s-$Cauchy.
	\end{proof}
	
	\begin{prop}\label{prop_Cau_2}
		Let $ (X,d_s)_{s\in S} $ be \rev{a family of pseudometric spaces whose pseudometrics induce the same topology on $X$} such that $ d_s\xrightarrow{\text{uf.}}\tilde{d} $ on $ X\times X $. Moreover, if \rev{one of the following conditions holds}:
		\begin{itemize}
			\item[(i)] There exists $ s^*\in S, $ such that $ (X,d_{s^*}) $ is complete and $  d_{s^*}(x,y) \leq\tilde{d}(x,y),\ \forall x,y\in X$
			\item[(ii)] The family $ (d_s)_{s\in I_{\tilde{s}}} $ is decreasing, where $ I_{\tilde{s}}:=(0,\tilde{s})\subset S $ with $ \tilde{s}\in(0,\infty]. $ \rev{That is,}
			\begin{gather}
				\forall s_1,s_2\in I_{\tilde{s}},\ \forall x,y\in X, s_1<s_2\Longrightarrow d_{s_1}(x,y)\geq d_{s_2}(x,y)\nonumber
			\end{gather}
			and $ (X,d_s)_{s\in I_{\tilde{s}}} $ be complete pseudometric spaces,
		\end{itemize}
		then $ (X,\tilde{d}) $\rev{ is a complete pseudometric space}.
	\end{prop}
	\begin{proof}
		Let $ (x_n)_{n\in\N}\subset X $ be a $ \tilde{d}-$Cauchy sequence. \rev{Suppose that hypothesis} $ (i) $ holds. Then,  from Proposition \ref{prop_Cau}(i), \rev{it follows that} $ (x_n)_{n\in\N} $ is $ d_{s^*}-$Cauchy. Moreover, from the assumption, since $ (X,d_{s^*}) $ is complete, \rev{there exists $x_0\in X$} such that $x_n\xrightarrow{d_{s^*}}x_0. $  \rev{Since} $ (d_s)_{s\in S} $ \rev{consists of} equivalent pseudometrics, we \rev{deduce} that $ x_n\xrightarrow{d_s}x_0,\ \forall s\in S. $ \rev{Using Proposition} \rev{\ref{prop_2}(ii)} \rev{we obtain} that $ x_n\xrightarrow{\tilde{d}}x_0. $ Consequently, we proved that every $ \tilde{d}- $Cauchy sequence is $ \tilde{d}- $convergent. Therefore, $ (X,\tilde{d}) $ is complete.\\
		Next, let us suppose that the assumption $ (ii) $ holds. We select \rev{an arbitrary} point $ \hat{s}\in I_{\tilde{s}}. $ Moreover, from the assumption $ (ii) $ we know that the space $ (X,d_{\hat{s}}) $ is complete. From the fact that $ (d_s)_{s\in I_{\tilde{s}}} $ is decreasing, we obtain that $ d_{s}(x,y)\leq\tilde{d}(x,y),\ \forall x,y\in X. $ \rev{In particular,} $ d_{\hat{s}}(x,y)\leq\tilde{d}(x,y),\ \forall x,y\in X. $ Hence, we can apply the same procedure, as we did in the previous case for the assumption $ (i). $ \rev{This completes the proof}.
	\end{proof}
	An example that fulfills the assumptions $(i), (ii)$ of Proposition \ref{prop_Cau_2}, is the following:
\begin{example}
	Let $X=\R$. We define the following decreasing family $\left(d_s \right)_{s\in S}, S:=(0,1) $ of pseudometrics on $X$ \rev{by setting} $d_s(x,y):=(1-s)\min\left\lbrace 1,\abs{x-y} \right\rbrace $, \rev{which converges uniformly} to $\tilde{d}(x,y):=\min\left\lbrace 1,\abs{x-y}\right\rbrace $ on $\R$. \rev{First observe that} for every $s\in S$, the space $(X,d_s)$ is complete. 
\rev{Fix $s\in(0,1)$. If $(x_n)$ is $d_s$-Cauchy, then for each $0<\eta<1$ its tails satisfy $d_s(x_m,x_n)<(1-s)\eta$. This implies $|x_m-x_n|<\eta$. Euclidean completeness gives $x\in\R$ with $x_n\to x$, and $d_s(x_n,x)\le(1-s)|x_n-x|\to0$.}
\end{example}
	\begin{defn}[Contraction]
		Let $ (X,d_X) ,(Y,d_Y)$ \rev{be pseudometric spaces and} $ f:X\to Y $ be a map. The map $ f $ is called $ (d_X,d_Y) $-\emph{contraction} iff, 
		\begin{gather}
			\exists c\in[0,1),\ \forall x,y\in X,\ d_Y\left(f(x),f(y) \right)\leq c\ d_X(x,y) \nonumber
		\end{gather}
	\end{defn}
	\begin{prop}\label{prop_Cau_3}
		Let $ (X,d_s)_{s\in S} $ be a family of pseudometric spaces such that $ d_s\xrightarrow{\text{pw.}}\tilde{d} $ on $ X\times X $, and let $ (Y,d_Y) $ be a pseudometric space as well. If the family $ (d_s)_{s\in I_{\tilde{s}}} $ is decreasing and the map $ f:X\to Y $ is $ \left( d_{s^*},d_Y\right)-$ contraction for some $ s^*\in I_{\tilde{s}}, $ then $ f $ is $ \left( \tilde{d},d_Y\right)-$contraction.
	\end{prop}
	\begin{proof}
		Since the map $ f:X\to Y $ is $ \left( d_{s^*},d_Y\right)-$ contraction for some $ s^*\in I_{\tilde{s}}, $ it follows that there exists $ c^*\in [0,1) $ such that
		\begin{gather}
			d_Y\left( f(x),f(y)\right)\leq c^* d_{s^*}(x,y),\ \forall x,y\in X\label{Cau_3_1}
		\end{gather}
		Moreover, from the fact that $ (d_s)_{s\in I_{\tilde{s}}} $ is a decreasing family of pseudometrics, it follows that for every $ s\in I_{\tilde{s}},\ $ $ \tilde{d}(x,y)\geq d_s(x,y),\ \forall x,y\in X $. Therefore, combining the last with $ (\ref{Cau_3_1}), $ \rev{we obtain} that
		\begin{gather}
			d_Y\left( f(x),f(y)\right)\leq^{(\ref{Cau_3_1})} c^* d_{s^*}(x,y)\leq c^*\tilde{d}(x,y),\ \forall x,y\in X
		\end{gather}
		Consequently, $ f:X\to Y $ is $ (\tilde{d},d_Y) $ contraction.
	\end{proof}
	An example that fulfills the assumption of Proposition \ref{prop_Cau_3} is the following:
	\begin{example}
		Let $X=Y=[0,1]$, $d_Y(x,y):=\abs{x-y}$ and $d_s(x,y):=(1-s)\abs{x-y}$ on $X$. We see that $\left( d_s\right)_{s\in(0,1)} $ is decreasing and converges uniformly to $\tilde{d}(x,y):=\abs{x-y}.$ Now, the function $f:X\to Y$ with $f(x):=\frac{x}{2},\ x\in X$ is $\left(d_{\frac{1}{4}}, d_Y \right)- $contraction. Indeed, for all $x,y\in X,$ it holds that
		\begin{gather}
			d_Y\left( f(x),f(y)\right)=\abs{f(x)-f(y)}=\frac{1}{2}\abs{x-y}=\frac{2}{3}\frac{3}{4}\abs{x-y}=\frac{2}{3}\rev{d_{1/4}(x,y)}. 
		\end{gather}
		Therefore, the map $ f$ is $\left(d_{\frac{1}{4}}, d_Y \right)- $contraction with $c=\frac{2}{3}<1.$
	\end{example}
	\begin{prop}[\rev{Fixed points and zero-distance classes}]\label{prop_Cau_4}
		Let $ X $ be a nonempty set, $ (X,d_s)_{s\in S} $ be a family of pseudometric spaces such that $ d_s\xrightarrow{\text{uf.}}\tilde{d} $ on $ X\times X $ and $ f:X\to X $ be a map. If the following hold:
		\begin{itemize}
			\item[(i)] The family $ (d_s)_{s\in I_{\tilde{s}}} $ is decreasing and the family $ (X,d_s)_{s\in I_{\tilde{s}}} $ consists of complete pseudometric spaces
			\item[(ii)] There exists $ s^*\in I_{\tilde{s}} $ \rev{such that $f$ is a $(d_{s^*},\tilde d)$-contraction, or, alternatively, a $(d_{s^*},d_{s^*})$-contraction.}
		\end{itemize}
\rev{then in the mixed case there is a $z\in X$ with $\tilde d(z,fz)=0$, unique up to $\tilde d$-distance zero. In particular, if $\tilde d$ is a metric, $z$ is the unique fixed point}\footnote{Let $ f:X\to X $ be a map and $ x_0\in X. $ The point $ x_0 $ is a \emph{fixed point} of $ f, $ iff $ f(x_0)=x_0. $}\rev{. In the self-contraction case the same assertions hold with $d_{s^*}$ in place of $\tilde d$.}
	\end{prop}
	\begin{proof}
\rev{Write $\rho=d_{s^*}$ and $d=\tilde d$. Decrease in $s$ gives $\rho(x,y)\le d(x,y)$ for all $x,y$. In the mixed case choose $0<c<1$ with $d(fx,fy)\le c\rho(x,y)$. It follows from Proposition \ref{prop_Cau_3} that $f$ is a $(d,d)$-contraction. Also $\rho(fx,fy)\le d(fx,fy)\le c\rho(x,y)$. In the alternative case the latter self-contraction estimate is the hypothesis. In both cases $(X,\rho)$ is complete.

Choose $x_0\in X$ and define $x_{n+1}=f(x_n)$. Induction gives $\rho(x_{n+1},x_n)\le c^n\rho(x_1,x_0)$ for $n\ge0$. For $m>n$ the triangle inequality and the geometric sum give
\[
 \rho(x_m,x_n)\le\sum_{j=n}^{m-1}\rho(x_{j+1},x_j)
 \le \frac{c^n}{1-c}\rho(x_1,x_0).
\]
Thus $(x_n)$ is $\rho$-Cauchy. Choose $x\in X$ with $\rho(x_n,x)\to0$. Then
\[
 \rho(x,fx)\le\rho(x,x_{n+1})+\rho(fx_n,fx)
 \le \rho(x,x_{n+1})+c\rho(x_n,x)\longrightarrow0.
\]
If $\rho(w,fw)=0$, the triangle inequality gives $\rho(x,w)\le\rho(fx,fw)\le c\rho(x,w)$, so $\rho(x,w)=0$. This proves existence and uniqueness of the fixed class for the self-contraction.\footnote{\rev{On a pseudometric space a contraction induces a map on the quotient by zero distance. A fixed class means $\rho(x,fx)=0$. On a two-point space with the zero pseudometric the interchange of the two points is a contraction without a literal fixed point. If the pseudometric separates points, the class consists of a single fixed point.}}

In the mixed case put $z=fx$. Since $\rho(x,fx)=0$, the mixed inequality gives $d(z,fz)=d(fx,f^2x)\le c\rho(x,fx)=0$. If also $d(w,fw)=0$, then
\[
 d(z,w)\le d(z,fz)+d(fz,fw)+d(fw,w)\le c\rho(z,w)\le c d(z,w).
\]
Hence $d(z,w)=0$. If $d$ separates points, $fz=z$ and $w=z$. The same separation argument applied to $\rho$ proves the final assertion in the alternative case.}
	\end{proof}
	\section*{Compactness in pseudometric spaces}
	\begin{defn}[Compactness]
		Let $ (X,d) $ be a pseudometric space. 
		\begin{itemize}
			\item A family of sets $ (K_i)_{i\in I} $ in $ X $, is \rev{called a \emph{cover}} of $ X $, iff $ X=\bigcup_{i\in I}K_i $. For every $ \tilde{I}\subset I $, the subfamily $ (K_i)_{i\in\tilde{I}} $ is \rev{called a \emph{subcover}} of $ X $ iff $ X=\rev{\bigcup_{i\in\tilde I}}K_i $
			\item A family of sets $ (K_i)_{i\in I} $ in $ X $, is called $ d-$\emph{open cover} of $ X $, iff $ (K_i)_{i\in I}  $ is cover of $ X $ and each set $ K_i,\ i\in I $ is $ d- $open
			\item The pseudometric space  $ (X,d) $ is called $ d-$\emph{compact} iff every $ d- $ open cover of $ X $ has a \emph{finite} subcover of $ X $.\\
			In particular, a set $ A\subset X $ is called $ d- $compact, iff the pseudometric subspace $ (A,d_A) $ is $ d_A- $compact.
		\end{itemize}
	\end{defn}
	\begin{prop}\label{compactness_r_1}
		Let $ (X,d_s)_{s\in S} $ be a family of pseudometric spaces such that $ d_s\xrightarrow{\text{pw.}}\tilde{d} $ on $ X\times X $ and $ A\subset X. $ We suppose that $ (d_s)_{s\in I_{\tilde{s}}} $ is an increasing family of pseudometrics and there exists $ s^*\in I_{\tilde{s}} $ such that $ A $ is $ d_{s^*}- $compact. Then, the set $ A $ is $ \tilde{d}- $compact.		
	\end{prop}
	\begin{proof}
		It is sufficient to prove that the set $ A $ is $ \tilde{d}- $sequentially compact. Let $ (x_n)_{n\in\N} $ be \rev{an arbitrary sequence in $A$.} Since $ A $ is $ d_{s^*}- $compact, it follows that $ A $ is $ d_{s^*}- $ sequentially compact. Therefore, there exists a subsequence $ (x_{k_n})_{n\in\N} $ of $ (x_n)_{n\in\N} $ such that $ x_{k_n}\xrightarrow{d_{s^*}}x_0\in A. $ From the assumption that $ (d_s)_{s\in I_{\tilde{s}}} $ \rev{is an increasing family} of pseudometrics, it follows \rev{from Proposition} \ref{prop_2} that $ x_{k_n}\xrightarrow{\tilde{d}}x_0. $ Consequently, $ A, $ is $ \tilde{d}- $sequentially compact, thus it is $ \tilde{d}-$compact. 
	\end{proof}
	An example that fulfills the assumption of Proposition \ref{compactness_r_1} is the following:
	\begin{example}
		Let $X=[0,1]$. We define the \rev{increasing} family of pseudometrics $d_s(x,y):=(1+s)\abs{x-y},\ s\in S:=(0,1)$, and as we can see, it converges uniformly to $\tilde{d}=\rho_{\abs{\cdot}}$, the usual metric. The set $A:=\left[ 0,\frac{1}{2}\right] $ is $d_s-$compact for all $s\in S.$ Therefore, the assumption of Proposition \ref{compactness_r_1} is satisfied.
 	\end{example}
	\begin{prop}
		Let $ (X,d_s)_{s\in S} $ be a family of pseudometric spaces such that $ d_s\xrightarrow{\text{uf.}}\tilde{d} $ on $ X\times X $ and let $ A\subset X. $ Moreover, we suppose that $ (d_s)_{s\in I_{\tilde{s}}} $ \rev{is a decreasing family} of equivalent pseudometrics. Then, the following hold
		\begin{itemize}
			\item[(i)] If the set $ A $ is $ \tilde{d}- $compact, then for every $ s\in I_{\tilde{s}} $, the set $ A $ is $ d_s-$compact.
			\item[(ii)] If there exists $ s^*\in I_{\tilde{s}} $ such that, the set $ A $ is $ d_{s^*}-$ compact, then $ A $ is $ \tilde{d}- $compact. 
		\end{itemize}
	\end{prop}
	\begin{proof}
		Since $ (d_s)_{s\in I_{\tilde{s}}} $ \rev{is a decreasing family} of equivalent pseudometrics, it follows from Corollary \ref{cor_2} \rev{applied on $I_{\tilde s}$}, that $ \tilde{d}\sim d_s,\ \forall s\in I_{\tilde{s}}. $ From the fact that \rev{compactness} is preserved under equivalent pseudometrics, the $ (i) $ and $ (ii) $ are obviously true.
	\end{proof}
	\section*{Pointwise and uniform convergence of a sequence of functions in pseudometric spaces}
	\begin{defn}
		Let $ X  $ be an arbitrary set and $ (Y,d_Y) $ be a pseudometric space. Moreover, let $ f_n:X\to Y,\ n\in\N $ be a sequence of functions and $ f:X\to Y $ be a function. We say that
		\begin{itemize}
			\item[(i)] the function $ f $ is a \emph{pointwise} limit of the sequence $ (f_n)_{n\in\N}, $ on $ X $ \rev{with respect to the} pseudometric $ d_Y $, (we denote this by $ f_n\xrightarrow[d_Y]{\text{pw.}} f $), iff
			\begin{gather}
				\forall\epsilon>0,\forall x\in X,\exists n_0(\epsilon,x)\in\N,\forall n\geq n_0,\ d_Y\left(f_n(x),f(x) \right)<\epsilon
			\end{gather}
			\item[(ii)] the function $ f $ is a \emph{uniform} limit of the sequence $ (f_n)_{n\in\N}, $ on $ X $ \rev{with respect to the} pseudometric $ d_Y $, (we denote this by $ f_n\xrightarrow[d_Y]{\text{uf.}} f $), iff
			\begin{gather}
				\forall\epsilon>0,\exists n_0(\epsilon)\in\N,\forall n\geq n_0,\forall x\in X,\ d_Y\left(f_n(x),f(x) \right)<\epsilon
			\end{gather}
		\end{itemize}
	\end{defn}
	\begin{prop}\label{point.cont_1}
		Let $ (Y,d_s)_{s\in S} $ be a family of pseudometric spaces such that $ d_s\xrightarrow{\text{uf.}}\tilde{d} $ on $ Y\times Y $ and $ X $ an arbitrary set. Moreover, let $ f_n:X\to Y,\ n\in\N $ be a sequence of functions and $ f:X\to Y $ be a function. Then
		\begin{itemize}
			\item[(i)] If $ \forall\delta>0,\exists s_{\delta}\in(0,\delta)\cap S:\ f_n\xrightarrow[d_{s_{\delta}}]{\text{pw.}} f $ on $ X, $ then $ f_n\xrightarrow[\tilde{d}]{\text{pw.}} f  $ on $ X. $
			\item[(ii)]  If $ \forall\delta>0,\exists s_{\delta}\in(0,\delta)\cap S:\ f_n\xrightarrow[d_{s_{\delta}}]{\text{uf.}} f $ on $ X, $ then $ f_n\xrightarrow[\tilde{d}]{\text{uf.}} f  $ on $ X. $
		\end{itemize} 
	\end{prop}
	\begin{proof}
		\rev{For (i), proceed as follows.} Let $ x_0\in X $ and $ \epsilon>0. $ From the fact that $ d_s\xrightarrow{\text{uf.}}\tilde{d} $ on $ Y\times Y $, it follows that 
		\begin{gather}
			\exists\delta(\epsilon)>0,\forall s\in (0,\delta)\cap S,\forall x,y\in Y,\abs{d_s(x,y)-\tilde{d}(x,y)}<\frac{\epsilon}{2}\label{point.cont_rel_1}
		\end{gather}
	From the assumption there exists $ s_{\delta}\in(0,\delta)\cap S $ such that $ f_n\xrightarrow[d_{s_{\delta}}]{\text{pw.}} f  $ on $ X. $ Therefore,
	\begin{gather}
		\exists n_0(\epsilon,x_0)\in\N,\forall n\geq n_0, d_{s_{\delta}}\left(f_n(x_0),f(x_0) \right)<\frac{\epsilon}{2} \label{point.cont_rel_2}
	\end{gather}
Finally using $ (\ref{point.cont_rel_1}) $ and $ (\ref{point.cont_rel_2}) $ \rev{we obtain}
\begin{gather}
	\tilde{d}\left( f_n(x_0),f(x_0)\right) <^{(\ref{point.cont_rel_1})}d_{s_{\delta}}\left(f_n(x_0),f(x_0) \right) +\frac{\epsilon}{2}<^{(\ref{point.cont_rel_2})}\frac{\epsilon}{2}+\frac{\epsilon}{2}=\epsilon
\end{gather}
Therefore, $ f_n(x_0) \xrightarrow{\tilde{d}}f(x_0).$ \rev{Since}  $ x_0\in X $ was \rev{chosen arbitrarily}, we proved that $  f_n\xrightarrow[\tilde{d}]{\text{pw.}} f $ on $ X. $
\rev{For (ii), fix $\epsilon>0$. Choose $\delta>0$ as in \eqref{point.cont_rel_1} and then choose $s_\delta\in(0,\delta)\cap S$ as in (ii). Uniform convergence for this particular target pseudometric gives a single $n_0$ such that for all $n\ge n_0$ and all $x\in X$,
\[
 d_{s_\delta}(f_n(x),f(x))<\epsilon/2.
\]
For the same $n$ and $x$, \eqref{point.cont_rel_1} gives $\tilde d(f_n(x),f(x))<d_{s_\delta}(f_n(x),f(x))+\epsilon/2<\epsilon$. The index $n_0$ is independent of $x$, proving uniform convergence in $\tilde d$.}
	\end{proof}
	An example that fulfills the assumption of Proposition \ref{point.cont_1} is the following:
	\begin{example}
		Let $X=[0,1]$ and \rev{$Y=[0,1]$ with $S=(0,1)$}. We define $d_s(x,y):=(1-s)\abs{x-y}$ on $Y$ that converges uniformly to $\tilde{d}:=\rho_{\abs{\cdot}}$. Next, we consider the sequence of maps $f_n:X\to Y$ with $f_n(x):=\frac{x}{n},\ x\in X$, that converge uniformly (pointwise) to $f\equiv 0$ on $X$ with respect to $d_s,\ \forall s\in  S.$
\rev{Indeed, $\sup_{u,v\in Y}|d_s(u,v)-|u-v||=s$, and $\sup_{x\in X}d_s(f_n(x),0)=(1-s)/n$.}
	\end{example}
	\begin{corollary}[Uniform convergence and boundedness]\label{cor_uniform_boundedness}
		Let $ X $ be an arbitrary set and $(Y,d_s)_{s\in S} $ be an increasing family of pseudometric spaces such that  $ d_s\xrightarrow{\text{uf.}} \tilde{d} $ on $ Y\times Y $. Moreover, let $ f_n:X\to Y,\ n\in\N $ be a sequence of functions and $ f:X\to Y $ be a function as well. If the following hold:
		\begin{itemize}
			\item[(i)] For each $ n\in\N $, there exists  $  s_n\in S,  $ such that the function $ f_n:X\to Y  $ is $ d_{s_n}-$bounded.
			\item[(ii)] For each $ \delta>0, $ there exists $ s_{\delta}\in(0,\delta)\cap S $ such that $ f_n\xrightarrow[\rev{d_{s_\delta}}]{\text{uf.}} f $ on $ X. $
		\end{itemize}
		Then, $ f $ is $\tilde{d}-$bounded. 
	\end{corollary}
	\begin{proof}
		From the assumption $ (i) $, for every $ n\in\N $ there exists $  s_n\in S,  $ such that the image of $ f_n:X\to Y $, $ Im(f_n):=\left\lbrace y\in Y:\ \exists x\in X, y=f_n(x)\right\rbrace  $ is $ d_{s_n}- $bounded. Moreover, since $(d_s)_{s\in S} $ \rev{is an increasing family} of pseudometrics, it follows from Proposition $ \ref{dist_prop_2} $ that for each $ n\in\N, $ the set $ Im(f_n) $ is $ \tilde{d}- $bounded. \rev{That is,} for every $ n\in\N $ the map $ f_n:X\to Y $ is $ \tilde{d}- $ bounded. Furthermore, from the assumption $ (ii) $ \rev{using Proposition} $ \ref{point.cont_1}(ii) $, it follows that $ f_n\xrightarrow[\tilde{d}]{\text{uf.}} f  $ on $ X. $ Finally, from the classical theorem of Uniform Convergence-Boundedness of a sequence of functions on pseudometric spaces\footnote{Let $ X $ be an arbitrary set, $ (Y,d) $ be a pseudometric space and $ f_n:X\to Y,\ n\in\N $ be a sequence of functions. If $ f:X\to Y $ is a map such that $  f_n\xrightarrow[d]{\text{uf.}} f $ on $ X $ and for every $ n\in\N $ the map $ f_n:X\to Y $ is $ d-$bounded on $ X $, then the map $ f:X\to Y $ is $ d-$bounded on $ X. $ }, we conclude that $ f:X\to Y $ is $ \tilde{d}- $bounded.
	\end{proof}
		An example that fulfills the assumption of Corollary \ref{cor_uniform_boundedness} is the following:
	\begin{example}
		Let $X=[0,1]=Y$. We define the increasing family, $d_s(x,y):=(1+s)\abs{x-y}$ on $Y$, that converges uniformly to the usual metric $\tilde{d}:=\rho_{\abs{\cdot}}$ on $Y.$ Next, we consider the sequence of maps $f_n:X\to Y$ with $f_n(x):=\frac{x}{n},\ x\in X$, that converge uniformly (pointwise) to $f\equiv 0$ on $X$ with respect to $d_s,\ \forall s\in  S.$ Furthermore, for $s_n:=\frac{1}{n}\in S,\ n\geq 2$ we infer that for all $ n\in\N_{\geq 2},$ the map $f_n$ is $d_{s_n}-$bounded.
\rev{Here $S=(0,1)$. For $n=1$ take $s_1=1/2$. For all $n\ge1$ the $d_{s_n}$-diameter of $f_n(X)$ is $(1+s_n)/n$.}
	\end{example}

	\begin{corollary}[Uniform convergence and continuity]\label{cor_uniform_continuity}
		Let $ (X,d^X_s)_{s\in S_1}$, be a decreasing family of pseudometric spaces and $(Y,d^Y_s)_{s\in S_2} $ be an increasing family of pseudometric spaces such that $ d^X_s\xrightarrow{\text{uf.}} d^X $ on $ X\times X $ and $ d^Y_s\xrightarrow{\text{uf.}} d^Y $ on $ Y\times Y $. Moreover, let $ f_n:X\to Y,\ n\in\N $ be a sequence of functions, $ f:X\to Y $ be a function and $ x_0\in X. $ If the following hold
		\begin{itemize}
			\item[(i)] For each $ n\in\N $, there exist $ s^{(1)}_n\in S_1 $ and $  s^{(2)}_n\in S_2,  $ such that the function $ f_n:X\to Y  $ is $ \left(d^X_{s^{(1)}_n},d^Y_{s^{(2)}_n} \right)-$continuous at $ x_0. $
			\item[(ii)] For each $ \delta>0, $ there exists $ s_{\delta}\in(0,\delta)\cap S_2 $ such that $ f_n\xrightarrow[d^Y_{s_{\delta}}]{\text{uf.}} f $ on $ X. $
		\end{itemize}
		Then, $ f $ is $\left(d^X,d^Y \right)-$continuous at $ x_0. $ 
	\end{corollary}
	
	\begin{proof}
		Initially, from the assumption $ (ii), $ it follows from Proposition $ \ref{point.cont_1}(ii) $ that $ f_n\xrightarrow[d^Y]{\text{uf.}} f $ on $ X. $ Furthermore, from the assumption $ (i) $ we obtain \rev{using Corollary} $ (\ref{cont_cor}) $ that for every $ n\in\N,  $ the function $ f_n:X\to Y $ is $ \left(d^X, d^Y\right)- $continuous at $ x_0. $ Finally, using the classical theorem of Uniform Convergence-Continuity of a sequence of functions on pseudometric spaces\footnote{Let $ (X,\rho), (Y,d) $ be pseudometric spaces and let $ f_n:X\to Y,\ n\in\N $ be a sequence of functions. If $ f:X\to Y $ is a map such that $  f_n\xrightarrow[d]{\text{uf.}} f $ on $ X $ and for every $ n\in\N $ the map $ f_n:X\to Y $ is $ \left(\rho,d\right)- $continuous at $ x_0\in X$, then the map $ f:X\to Y $ is $ \left(\rho,d\right)- $continuous at $ x_0$.}, we conclude that $f:X\to Y $ is $\left(d^X,d^Y \right)-$continuous at $ x_0. $ 
	\end{proof}

	An example that fulfills the assumption of Corollary \ref{cor_uniform_continuity} is the following:
\begin{example}
	Let $X=[0,1]=Y$ and $S:=(0,1).$ We define the following families of pseudometrics: The decreasing $d^X_s(x,y):=(1-s)\abs{x-y}$ on $X$, that converges uniformly to the usual metric $d^X:=\rho_{\abs{\cdot}}$ on $X$ and the increasing family $d^Y_s(x,y):=(1+s)\abs{x-y}$ on $Y$, that converges uniformly to the usual metric $d^Y:=\rho_{\abs{\cdot}}$ on $Y.$ Next, we consider the sequence of maps $f_n:X\to Y$ with $f_n(x):=\frac{x}{n},\ x\in X$ and we fix $x_0:=0.$ We notice that, for all $n\in\N$, setting for instance $s_n^{(1)}=s_n^{(2)}=\frac{1}{2}$, we obtain that the map $f_n:X\to Y$ is $\left( d^X_{\frac{1}{2}},d^Y_{\frac{1}{2}}\right)-$continuous at $x_0,$  since $f_n$ is $ \left( \rho_{\abs{\cdot}},\rho_{\abs{\cdot}}\right)-$continuous at $x_0$ and $\rho_{\abs{\cdot}}$ is \rev{equivalent to} $d^X_{\frac{1}{2}}$ and $d^Y_{\frac{1}{2}}. $ Therefore, the \rev{assumption $(i)$} of Corollary \ref{cor_uniform_continuity} holds.  Moreover, we observe that for every $s\in S,$ it holds that $f_n\xrightarrow[\rev{d^Y_s}]{\text{uf.}} f $, therefore the assumption $(ii)$ of Corollary \ref{cor_uniform_continuity} holds trivially.
\rev{Here $f(x)=0$. Since $\sup_{x\in X}d_s^Y(f_n(x),0)=(1+s)/n$, for each $\delta>0$ we may take $s_\delta=\tfrac12\min\{1,\delta\}$ in (ii).}

\end{example}

	Next, we present a result on the existence of a solution of a functional equation, via a limiting process.
	\begin{prop}
		Let $ \left(Y,d^Y_s\right)_{s\in S_Y}  $ be an increasing family of metric spaces and $\left(Y,\rev{d^Y} \right) $ be a metric space, such that $ d^Y_s\xrightarrow{\text{uf.}}d^Y $ on $ Y\times Y. $ Moreover, let $ \mathcal{F}:=\left\lbrace \left(X_i,\rho^{(i)}_s \right)_{s\in S_X}:\ i\in\{1,2,\dots,k\}  \right\rbrace  $ be a finite set of decreasing families of pseudometric spaces, such that $ \rho^{(i)}_s\xrightarrow{\text{uf.}}\tilde{\rho}_i, $ on $ X_i\times X_i,\ \forall i\in\{1,2,\dots,k\}. $ \rev{Fix $p\in[1,\infty]$ and use the product pseudometrics of Corollary \ref{cor_1}. We consider} $ f_n:\prod_{i=1}^{k}X_i\rev{\to Y},\ n\in\N $ a sequence of functions and $ f: \prod_{i=1}^{k}X_i\rev{\to Y} $ a function. We make the following assumptions:
		\begin{itemize}
			\item [(i)] There exists a sequence $ \left(\tilde{x}_n \right)_{n\in\N}\subset\prod_{i=1}^{k}X_i,   $ i.e., $ \tilde{x}_n:=\left(x^{(n)}_1,x^{(n)}_2,\dots,x^{(n)}_k \right) \in \prod_{i=1}^{k}X_i  $ such that,
			\begin{gather}
				f_n\left(x^{(n)}_1,x^{(n)}_2,\dots,x^{(n)}_k \right)=c\in Y,\ \forall n\in\N \label{point.cont_rel_4}
			\end{gather}
			and 
			\begin{gather}
				\forall\delta>0,\exists s_{\delta}\in (0,\delta)\cap S_X,\ \tilde{x}_n\xrightarrow{d^{\left( s_{\delta}\right) }_p}\tilde{x}_0:=\left( x^{(0)}_1,x^{(0)}_2,\dots,x^{(0)}_k\right)\in\prod_{i=1}^{k}X_i\label{point.cont_rel_3}
			\end{gather}
			\item [(ii)] For every $ n\in\N, $ there exists $ \left( s^X_n, s^Y_n\right) \in S_X\times S_Y $ such that the function $ f_n $ is $ \left( d^{\left( s^X_n\right) }_p,d^Y_{s^Y_n}\right)  $-continuous at $ \tilde{x}_0. $
			\item[(iii)] For every $ \delta>0, $ there exists $ s_{\delta}\in (0,\delta)\rev{\cap S_Y }$ such that $ f_n\xrightarrow[d^Y_{s_{\delta}}]{\text{uf.}}f $ on $ \prod_{i=1}^{k}X_i. $
		\end{itemize}
		Then, the point $ \tilde{x}_0 $ satisfies \rev{the following equation in the unknown point $(z_1,\ldots,z_k)$} 
		\begin{gather}
			f(z_1,z_2,\dots,z_k)=c\label{point.cont_rel_5}
		\end{gather}
	\end{prop}
	\begin{proof}
		\rev{By the uniform product estimate in Corollary \ref{cor_1}, $d_p^{(s)}$ converges uniformly to $\tilde d_p$. From} $ (\ref{point.cont_rel_3}) $, \rev{and Proposition} $ \ref{prop_2}(ii) $ \rev{we obtain that} $ \tilde{x}_n\xrightarrow{\tilde{d}_p}\tilde{x}_0. $ \rev{By hypothesis, for every} $ i\in\{1,2,\dots,k\} $ the family of pseudometrics $ (\rho^{(i)}_s)_{s\in S_X} $ \rev{is decreasing. Thus} the family of product pseudometrics $ \left(d^{(s)}_p \right)_{s\in S_X}  $ is decreasing. Indeed, let $ s_1,s_2\in S_X $ with $ s_1<s_2 $. \rev{For all} $ \left(x_1,x_2,\dots,x_k \right),\left(y_1,y_2,\dots,y_k \right)\in \prod_{i=1}^{k}X_i   $ \rev{the following calculation holds for $1\le p<\infty$.}
		\begin{align}
			\left(d_p^{\left(s_2 \right) }\left( \left(x_1,x_2,\dots,x_k \right),\left(y_1,y_2,\dots,y_k \right)\right) \right)^p&:=\sum_{i=1}^k \left( \rho^{(i)}_{s_2}\left( x_i,y_i\right) \right) ^p\nonumber\\
			&\leq^{\left( \left( \rho^{(i)}_{s}\right)_{s\in S_X} \ \text{decreasing}\right) }\sum_{i=1}^k \left( \rho^{(i)}_{s_1}\left( x_i,y_i\right) \right) ^p\nonumber\\
			&\rev{=}\left(d_p^{\left(s_1 \right) }\left( \left(x_1,x_2,\dots,x_k \right),\left(y_1,y_2,\dots,y_k \right)\right) \right)^p
		\end{align}
\rev{For $p=\infty$, each $\rho_{s_2}^{(i)}(x_i,y_i)$ is bounded above by $\rho_{s_1}^{(i)}(x_i,y_i)$. Taking the maximum over $i$ gives $d_\infty^{(s_2)}(x,y)\le d_\infty^{(s_1)}(x,y)$.}
\rev{For $x=(x_1,\ldots,x_k)$ and $y=(y_1,\ldots,y_k)$ the preceding inequality therefore reads \[d_p^{(s_2)}(x,y)\le d_p^{(s_1)}(x,y).\]} Furthermore, based on the assumption that $ \rho^{(i)}_s\xrightarrow{\text{uf.}}\tilde{\rho}_i, $ on $ X_i\times X_i,\ \forall i\in\{1,2,\dots,k\}, $ \rev{we obtain} \rev{from Corollary} $ \ref{cor_1} $ that $ d_p^{(s)}\xrightarrow{\text{uf.}}\tilde{d}_p $ on $ \prod_{i=1}^{k} X_i. $ In addition, from the assumption $ (ii) $ and the fact that $ \left(d^Y_s\right)_{s\in S_Y}  $ \rev{is an increasing family} of metrics, we infer \rev{from Corollary} $ (\ref{cont_cor}) $, that for every $ n\in\N $ the function  $ f_n:\prod_{i=1}^k X_i\to Y $ is $ \left(\tilde{d}_p,\rev{d^Y} \right)-$continuous at $ \tilde{x}_0. $\\
	Finally, from the assumption $ (iii) $ \rev{and Proposition} $ \ref{point.cont_1}(ii) $ \rev{we obtain} that $ f_n\xrightarrow[d^Y]{\text{uf.}}f $ on $ \prod_{i=1}^{k}X_i $.\\
	In summary, \rev{we have proved the following}.
	\begin{itemize}
		\item[(i)] For every $  n\in\N $ the function $ f_n:\prod_{i=1}^k X_i\to Y $ is $ \left(\tilde{d}_p,\rev{d^Y} \right) $-continuous at\ $ \tilde{x}_0 $
		\item[(ii)] $ \tilde{x}_n\xrightarrow{\tilde{d}_p}\tilde{x}_0 $
		\item[(iii)] $  f_n\xrightarrow[d^Y]{\text{uf.}}f $ on  $ \prod_{i=1}^{k}X_i $
	\end{itemize}
We notice that from the conditions $ (i) $ and $ (iii) $, the limit function $ f:\prod_{i=1}^{k}X_i\to Y $ is continuous \rev{at $\tilde x_0$,} \rev{by the theorem} of Uniform Convergence-Continuity of a \rev{sequence of functions on} pseudometric spaces. Using now a classical result on pseudometric spaces\footnote{Let $ (X,\rho) $, $ (Y,d) $ be pseudometric spaces, $ f_n:X\to Y,\ n\in\N $ be a sequence of functions, $ f:X\to Y $ be a function and $ (x_n)_{n\in\N}\subset X $. If the following conditions hold
\begin{itemize}
	\item[(i)] $ x_n\xrightarrow{\rho}x_0. $
	\item[(ii)] The function $ f:X\to Y $ is continuous at $ x_0. $
	\item[(iii)] $ f_n\xrightarrow[d]{\text{uf.}}f $ on $ X $.
\end{itemize}
Then $ f_n(x_n)\xrightarrow{d}f(x_0). $ \rev{Indeed, $d(f_n(x_n),f(x_0))\le d(f_n(x_n),f(x_n))+d(f(x_n),f(x_0))$. The first term tends to zero by uniform convergence, the second by continuity and $x_n\to x_0$.}}, \rev{we deduce that} $ f_n\left( \tilde{x}_n\right)\xrightarrow{\rev{d^Y}}f\left( \tilde{x}_0\right).  $ At the same time, from $ (\ref{point.cont_rel_4}) $ it follows that $ f_n\left( \tilde{x}_n\right)=c,\ \forall n\in\N, $ thus $ f_n\left( \tilde{x}_n\right)\rev{\xrightarrow{d^Y}c}. $ Since $ \left(Y,\rev{d^Y} \right)  $ is a metric space, it follows from the Uniqueness of a limit of a sequence in metric space, that $ f\left( \tilde{x}_0\right)=c.  $ Consequently, the element $ \tilde{x}_0 $ is a solution of equation $(\ref{point.cont_rel_5}).  $
	\end{proof}
\begin{example}
	Let $X_1=X_2:=[0,1]$ and $\rev{Y:=[-1,1]}$. For $s\in S_X=S_Y:=(0,1)$, \rev{we define the following families.}
	\begin{itemize}
		\item On $X_i$ ($i=1,2$) we define: $ \rho_s^{(i)}(x,y):=\left(1-s \right)\abs{x-y}. $ This family is decreasing and converges uniformly to $\tilde{\rho}_i(x,y):=\abs{x-y}$.
		\item On $Y$ we define: $d^Y_s\left(y_1,y_2 \right):=\left(1+s \right)\abs{y_1-y_2}. $ This family is increasing and converges uniformly to $d^Y\left( y_1,y_2\right) :=\abs{y_1-y_2}$.
\rev{The uniform error is $\sup_{u,v\in[-1,1]}s|u-v|=2s$. Also $|(x_1-x_2)/n|\le1$ for all points of the product domain.}
	\end{itemize} 
	We use the product pseudometric on $X_1\times X_2$ with $p=2$
	\begin{gather}
		d_2^{(s)}\left( \left(x_1,x_2 \right) ,\left(y_1,y_2 \right) \right):= \left(\rho_s^{(1)}\left(x_1,y_1 \right)^2+ \rho_s^{(2)}\left(x_2,y_2 \right)^2 \right)^{\frac{1}{2}}=\left(1-s \right) \sqrt{\abs{x_1-y_1}^2+\abs{x_2-y_2}^2}
	\end{gather}
	Next, we define the following sequence of functions $f_n:X_1\times X_2\to Y,\ n\in\N$,
	\begin{gather}
		f_n\left(x_1,x_2 \right):=\frac{x_1-x_2}{n}
	\end{gather}
	and let $f:X_1\times X_2\to Y$ be the zero map $f(x_1,x_2):=0.$ \\
	We choose a point $\tilde{x}_0:=(0,0)\in X_1\times X_2$ and a sequence $\tilde{x}_n:=\left(\frac{1}{n},\frac{1}{n} \right)\in X_1\times X_2,\ n\in\N. $ In the sequel, we verify the conditions $(i)-(iii)$.\\
	For each $n\in\N,\ f_n\left(\tilde{x}_n \right)=0 $, so $(i)$ holds for $c=0.$ Moreover, for any $\delta>0$, we select $s_{\delta}:=\frac{1}{2}\min\left\lbrace1,\delta \right\rbrace\in (0,\delta)\cap (0,1) $. We notice, that
	\begin{gather}
		\rev{d_2}^{\left( s_{\delta}\right) }\left(\tilde{x}_n,\tilde{x}_0 \right)=(1-s_{\delta})\frac{\sqrt{2}}{n}\xrightarrow{n\to\infty}0,
	\end{gather}
	so $\tilde{x}_n\xrightarrow{\rev{d_2}^{\left( s_{\delta}\right) }}\tilde{x}_0.$ Hence condition $(i)$ holds. Moreover, for each $n\in\N,$ we set $s_n^X=\frac{1}{2}\in S_X$ and  $s_n^Y=\frac{1}{2}\in S_Y$. It is clear that the map $f_n$ is $\left(\rev{d_2}^{\left(s_n^X \right) },d^Y_{s_n^Y} \right)- $continuous at $\tilde{x}_0,$ thus condition $(ii)$ holds. Finally, for any $\delta>0$, we set $s_{\delta}:=\frac{1}{2}\min\left\lbrace1,\delta \right\rbrace\in (0,\delta)\cap (0,1) $ and see that $f_n\xrightarrow[d^Y_{s_{\delta}}]{\text{uf.}}f $ on $ \prod_{i=1}^{2}X_i,$ since 
	\begin{gather}
		\sup_{\left( x_1,x_2\right)\in  \prod_{i=1}^{2}X_i } d^Y_{s_{\delta}}\left( f_n\left(x_1,x_2 \right),f\left(x_1,x_2 \right)  \right) \leq\frac{1+s_{\delta}}{n}\xrightarrow{n\to\infty}0.
	\end{gather}
	Thus the condition $(iii)$ is satisfied.

\end{example}

	\section*{Connectedness and path-connectedness in pseudometric spaces}
	\begin{defn}[Connectedness and path-connectedness]
		\begin{itemize}
			\item[(i)] 	A pseudometric space $ (X,d) $ is called \emph{connected}, iff there is no $ d-$open partition, i.e., there is no pair of sets $ \{A,B\} $ such that \rev{the following holds.}
			\begin{gather}
				(i)\ X=A\cup B,\ (ii) \ A,B\neq\emptyset,\ (iii)\  A\cap B=\emptyset,\ (iv)\ A, B\ \text{are open.}\nonumber
			\end{gather}
			\item[(ii)] A pseudometric space $ \left( X,d\right)  $ is called \emph{path-connected}, iff for every $ x,y\in X,\ x\neq y $ there exists a $ (\rho_{\abs{\cdot}},d)- $continuous map $ \gamma:I\subset\R\to X $ where $ I $ is an interval, such that $ x,y\in\gamma(I). $
\rev{Equivalently one may take $I=[0,1]$ and prescribe $\gamma(0)=x$, $\gamma(1)=y$. Restrict a given path to the subinterval between preimages of $x$ and $y$, and reparametrize it affinely, reversing orientation if necessary.}
		\end{itemize}
	\end{defn}
	
	\begin{prop}\label{conne_1}
		Let $ (X,d_s)_{s\in S} $ be a family of pseudometric spaces such that $ d_s\xrightarrow{\text{uf.}}\tilde{d} $ on $ X\times X $ and $ (d_s)_{s\in I_{\tilde{s}}} $ be a decreasing family of equivalent pseudometrics. Then, the following are equivalent
		\begin{itemize}
			\item[(i)] The pseudometric space $ (X,\tilde{d}) $ is connected. 
			\item[(ii)] There exists $ s^*\in I_{\tilde{s}} $ such that $ (X,d_{s^*}) $ \rev{is a connected pseudometric space}.
		\end{itemize}
	\end{prop}
	\begin{proof}
		Since $ (d_s)_{s\in I_{\tilde{s}}} $ \rev{is a decreasing family} of equivalent pseudometrics, it follows from \rev{Corollary} \ref{cor_2} \rev{applied with parameter set $I_{\tilde s}$}, that $ d_s\sim\tilde{d},\ \forall s\in I_{\tilde{s}}. $ Furthermore, from the fact that \rev{connectedness} is preserved under equivalent pseudometrics, we conclude that $ (i) $ and $ (ii) $ are equivalent.
	\end{proof}
	\begin{prop}\label{conne_2}
		Let $ (X,d_s)_{s\in S} $ be a family of pseudometric spaces such that $ d_s\xrightarrow{\text{uf.}}\tilde{d} $ on $ X\times X $ and let $ A\subset X. $ Moreover, we suppose that $ (d_s)_{s\in I_{\tilde{s}}} $ \rev{is a decreasing family} of equivalent pseudometrics. Then, the following are equivalent:
		\begin{itemize}
			\item [(i)] The set $ A $ is $ \tilde{d}- $path connected.
			\item [(ii)] There exists $ s^*\in I_{\tilde{s}} $ such that $ A $ is $ d_{s^*}- $path-connected.
		\end{itemize}
	\end{prop}
	\begin{proof}
		Since $ (d_s)_{s\in I_{\tilde{s}}} $ \rev{is a decreasing family} of equivalent pseudometrics, it follows from Corollary \ref{cor_2} \rev{applied with parameter set $I_{\tilde s}$}, that $ d_s\sim\tilde{d},\ \forall s\in I_{\tilde{s}}. $ Furthermore, from the fact that \rev{path-connectedness} is preserved under equivalent pseudometrics, we conclude that $ (i) $ and $ (ii) $ are equivalent.
	\end{proof}

	\section*{Stability results on topological properties of a Hausdorff limit of sets}
	
		In this section, we study stability issues of some topological properties. We consider a family of metric spaces $ \left( X,d_s\right)_{s\in S} $, assuming that it converges \rev{pointwise or uniformly, as specified} to the metric space $\left(X,\tilde{d}\right) $. Next, we study the following general problem: 
	
	Suppose that for some $s^*\in S$, we have a convergent (with respect to the induced Hausdorff pseudometric $d_H^{\left( d_{s^*}\right) }$) sequence of sets $\left( D_n\right)_{n\in\N}\subset\rev{ \mathcal K_{}d_{s^*}}(X)$ to the set $D_0\in\rev{ \mathcal K_{}d_{s^*}}(X)$. We study, the following questions:
	\begin{itemize}
		\item [(i)] Are there any sufficient conditions on the sequence of $(D_n)_{n\in\N}, $ that guarantee that the $d_H^{\left( d_{s^*}\right) }-$limit set $D_0$ \rev{will be a }$\tilde{d}-$dense subset of $X$? 
		\item [(ii)]  Are there any sufficient conditions on the sequence of $(D_n)_{n\in\N}, $ that guarantee that the $d_H^{\left( d_{s^*}\right) }-$limit set $D_0$ \rev{will be a }$\tilde{d}-$compact subset of $X$?
		\item [(iii)] Are there any sufficient conditions on the sequence of $(D_n)_{n\in\N}, $ that guarantee that the $d_H^{\left( d_{s^*}\right) }-$limit set $D_0$ \rev{will be a }$\tilde{d}-$separable subset of $X$?
	\end{itemize}

	To give an answer to the above questions, initially we develop within the framework of a fixed metric space $ (X,\rho) $, some stability results on several properties, such as $\rho-$\emph{density}, $\rho-$\emph{separability}, $\rho-$\emph{total boundedness}, $\rho-$\emph{completeness}, $\rho-$\emph{compactness} and $\rho-$\emph{nowhere-density},  under the Hausdorff $d_H^{\left(\rho \right) }-$convergence of a sequence of sets $ (D_n)_{n\in\N}\subset \mathcal{K}_{\rho}(X) $ to a set $ D_0\in\mathcal{K}_{\rho}(X) $. To be precise, the Hausdorff convergence is with respect to the induced \emph{Hausdorff} pseudometric $ d_H^{\left( \rho\right) }:\mathcal{K}_{\rho}(X)\times\mathcal{K}_{\rho}(X)\to\R $, where $ \mathcal{K}_{\rho}(X) $ is the collection of non-empty, bounded subsets of $ (X,\rho) $ (see Definition \ref{def_hausdorff}). In particular, we prove that the previous properties can be transferred to the $d_H^{\left(\rho \right) }-$limit set $ D_0 $, in the case that the sequence $ (D_n)_{n\in\N} $ satisfies suitable sufficient conditions.
		
	Finally, we study how the previous stability results with respect to a fixed induced pseudometric space $\left(\mathcal{K}_{\rho}(X),d_H^{\left( \rho\right) } \right) $, can be incorporated into the convergence theory of pseudometric spaces developed in the initial section of the article, providing answers to the questions $(i)-(iii).$

	First, we begin with the definition of a \emph{Hausdorff} pseudometric space. 
	\begin{defn}[Hausdorff pseudometric space]\label{def_hausdorff}
		Let $ (X,\rho) $ be a metric space. We define $d^{\left({\rho}\right)}_H:\mathcal{K}_{\rho}(X)\times\mathcal{K}_{\rho}(X)\to\R$ where,  
		\begin{gather}
			\mathcal{K}_{\rho}(X):=\left\lbrace A\subset X:\ A\ \text{ is non-empty and}\ \rho-\text{bounded} \right\rbrace \nonumber\\
			\text{and}\ d^{\left({\rho}\right)}_H(A,B):=\max\left\lbrace\sup_{x\in A} dist_{\rho}(x,B),\ \sup_{y\in B} dist_{\rho}(y,A) \right\rbrace,\ \forall A,B\in\mathcal{K}_{\rho}(X) \nonumber
		\end{gather}	
		Moreover, the pair $ \left(\mathcal{K}_{\rho}(X), d^{\left({\rho}\right)}_H \right)  $ is called \emph{Hausdorff pseudometric space}.
\rev{To see finiteness, fix $a_0\in A$ and $b_0\in B$. For $a\in A$, $\operatorname{dist}_\rho(a,B)\le\rho(a,a_0)+\rho(a_0,b_0)$, and interchanging $A,B$ gives a bound for the other supremum. For nonempty bounded $A,B,C$, fix $a\in A$ and $\eta>0$, and choose $b\in B$ with $\rho(a,b)<\operatorname{dist}_\rho(a,B)+\eta$. Then
\[
 \operatorname{dist}_\rho(a,C)\le \rho(a,b)+\operatorname{dist}_\rho(b,C)
 \le d_H^{(\rho)}(A,B)+d_H^{(\rho)}(B,C)+\eta.
\]
Taking the supremum over $a$, letting $\eta\downarrow0$ and interchanging $A,C$ proves the triangle inequality. Symmetry and the diagonal identity follow from the definition. Finally $d_H^{(\rho)}(A,B)=0$ precisely when $A\subset\overline B$ and $B\subset\overline A$, equivalently when $\overline A=\overline B$.}
	\end{defn}
	Next, we present two important Lemmas which play a crucial role in the proofs of the main results in the sequel.
	\begin{lemma}\label{fundamental_1}
		Let $ (X,\rho) $ be a metric space, $ (D_n)_{n\in\N} $ a sequence in $ \mathcal{K}_{\rho}(X) $ such that $ D_n\xrightarrow{d^{\left({\rho}\right)}_H} D_0\in\mathcal{K}_{\rho}(X)$ and $ (x_n)_{n\in\N}\subset X $ such that $ x_n\xrightarrow{\rho}x_0\in X $ and $ x_n\in D_n,\ \forall n\in\N. $ Then $ x_0\in \rev{\overline{D_0}^{(\rho)}}. $
	\end{lemma} 
	\begin{proof}
		From the assumption, we have that $ D_n\xrightarrow{d^{\left({\rho}\right)}_H}D_0. $ Therefore, for every $ \epsilon>0 $ there exists $ n_0(\epsilon)\in\N $ such that $ d^{\left({\rho}\right)}_H(D_n,D_0)<\epsilon$ \rev{for every $n\ge n_0$. Hence for all} $ n\geq n_0 $
		\begin{gather}\label{cl_1_rel_1}
			\max\left\lbrace\sup_{x\in D_n}dist_{\rho}(x,D_0),\ \sup_{y\in D_0} dist_{\rho}(y,D_n) \right\rbrace<\epsilon. 
		\end{gather}
		From $ (\ref{cl_1_rel_1}) $, it follows that for all $ n\geq n_0 $ and for all $ x\in D_n $, $ dist_{\rho}(x,D_0) <\epsilon$. \rev{In particular,} since $ \rev{x_n\in D_n}, $ \rev{we obtain} that
		\begin{gather}\label{cl_1_rel_2}
			\forall n\geq n_0,\ dist_{\rho}(x_n,D_0)<\epsilon.
		\end{gather}
		Next, we define $ g:X\to\R $ with $ g(x):=dist_{\rho}(x,D_0),\ \forall x\in X. $ \rev{For $x,y\in X$, the triangle inequality gives $g(x)\le\rho(x,y)+g(y)$ after taking the infimum over $D_0$. Interchanging $x,y$ yields $|g(x)-g(y)|\le\rho(x,y)$, so $g$ is Lipschitz continuous.} Consequently, \rev{according to} the $ (\ref{cl_1_rel_2}) $ it holds that $ \lim_{n\to\infty}g(x_n)=0. $ Moreover, since $ x_n\xrightarrow{\rho}x_0, $ from sequential criterion of continuity, we obtain that $ \lim_{n\to\infty} g(x_n)=g(x_0). $ Therefore, from the uniqueness of limit, we finally receive that $ g(x_0)=0. $ Equivalently, $ dist_{\rho}(x_0,D_0)=0. $ From closure criterion, we conclude that $ x_0\in\rev{\overline{D_0}}. $
	\end{proof}
	\begin{lemma}\label{fundamental_2}
		Let $ (X,\rho) $ be a metric space, $ (D_n)_{n\in\N} $ a sequence in $ \mathcal{K}_{\rho}(X) $ such that $ D_n\xrightarrow{d^{\left({\rho}\right)}_H} D_0\in\mathcal{K}_{\rho}(X). $ Then, 
		$$ D_0\subset \overline{\bigcup_{n\in\N} D_n}^{\left( \rho\right) } $$  
	\end{lemma} 
	\begin{proof}
		The main task is to prove that every $ z\in D_0 $ satisfies the following: 
		\begin{gather}
			\forall\epsilon>0, B_{\rho}(z,\epsilon)\cap \left( \bigcup_{n\in\N} D_n\right) \neq\emptyset
		\end{gather}
		\rev{Now let} $ \epsilon>0 $ and $ \tilde{z}\in D_0 $ be \rev{chosen arbitrarily}. \rev{Since} $ D_n\xrightarrow{d^{\left({\rho}\right)}_H}D_0$, \rev{there exists} $ n_0(\epsilon)\in\N $ such that
		\begin{gather}\label{c_2_rel_1}
			\forall n \rev{\geq} n_0,\ 
			\max\left\lbrace\sup_{x\in D_n}dist_{\rho}(x,D_0),\ \sup_{y\in D_0} dist_{\rho}(y,D_n) \right\rbrace<\epsilon.
		\end{gather}
		From $ (\ref{c_2_rel_1}) $, it follows that for all $ n\geq n_0 $ and for all $ y\in D_0,\ dist_{\rho}(y, D_n)<\epsilon. $ \rev{In particular,} for $ y=\tilde{z}\in D_0 $, it holds that $ dist_{\rho}(\tilde{z},D_{n_0})<\epsilon. $ \rev{That is,} 
		\begin{gather}
			dist_{\rho}(\tilde{z},D_{n_0}):=\inf\{\rho(\tilde{z},s):\ s\in D_{n_0}\}<\epsilon.
		\end{gather}
		From the definition of infimum, we necessarily conclude that
		\begin{gather}
			\exists \tilde{s}\in D_{n_0}:\ \rho(\tilde{z},\tilde{s})<\epsilon\nonumber.
		\end{gather}
		Therefore, $ \tilde{s}\in B_{\rho}(\tilde{z},\epsilon)\cap D_{n_0}\subset B_{\rho}(\tilde{z},\epsilon)\cap \left( \bigcup_{n\in\N}D_n \right) $. \rev{It follows that we} receive that $ B_{\rho}(\tilde{z},\epsilon)\cap \left( \bigcup_{n\in\N}D_n \right)\neq\emptyset. $ \rev{Since} $ \epsilon>0 $ was \rev{chosen arbitrarily}, we obtain finally that, $ \forall\epsilon>0,\ B_{\rho}(\tilde{z},\epsilon)\cap \left( \bigcup_{n\in\N}D_n \right)\neq\emptyset.  $ \rev{Consequently,} $ \tilde{z}\in \overline{\bigcup_{n\in\N} D_n}^{\left( \rho\right) },  $ which proves the claim.
	\end{proof}
	Next, we prove that properties such as \emph{density, separability, total boundedness, completeness, compactness, nowhere-density} can be transferred to the limit set $ D_0 $ under suitable sufficient conditions.	
	
	\begin{theorem}(\textit{$ d_H-$convergence and density})\label{main_theo_1}
		Let $ (X,\rho) $ be a metric space and $ (D_n)_{n\in\N}\subset\mathcal{K}_{\rho}(X) $ be a sequence of $\rho-$\emph{dense} sets in $ X $ such that $ D_n\xrightarrow{d^{\left(\rho \right) }_H}D_0\in\mathcal{K}_{\rho}(X). $ Then, $ D_0 $ is $\rho-$\emph{dense} in $ X. $
	\end{theorem}
	\begin{proof}
		\rev{Suppose, for a contradiction, that the conclusion fails.} \rev{In particular,} we assume that $ D_0 $ is not dense in $ X. $ \rev{That is,} $ \rev{\overline{D_0}^{(\rho)}}\neq X. $ Thus, there exists $ x_0\in X\setminus\rev{\overline{D_0}^{(\rho)}}. $ \rev{Our aim is} to construct a sequence $ (x_n)_{n\in\N}\subset X $ such that $ x_n\in D_n,\ \forall n\in\N $ and $ x_n\xrightarrow{\rho}x_0. $ Let us now proceed to the claim that is \rev{related to} the construction of such sequence $ (x_n)_{n\in\N}. $
		\begin{claim}\label{lem_density}(Inductive construction of $ (x_n)_{n\in\N} $)
			\rev{The following assertion holds}
			\begin{gather}\label{inductive_constr}
				\forall m\in\N,\exists x_1,x_2,\dots,x_m\in X:\ \left(x_i\in D_i,\ \forall i=1,2,\dots,m \right) \bigwedge\left( \rho\left( x_i,x_0\right) <\frac{1}{i},\ \forall i=1,2,\dots,m\right). 
			\end{gather}
		\end{claim}
		\begin{proof}(of Claim \ref{lem_density})
			We will prove $ (\ref{inductive_constr}) $ by induction.\\
			Let $ m=1 $. We know that $ D_1 $ is dense in $ X. $ Thus, for $ \epsilon=1 $ it holds that $ B_{\rho}(x_0,1)\cap D_1\neq\emptyset. $ Let $ x_1 $ be a point in $ B_{\rho}(x_0,1)\cap D_1. $ Therefore, $ x_1\in D_1 $ and $ \rho(x_1,x_0)<\frac{1}{1}. $\\
			Now, we suppose that $ (\ref{inductive_constr}) $ is \rev{true for an arbitrary} $ m\in\N. $ \rev{That is,}
			\begin{gather}
				\exists x_1,x_2,\dots,x_m\in X:\ \left(x_i\in D_i,\ \forall i=1,2,\dots,m \right) \bigwedge\left( \rho\left( x_i,x_0\right) <\frac{1}{i},\ \forall i=1,2,\dots,m\right).
			\end{gather}	
			We will prove now, that $ (\ref{inductive_constr}) $ is true for $ m+1. $ \rev{In particular,} we will prove that 
			\begin{gather}
\begin{aligned}
 &\exists x_1,\ldots,x_m,x_{m+1}\in X:\\
 &\quad\left(x_i\in D_i,\ \forall i=1,\ldots,m,m+1\right)
 \ \bigwedge\
 \left(\rho(x_i,x_0)<\frac1i,\ \forall i=1,\ldots,m,m+1\right).
 \end{aligned}
			\end{gather}	
			From the inductive step, it is sufficient to prove the existence of a point $ x_{m+1}\in X $ such that, $ x_{m+1}\in D_{m+1} $ and $ \rho\left( x_{m+1},x_0\right) <\frac{1}{m+1}. $ Indeed, since $ D_{m+1} $ is dense in $ X, $ for $ \epsilon=\frac{1}{m+1}, $ it holds that $  B_{\rho}\left(x_0,\frac{1}{m+1} \right) \cap D_{m+1}\neq\emptyset. $ Let $ x_{m+1} $ be a point in  $ B_{\rho}\left(x_0,\frac{1}{m+1} \right) \cap D_{m+1} $. Thus, $ x_{m+1}\in D_{m+1} $ and $ \rho\left(x_{m+1},x_0 \right)<\frac{1}{m+1}.  $
		\end{proof}
		\rev{At stage $m+1$, retain the points already chosen and select $x_{m+1}$ from the indicated nonempty intersection. Making these successive choices for all $m$ (equivalently, using countable choice for the intersections),} we conclude that there exists a sequence $ (x_n)_{n\in\N}\subset X $ such that $ x_n\in D_n $ and $ \rho(x_n,x_0)<\frac{1}{n},\ \forall n\in\N. $ \rev{It follows that we} conclude that $ x_n\xrightarrow{\rho}x_0. $  With these requirements for the sequence $ (x_n)_{n\in\N} $, \rev{we obtain} from Lemma \ref{fundamental_1} that $ x_0\in\rev{\overline{D_0}}. $ The last conclusion, \rev{contradicts} our assumption that $ x_0\in X\setminus\rev{\overline{D_0}}. $ Consequently, $ D_0 $ is dense in $ X. $
	\end{proof}
	\begin{example}
			We set $X:=[0,1]\times[0,1]$ with the restricted \rev{Euclidean} metric $\rho_2|_X$, and define the following sequence $\left(D_n \right)_{\rev{n\ge 2}} $ of sets 
			\begin{gather}
				D_n:=\left( \Q^2\cap[0,1]^2\right) \setminus\left\lbrace\left(\frac{1}{n},\frac{1}{n} \right)  \right\rbrace=D\setminus\{z_n\},\ n\geq 2, \nonumber\\
				\text{where},\ D:=\Q^2\cap[0,1]^2\ \text{and}\ z_n:=\left(\frac{1}{n},\frac{1}{n} \right),\ n\geq 2.
			\end{gather}
		We observe that for all $n\in\N_{\geq 2}$ it holds, $D_n\in \mathcal{K}_{\rho_2|_X}(X)$. Moreover, each $D_n$ is $\rho_2|_X-$dense in $X$.\rev{ Every relative neighborhood in $[0,1]^2$ contains a product of two nonempty open intervals lying in the square, and this product contains infinitely many rational pairs. At least one such pair remains after $z_n$ is removed. In particular $z_n\in\overline{D\setminus\{z_n\}}^{(\rho_2)}$, so $D$ and $D\setminus\{z_n\}$ have the same Euclidean closure. Hence}
		\begin{align}
			\overline{D_n}^{\left(\rho_2|_X \right) }=\overline{D_n}^{\left(\rho_2 \right) }\cap X&=\overline{D\setminus\{z_n\}}^{\left(\rho_2 \right) }\cap X\nonumber\\
&\rev{=\overline D^{(\rho_2)}\cap X}\nonumber\\
&\rev{=[0,1]^2\cap X=X.}
		\end{align}
		Next, we claim that $D_n\xrightarrow{d_H^{\left({\rho_2|_X} \right) }}D_0:=\Q^2\cap[0,1]^2$. First we study the distance from points of $D_n$ to $D_0$. For \rev{a fixed} $\rev{n\ge2},$ we take \rev{an arbitrary} $x\in D_n$. \rev{Since} $D_n\subset D_0,$ it follows that $dist_{\rho_2|_X}\left(x,D_0 \right)=0. $ \rev{Since} $x\in D_n$ \rev{was arbitrary}ly selected and $\rev{n\ge2}$ was \rev{an arbitrary fixed natural number}, \rev{we obtain}, $\sup_{z\in D_n} dist_{\rho_2|_X}\rev{\left(z,D_0 \right)}=0,\ \forall \rev{n\ge2}. $ Next, we study the distance from points of $D_0$ to $D_n. $ We take any $z\in D_0$ and we fix a natural number $ \rev{n\ge2} $ \rev{arbitrarily}. We distinguish the following cases:
		\begin{itemize}
			\item Case: $z\neq \left( \frac{1}{n},\frac{1}{n}\right)$. In this case, we infer that $z\in D_n\rev{.}$ Therefore, $dist_{\rho_2|_X}\left(z,D_n \right)=0\rev{.} $
			\item Case: $z=\left(\frac{1}{n},\frac{1}{n} \right) $. From the fact that the set $D_{n}$ is $\rho_2-$dense in $X=[0,1]^2,$ we can approximate the \rev{point $z$} with a sequence $\left(r_i \right)_{i\in\N}\subset D_{n}. $ Hence, $dist_{\rho_2|_X}\rev{(z,D_n)}\leq \rho_2\left(r_i,z \right)\xrightarrow{i\to\infty}0.  $ From the last, we obtain $dist_{\rho_2|_X}\rev{(z,D_n)}=0. $ 
		\end{itemize}
		Consequently, $\sup_{x\in D_0}dist_{\rho_2|_X}\rev{(x,D_n)}=0,\ \forall \rev{n\ge2} $. From the above analysis, \rev{we obtain} that $d_H^{\left({\rho_2|_X} \right) }\left(D_n,D_0 \right)=0,\ \forall \rev{n\ge2}, $ thus, we finally obtain $D_n\xrightarrow{d_H^{\left({\rho_2|_X} \right) }}D_0.$ \rev{It follows that} $D_0$ is $\rho_2|_X-$dense in $X.$

	\end{example}
	
	\begin{corollary}(\textit{$ d_H- $convergence and separability})\label{main_cor_1}
		Let $ (X,\rho) $ be a metric space and $ (D_n)_{n\in\N}\subset\mathcal{K}_{\rho}(X) $ be a sequence of $\rho-$\emph{separable} sets in $ X $ such that $ D_n\xrightarrow{d^{\left(\rho \right) }_H}D_0\in\mathcal{K}_{\rho}(X). $ Then, $ D_0 $ is $\rho-$\emph{separable} in $ X. $
	\end{corollary}
	\begin{proof}
		\rev{Since each $D_n$ is separable} in $ X $, from a known result\footnote{Let $ (X,\rho) $ be a metric space and $ D_n\subset X$ \rev{for $n\in\N$. If $(D_n)$ is a sequence} of $\rho-$separable sets in $X$, then $ \bigcup_{n\in\N}D_n $ is $\rho-$separable in $ X. $} of metric spaces theory, \rev{we obtain} that $ \bigcup_{n\in\N} D_n $ is $\rho-$separable in $ X. $ \rev{It follows that} \rev{we obtain that} $ \overline{\bigcup_{n\in\N}D_n}^{\left(\rho \right) } $ is $\rho-$separable in $ X. $ Now from $ d^{\left(\rho \right) }_H-$\rev{convergence} of $ (D_n)_{n\in\N} $ and Lemma \ref{fundamental_2}, \rev{we obtain} that $ D_0\subset \overline{\bigcup_{n\in\N}D_n}^{\left(\rho \right) }. $ \rev{In a separable metric space the balls with rational radii centered at members of a countable dense set form a countable base. Intersecting this base with $D_0$ gives a countable base for $D_0$. Choosing one point from each nonempty member gives a countable dense subset. Hence} $ D_0 $ is $\rho-$separable in $ X. $
	\end{proof}
	\begin{example}
			We set $X:=l^{\infty}(\N)$ with the metric $\rho_{\infty}(x,y):=\sup_{i\in\N}\abs{x_i-y_i}$, where $x=\left(x_i \right)_{i\in\N}\in l^{\infty}(\N),\ y=\left(y_i \right)_{i\in\N}\in l^{\infty}(\N) $. Next, we define
			\begin{gather}
				D_n:=\left\lbrace \left( \frac{k}{m},0,0,\dots\right):\ m=1,2,\dots,n,\ k=0,1,\dots,m  \right\rbrace,\ n\in\N, 
			\end{gather}
		where, $\left( D_n\right)_{n\in\N}\subset\mathcal{K}_{\rho_{\infty}}(X). $ Moreover, we observe that for each $n\in\N$, the set $D_n$ \rev{is a finite subset} of $X$, therefore $D_n$ is $\rho_{\infty}-$separable in $X$. Next, we claim that $D_n\xrightarrow{d_H^{\left( \rho_{\infty}\right) }} D_0:=\left\lbrace \left(t,0,0,\dots\right) :\ t\in[0,1] \right\rbrace\in \mathcal{K}_{\rho_{\infty}}(X). $ First, we study the distance from points of $D_n$ to $D_0.$ For \rev{a fixed} $n\in\N$, we take \rev{an arbitrary} $z\in D_n$. Hence $z=\left(\frac{k}{m},0,0\dots \right) $ with $1\leq m\leq n$ and $0\leq k\leq m.$ Its first coordinate lies in $[0,1]$, and all other coordinates are zero. \rev{It follows that we} obtain that $z\in D_0,$ therefore, $dist_{\rho_{\infty}}\left( z,D_0\right)=0. $ Since $z\in D_n$ \rev{was arbitrari}ly selected and $n\in\N$ was \rev{an arbitrary fixed natural number}, \rev{we obtain} $\sup_{x\in D_n}dist_{\rho_{\infty}}\left(x,D_0 \right)=0,\ \forall n\in\N. $ Next, we study the distance from points of $D_0$ to $D_n$. We take any $z\in D_0,$ so $z=\left(t,0,\dots \right) $ with $t\in[0,1].$ For any $a\in D_n$ we have that 
		\begin{gather}
			\rho_{\infty}(z,a)=\max\left\lbrace \abs{t-a_1},0,\dots \right\rbrace=\abs{t-a_1}\nonumber
		\end{gather}
		where $a_1\in S_n:=\left\lbrace \frac{k}{m}:\ m=1,2,\dots,n,\ k=0,1,\dots,m \right\rbrace $. Therefore, we infer that
		\begin{gather}\label{aux_dist_S_n}
			dist_{\rho_{\infty}}\left(z,D_n \right)=dist_{\rho_{\abs{\cdot}}}\left(t,S_n \right)=\min\left\lbrace \abs{t-s}:\ s\in S_n \right\rbrace.   
		\end{gather}
		For the real number $t\in[0,1]$, \rev{take $k_t=\min\{\lfloor nt\rfloor,n-1\}\in\{0,\ldots,n-1\}$. This also gives $k_t=n-1$ when $t=1$, and hence} $S_n\ni\frac{k_t}{n}\leq t\leq \frac{k_t+1}{n}\in S_n.$ From $(\ref{aux_dist_S_n})$, \rev{we conclude that} 
		\begin{gather}
			dist_{\rho_{\infty}}\left(z,D_n \right)\leq\min \left\lbrace t-\frac{k_t}{n}, \frac{k_t+1}{n}-t\right\rbrace\leq\frac{1}{2}\left(\frac{k_t+1}{n}-\frac{k_t}{n} \right)=\frac{1}{2n}.\nonumber 
		\end{gather}
		From the above analysis, we infer that $\sup_{x\in D_0}dist_{\rho_{\infty}} \left(x,D_n\right)\leq\frac{1}{2n},\ \forall n\in\N. $ Consequently, $d_H^{\left( \rho_{\infty}\right) }\left(D_n,D_0 \right)=\max\bigl\{\sup_{x\in D_n}dist_{\rho_{\infty}}\left(x,D_0 \right),\allowbreak\ \sup_{x\in D_0}dist_{\rho_{\infty}} \left(x,D_n \right)\bigr\}=\sup_{x\in D_0}dist_{\rho_{\infty}} \left(x,D_n \right)\leq\frac{1}{2n}\xrightarrow{n\to\infty}0.  $ \rev{That is,} $D_n\xrightarrow{d_H^{\left(\rho_{\infty} \right) }}D_0.$

		Finally, we see that $D_0$ is $\rho_{\infty}-$separable in $X.$ Indeed, let us define the continuous surjective map $f:[0,1]\to D_0$, with $f(t):=\left(t,0,0,\dots \right)\in D_0,\ \forall t\in[0,1] $. \rev{Since} $[0,1]$ is a compact subset of $\left( \R,\rho_{\abs{\cdot}}\right) $, it follows that $[0,1]$ is $\rho_{\abs{\cdot}}-$separable in $\R$. At the same time, we know \rev{that} the property of separability is preserved under continuous maps. Consequently, $D_0=f\left([0,1] \right) $ is $\rho_{\infty}-$separable in $X$.

	\end{example}
	\begin{corollary}(\textit{$ d_H-$convergence and total boundedness})\label{main_cor_2}
		Let $ (X,\rho) $ be a metric space and $ (D_n)_{n\in\N}\subset\mathcal{K}_{\rho}(X) $ such that $ D_n\xrightarrow{d^{\left(\rho \right) }_H}D_0\in\mathcal{K}_{\rho}(X) $ and $ \bigcup_{n\in\N}D_n $ be $\rho-$\emph{totally bounded} in $ X. $ Then, $ D_0 $ is $\rho-$\emph{totally bounded} in $ X. $
	\end{corollary}
	\begin{proof}
		From $ d_H-$convergence and by the Lemma \ref{fundamental_2}, \rev{we obtain} that $ D_0\subset\overline{\bigcup_{n\in\N}D_n}^{\left(\rho \right) }. $ \rev{Since} from the assumption that $ \bigcup_{n\in\N}D_n $ is $\rho-$totally bounded in $ X $, we obtain that the closure $ \overline{\bigcup_{n\in\N}D_n}^{\left(\rho \right) }  $ remains totally bounded in $ X. $ From the fact that the property of total boundedness is hereditary, we conclude that $ D_0 $ is $\rho-$totally bounded in $ X. $
	\end{proof}
	\begin{example}
		We set $X:=\R $ with the \rev{Euclidean} metric $\rho_{\abs{\cdot}}$. Next we define
		\begin{gather}
			D_n:=\left[0,\frac{1}{n} \right]\cup \left[1-\frac{1}{n},1 \right],\ n\in\N.
		\end{gather}
		It is \rev{clear} that $\bigcup_{n=1}^{\infty}D_n=[0,1]$ is $\rho_{\abs{\cdot}}-$totally bounded. Furthermore, $D_n\xrightarrow{d_H^{\left( \rho_{\abs{\cdot}}\right) }}D_0:=\left\lbrace 0,1\right\rbrace $, since  $d_H^{\left( \rho_{\abs{\cdot}}\right) }\left(D_n,D_0 \right)\leq \frac{1}{n}\xrightarrow{n\to\infty}0. $ As we can see, $D_0$ is totally bounded in $\left(X,\rho_{\abs{\cdot}} \right). $

	\end{example}
	\begin{corollary}(\textit{$ d_H-$convergence and completeness})\label{main_cor_3}
		Let $ (X,\rho) $ be a metric space and $ (D_n)_{n\in\N}\subset\mathcal{K}_{\rho}(X) $ such that $ D_n\xrightarrow{d^{\left(\rho \right) }_H}D_0\in\mathcal{K}_{\rho}(X)  $. If $ \bigcup_{n\in\N}D_n $ is $\rho-$\emph{complete} in $ X $ and $ D_0 $ \rev{is} $\rho-$\emph{closed} in $ X, $ then $ D_0 $ is $\rho-$\emph{complete} in $ X. $
	\end{corollary}
	\begin{proof}
		Since $ D_n\xrightarrow{d^{\left(\rho \right) }_H}D_0, $ from Lemma \ref{fundamental_2}, \rev{it follows that} $ D_0\subset \overline{\bigcup_{n\in\N} D_n}^{\left(\rho \right) }. $ Moreover, from the assumption, $ \bigcup_{n\in\N}D_n $ is $\rho-$complete, therefore, is $\rho-$closed in $ X, $ i.e., $ \overline{\bigcup_{n\in\N} D_n}^{\left(\rho \right) }=\bigcup_{n\in\N}D_n. $ Thus, $ D_0\subset \bigcup_{n\in\N}D_n. $ Consequently, since $ D_0 $ is $\rho-$closed in $ X, $ it will be $\rho-$closed in the complete metric subspace $ \left(\bigcup_{n\in\N}D_n,\rho \right).  $ Using now the classical fact that, closed subsets of complete metric spaces, remain complete, we conclude that $ D_0 $ is $\rho-$complete set in $ X. $
	\end{proof}
	\begin{example}
		We set $X:=\left( 0,1\right) $ with the \rev{Euclidean} metric $\rho_{\abs{\cdot}}$. Next we define
		\begin{gather}
			D_n:=\left[\frac{1}{3},\frac{2}{3} \right]\cup \left\lbrace \frac{1}{3}-\frac{1}{n} \right\rbrace,\ n\geq 4.  
		\end{gather}
		We observe that $\bigcup_{n\geq 4}D_n=\left[\frac{1}{3},\frac{2}{3} \right]\cup\left( \bigcup_{n\geq 4}\left\lbrace \frac{1}{3}-\frac{1}{n} \right\rbrace \right) $ is closed in $\left(\R,\rho_{\abs{\cdot}} \right), $ therefore complete in $\left(\R,\rho_{\abs{\cdot}} \right). $ \rev{It follows that we} infer also that $ \bigcup_{n\geq 4}D_n $ is complete in $\left( X,\rho_{\abs{\cdot}}\right). $ Moreover, we have that $D_n\xrightarrow{d_H^{\left( \rho_{\abs{\cdot}}\right) }} D_0:=\left[\frac{1}{3},\frac{2}{3} \right],  $ since $ d_H^{\left( \rho_{\abs{\cdot}}\right)}\left(D_n,D_0 \right)=\frac{1}{n}\xrightarrow{n\to\infty}0. $ As we can see, $D_0$ is complete in $\left(X,\rho_{\abs{\cdot}} \right). $
		
	\end{example}
	\begin{corollary}(\textit{$ d_H-$convergence and compactness})\label{main_cor_4}
		Let $ (X,\rho) $ be a metric space and $ (D_n)_{n\in\N}\subset\mathcal{K}_{\rho}(X) $ such that $ D_n\xrightarrow{d^{\left(\rho \right) }_H}D_0\in\mathcal{K}_{\rho}(X)  $. If $ \bigcup_{n\in\N}D_n $ is $\rho-$\emph{compact} in $ X $ and $ D_0 $ \rev{is} $\rho-$\emph{closed} in $ X, $ then $ D_0 $ is $\rho-$\emph{compact} in $ X. $
	\end{corollary}
	\begin{proof}
		Since $ D_n\xrightarrow{d^{\left(\rho \right) }_H}D_0, $ from Lemma \ref{fundamental_2}, \rev{it follows that}  $  D_0\subset \overline{\bigcup_{n\in\N} D_n}^{\left(\rho \right) }. $ Moreover, from the assumption, $ \bigcup_{n\in\N}D_n $ is $\rho-$compact, therefore, is closed in $ X, $ i.e., $ \overline{\bigcup_{n\in\N} D_n}^{\left(\rho \right) }=\bigcup_{n\in\N}D_n. $ Thus, $ D_0\subset \bigcup_{n\in\N}D_n. $ Consequently, since $ D_0 $ is $\rho-$closed in $ X, $ it will be closed in the compact metric subspace $ \left(\bigcup_{n\in\N}D_n,\rho \right).  $ Using now the classical fact that, closed subsets of compact metric spaces, remain compact, we conclude that $ D_0 $ is $\rho-$compact set in $ X. $
	\end{proof}
	\begin{example}
		We set $X:=\R $ with the \rev{Euclidean} metric $\rho_{\abs{\cdot}}$. Next we define
		\begin{gather}
			D_n:=[0,1]\cup \left\lbrace 1+\frac{1}{n} \right\rbrace,\ n\in\N.  
		\end{gather}
		We observe that $\bigcup_{n\in\N} D_n=[0,1]\cup \left(\bigcup_{n\in\N}\left\lbrace 1+\frac{1}{n}\right\rbrace  \right) $ is $\rho_{\abs{\cdot}}-$ compact set, since $\bigcup_{n\in\N} D_n$ is $\rho_{\abs{\cdot}}-$closed and $\rho_{\abs{\cdot}}-$bounded in $X$. Furthermore, $D_n\xrightarrow{d_H^{\left(\rho_{\abs{\cdot}} \right) }}D_0:=[0,1]$, \rev{since} $d_H^{\left(\rho_{\abs{\cdot}} \right)}\left(D_n,D_0 \right)=\frac{1}{n}\xrightarrow{n\to\infty}0.  $ As we can see, $D_0$ is compact in $ \left( X,\rho_{\abs{\cdot}}\right). $

	\end{example}
	\begin{corollary}(\textit{$ d_H-$convergence and nowhere-density})\label{main_cor_5}
		Let $ (X,\rho) $ be a metric space and $ (D_n)_{n\in\N}\subset\mathcal{K}_{\rho}(X) $ such that $ D_n\xrightarrow{d^{\left( \rho\right) }_H}D_0\in\mathcal{K}_{\rho}(X)  $ and $ \bigcup_{n\in\N}D_n $ is $\rho-$\emph{nowhere-dense} in $ X. $ Then, $ D_0 $ is $\rho-$\emph{nowhere-dense} in $ X. $
	\end{corollary}
	\begin{proof}
		Since $ D_n\xrightarrow{d^{\left(\rho \right) }_H}D_0, $ from Lemma \ref{fundamental_2}, \rev{it follows that}  $  D_0\subset \overline{\bigcup_{n\in\N} D_n}. $ Then, the following implications hold
		\begin{gather}
			\rev{\overline{D_0}^{(\rho)}}\subset \overline{\overline{\bigcup_{n\in\N} D_n}^{\left(\rho \right) }}^{\left(\rho \right) }=\overline{\bigcup_{n\in\N} D_n}^{\left(\rho \right) }\nonumber\\
			\Rightarrow\ int\left(\rev{\overline{D_0}^{(\rho)}} \right) ^{\left( \rho\right) }\subset int\left(\overline{\bigcup_{n\in\N} D_n}^{\left(\rho \right) } \right) ^{\left( \rho\right) }.
		\end{gather}
		From the assumption,  $ \bigcup_{n\in\N}D_n $ is $\rho-$\emph{nowhere-dense} in $ X. $ Thus, $  int\left(\overline{\bigcup_{n\in\N} D_n}^{\left(\rho \right) } \right) ^{\left( \rho\right) }=\emptyset. $ Therefore, we conclude that $ int\left(\rev{\overline{D_0}^{(\rho)}} \right) ^{\left( \rho\right) }=\emptyset. $
	\end{proof}
	\begin{example}
			We set $\rev{X:=\R^2 }$ with the \rev{Euclidean} metric $\rho_2$. Next we define
			\begin{gather}
				D_n:=\left\lbrace \left( \frac{1}{n},y\right) :\ y\in[0,1] \right\rbrace,\ n\in\N.
			\end{gather}
		We observe that,
		\begin{gather}
			\bigcup_{n\in\N}D_n=\left\lbrace \left(\frac{1}{n},y \right):\ n\in\N, y\in[0,1] \right\rbrace\nonumber\\
			\overline{\bigcup_{n\in\N}D_n}^{\left(\rho_2 \right) }=\left( \bigcup_{n\in\N}D_n\right) \cup \left\lbrace (0,y): y\in[0,1] \right\rbrace,
		\end{gather} 
		\rev{whose projection on the first axis is $\{0\}\cup\{1/n:n\in\N\}$. This countable set contains no interval of positive length. The projection of any open plane ball contains such an interval, so} $int_{\rho_2}\left( \overline{\bigcup_{n\in\N}D_n}^{\left(\rho_2 \right) }\right)=\emptyset.  $ \rev{That is,} $\bigcup_{n\in\N}D_n $ is $\rho_2-$nowhere dense in $X$. Furthermore, $D_n\xrightarrow{d_H^{\left(\rho_2 \right) }}D_0:=\left\lbrace(0,y):\ y\in [0,1] \right\rbrace $, since $d_H^{\left(\rho_2 \right) }\left( D_n,D_0\right)=\frac{1}{n}\xrightarrow{n\to\infty}0. $
	\end{example}
		In the sequel, we prove a series of propositions, that give answers to the previous questions \rev{(i)--(iii)} we set. 
	\begin{lemma}\label{basic_d_hlemma}
		Let $\left(X,\tilde{d} \right) $ be a metric space and $\left(X,d_s \right)_{s\in S} $ be an increasing family of metric spaces such that $d_s\xrightarrow{\text{pw.}}\tilde{d}$ on $X$. Then the following hold:
		\begin{itemize}
			\item [(i)] \rev{The family} $\left(\mathcal{K}_{d_{s}}(X) \right)_{s\in S} $ is decreasing and $\mathcal{K}_{d_{s}}(X)\subset\mathcal{K}_{\tilde{d}}(X),\ \forall s\in S.$
			\item [(ii)] If $\left( D_n\right)_{n\in\N}\subset\mathcal{K}_{d_{s^*}}(X) $ and $D_0\in\mathcal{K}_{d_{s^*}}(X) $  such that, $D_n\xrightarrow{d_H^{\left(d_{s^*} \right) }}D_0$ for some $s^*\in S$, then $D_n\xrightarrow{d_H^{\left(\tilde{d} \right) }}D_0. $
		\end{itemize}
	\end{lemma}
	\begin{proof}
		\begin{itemize}
			\item[(i)] Let $s_1,s_2\in S$ with $s_1<s_2.$ We will prove that $\mathcal{K}_{d_{s_2}}(X)\subset\mathcal{K}_{d_{s_1}}(X).$ Indeed, let $A\in \mathcal{K}_{d_{s_2}}(X)$. \rev{That is,} $A$ is non-empty $d_{s_2}-$bounded subset of $X$. Therefore, there exists $x_0\in X$ and $r>0$ such that $A\subset B_{d_{s_2}}\left(x_0,r \right). $ From the fact that $\left(d_s \right)_{s\in S}  $ is an increasing family of metrics, we obtain that $d_{s_1}(x,y)\leq d_{s_2}(x,y),\ \forall x,y\in X$. Therefore, \rev{we obtain} the inclusion $ A\subset B_{d_{s_2}}\left(x_0,r \right)\subset B_{d_{s_1}}\left(x_0,r \right). $ From the last, we infer that $A$ is $ d_{s_1}-$bounded subset of $X.$ From the previous analysis, we conclude that $\mathcal{K}_{d_{s_2}}(X)\subset\mathcal{K}_{d_{s_1}}(X)$, and as a result \rev{we obtain} that \rev{the family} $\left(\mathcal{K}_{d_{s}}(X) \right)_{s\in S} $ is decreasing. Furthermore, from the assumption that $\left(d_s \right)_{s\in S} $ is \rev{increasing}, we obtain that $\tilde{d}(x,y)\leq d_s(x,y),\ \forall x,y\in X.$ Following a similar procedure as we did before, \rev{we obtain} the inclusion $\mathcal{K}_{d_s}(X)\subset\mathcal{K}_{\tilde{d}}(X), \forall s\in S.$ (Or \rev{using Proposition} \ref{dist_prop_2}).
			\item[(ii)] Let $\left( D_n\right)_{n\in\N}\subset\mathcal{K}_{d_{s^*}}(X) $ and $D_0\in\mathcal{K}_{d_{s^*}}(X) $. From $(i)$, we have $\left( D_n\right)_{n\in\N}\subset\mathcal{K}_{\tilde{d}}(X) $ and $D_0\in\mathcal{K}_{\tilde{d}}(X). $ Using the assumption, \rev{we obtain} that $\tilde{d}(x,y)\leq d_{s^*}(x,y),\ \forall x,y\in X$. Therefore, for all $n\in\N,$ and for all $x\in D_n, y\in D_0$  we obtain
			\begin{gather}
			dist_{\tilde{d}}\left(x,D_0 \right)	\leq dist_{d_{s^*}}\left(x,D_0 \right)\nonumber\\
			dist_{\tilde{d}}\rev{(y,D_n)}	\leq dist_{d_{s^*}}\rev{(y,D_n)}\nonumber,
			\end{gather}
			from which we infer that
			\begin{gather}\label{ineq_hauss_1}
				d_H^{\left(\tilde{d} \right) }\left( D_n,D_0\right)\leq d_H^{\left(d_{s^*} \right) }\left( D_n,D_0\right).
			\end{gather}
			Using the assumption that $D_n\xrightarrow{d_H^{\left(d_{s^*} \right) }}D_0$, from $(\ref{ineq_hauss_1})$, \rev{we obtain} that $D_n\xrightarrow{d_H^{\left(\tilde{d} \right) }}D_0.$
		\end{itemize}

	\end{proof}
		\begin{prop}\label{Prop_density}
			Let $\left(X,\tilde{d} \right) $ be a metric space and $\left(X,d_s \right)_{s\in S} $ be an increasing family of metric spaces such that $d_s\xrightarrow{\text{pw.}}\tilde{d}$ on $X$. Let $\left( D_n\right)_{n\in\N}\subset\mathcal{K}_{d_{s^*}}(X) $ be a sequence of $d_{s^*}-$dense subsets of $X$, for some $s^*\in S$, such that $D_n\xrightarrow{d^{\left(d_{s^*} \right) }_H}D_0\in\mathcal{K}_{d_{s^*}}(X)$. Then, $D_0$ is $\tilde{d}-$dense subset of $X.$
		\end{prop}
		\begin{proof}
		\rev{Applying Lemma} \ref{basic_d_hlemma}, we obtain that $D_n\xrightarrow{d_H^{\left(\tilde{d} \right) }}D_0\in\mathcal{K}_{\tilde{d}}(X). $ From Proposition \ref{sp_1_1} \rev{we obtain} that $D_n$ is $\tilde{d}-$dense in $X$ for every $n\in\N.$ Finally, \rev{applying Theorem} \ref{main_theo_1}, we infer that $D_0$ is $\tilde{d}-$dense subset of $X.$
		\end{proof}
		\begin{example}
			Let $X:=\left\lbrace f\in C^1\left[0,1 \right]:\ \norm{f}_{C^1}\leq 1  \right\rbrace $ be the closed unit ball \rev{in the space of real-valued continuously differentiable functions}, equipped with the norm
			\begin{gather}
				\norm{f}_{C^1}:=\sup_{x\in[0,1]}\abs{f(x)}+\sup_{x\in[0,1]}\abs{f'(x)}=\norm{f}_{\infty}+\norm{f'}_{\infty}.\nonumber
			\end{gather}
			Next, we define the following family of metrics $\left(d_s \right)_{s\in S} $, where $S:=\left( 0,1\right], $
			\begin{gather}
				d_s\left(f,g \right):=\norm{f-g}_{\infty}+s\norm{f-g}_{C^1},\ f,g\in X.\nonumber 
			\end{gather}
			We observe that $\left(d_s \right)_{s\in S} $ is an increasing family of metrics that converges pointwise to the metric $\tilde{d}:=\rho_{\norm{\cdot}_{\infty}}$. Moreover, for $s=1$, the $d_1$ metric is Lipschitz equivalent to the $C^1$ metric $\rho_{\norm{\cdot}_{C^1}}.$ $\left( \text{In particular,}\ \rho_{\norm{\cdot}_{C^1}}\left(f,g \right)\leq d_1\left(f,g \right)\leq 2\ \rho_{\norm{\cdot}_{C^1}}\left( f,g\right),\ \forall f,g\in X  \right) $. Next, we consider the following sequence of sets $\left( D_n\right)_{n\in\N}$ \rev{by} $D_n:=K\cup \left\lbrace q_n \right\rbrace,\ n\in\N $, where
			\begin{gather}
				K:=\left\lbrace p\in X:\ p\ \text{\rev{is a polynomial} with rational coefficients} \right\rbrace\nonumber
			\end{gather}
			 and $q_n(x):=\frac{\sqrt{2}}{n+4}x,\ n\in\N. $ \rev{Here $\|q_n\|_{C^1}=2\sqrt{2}/(n+4)<1$, so $q_n\in X$. Also $d_1(f,g)\le2\|f-g\|_{C^1}\le4$ on $X$, so all the nonempty sets under consideration are $d_1$-bounded.} Since $K$ is $\rho_{\norm{\cdot}_{C^1}}-$dense\footnote{We prove that $K$ is $\rho_{\norm{\cdot}_{C^1}}-$dense in $X$. First, we define the following set 
			 \begin{gather}
			 V:=\left\lbrace p|\ p\ \rev{\text{has rational coefficients and is a polynomial on}}\ [0,1] \right\rbrace\subset C^1[0,1]. 
			 	\end{gather}
		 	\rev{To prove $V$ dense in $C^1[0,1]$, fix $f\in C^1[0,1]$ and $\tau>0$. By the Weierstrass approximation theorem applied to $f'$, choose a real polynomial $r(x)=\sum_{j=0}^{m}b_jx^j$ with $\|r-f'\|_\infty<\tau/6$. Choose $a_j\in\Q$ with $\sum_{j=0}^{m}|a_j-b_j|<\tau/6$. For $q(x)=\sum a_jx^j$, the bound $|x|\le1$ gives $\|q-f'\|_\infty<\tau/3$. Choose $a\in\Q$ with $|a-f(0)|<\tau/3$ and put $p(x)=a+\int_0^x q(t)\,dt$. The coefficients of $p$ are rational. The fundamental theorem of calculus gives $\|p-f\|_\infty\le |a-f(0)|+\|q-f'\|_\infty<2\tau/3$. Since $\|p'-f'\|_\infty<\tau/3$, we have $\|p-f\|_{C^1}<\tau$.} Next, we define the set $U:=B_{\rho_{\norm{\cdot}_{C^1}}}\left( 0,1\right)\subset C^1[0,1]. $ We claim now that $V\cap U$ is $\rho_{\norm{\cdot}_{C^1}}- $dense in $U$. Indeed, let $f\in U$ be \rev{chosen arbitrarily} and $\epsilon>0$. We distinguish the following cases for the $\epsilon$.
		 	\begin{itemize}
		 		\item $0<\epsilon< 1-\norm{f}_{C^1}$. Since $V$ is $\rho_{\norm{\cdot}_{C^1}}-$dense in $C^1[0,1]$, there exists $v_{\epsilon}\in V$ such that $\norm{f-v_{\epsilon}}_{C^1}<\epsilon$. We then notice that
		 		\begin{gather}
		 			\norm{v_{\epsilon}}_{C^1}=\norm{\left( v_{\epsilon}-f\right)+f }_{C^1}\leq\norm{f-v_{\epsilon}}_{C^1}+\norm{f}_{C^1}<\epsilon+\norm{f}_{C^1}<\left( 1-\norm{f}_{C^1}\right) +\norm{f}_{C^1}=1\nonumber
		 		\end{gather}
		 		Thus, $v_{\epsilon}\in V\cap U$.
		 		\item $\epsilon\geq 1-\norm{f}_{C^1}$. In this case, again using the  $\rho_{\norm{\cdot}_{C^1}}-$density of $V$ in $C^1[0,1]$, we extract $v_{\epsilon}\in V$ such that $\norm{f-v_{\epsilon}}_{C^1}<\epsilon_0\rev{:=1-\norm f_{C^1}\le\epsilon}$. Similarly, we have $\norm{v_{\epsilon}}_{C^1}\leq\norm{f-v_{\epsilon}}_{C^1}+\norm{f}_{C^1}<\epsilon_0+\norm{f}_{C^1}=1$. Thus,  $v_{\epsilon}\in V\cap U$. 
		 	\end{itemize}
		 	From the above, \rev{we obtain} that $V\cap U$ is $\rho_{\norm{\cdot}_{C^1}}- $dense in $U$. Finally, we claim that $K$ is $\rho_{\norm{\cdot}_{C^1}}-$dense in $X$. \rev{Indeed, let} $f\in X$ be \rev{chosen arbitrarily} and $\epsilon>0$. If $f\in U\subset X$, then from  $\rho_{\norm{\cdot}_{C^1}}- $density of $V\cap U$ in $U$, there exists $v_{\epsilon}\in V\cap U\subset K$ such that $\norm{f-v_{\epsilon}}_{C^1}<\epsilon.$ \rev{If instead} $\norm{f}_{C^1}=1$, we consider $f_n:=\left( 1-\frac{1}{n}\right)f,\ n\in\N. $ It is clear that $\norm{f_n}_{C^1}<1,\ \forall n\in\N$ (i.e., $f_n\in U,\ \forall n\in\N$) and $\rev{\|f_n-f\|_{C^1}=\|f\|_{C^1}/n=1/n\to0}$. Then, from $\rho_{\norm{\cdot}_{C^1}}- $density of $V\cap U$ in $U$, for every $n\in\N,$ there exists $v_n\in V\cap U$ such that $\norm{f_n-v_n}_{C^1}<\frac{1}{n}.$ From the last, we obtain
		 	\begin{gather}
		 		\norm{v_n-f}_{C^1}\leq\norm{v_n-f_n}_{C^1}+\norm{f_n-f}_{C^1}\xrightarrow{n\to\infty}0.\nonumber
		 	\end{gather}
		 	Thus, for the $\epsilon>0$ we selected before, there exists, $n_0\in\N$ such that $v_{n_0}\in V\cap U\subset K$ with $\norm{v_{n_0}-f}_{C^1}<\epsilon. $ From the previous analysis, we proved that for every $f\in X$ and every $\epsilon>0$, there exists $v_{\epsilon}\in V\cap U\subset K$ such that $\norm{f-v_{\epsilon}}_{C^1}<\epsilon.$ \rev{That is,} $K$ is $\rho_{\norm{\cdot}_{C^1}}-$dense in $X$.

		 	} in $X$ and $d_1$ is \rev{equivalent to}  $\rho_{\norm{\cdot}_{C^1}}$, we obtain that $K$ is $d_1-$dense in $X$. Thus, for all $n\in\N$, $D_n$ is $d_1-$\rev{dense subset} of $X$. Next, we claim that $D_n\xrightarrow{d_H^{\left(d_1 \right) }}D_0:=K$. Indeed,
			\begin{align}
				d_H^{\left(d_1 \right) }\left( D_n,K\right)&=\max\left(\sup_{x\in D_n}dist_{d_1}(x,K),\sup_{y\in K}dist_{d_1}\left(y,D_n \right)  \right)\nonumber\\
				&=\max\left(dist_{d_1}\left( q_n,K\right), \sup_{y\in K}dist_{d_1}\left(y,D_n \right) \right)\nonumber\\
				&= \max\left(dist_{d_1}\left( q_n,K\right), 0 \right),\ \left( \text{since}\ K\subset D_n\right) \nonumber\\ 
				&=dist_{d_1}\left( q_n,K\right) \leq^{\left( 0\in K\right) }d_1\left(q_n,0 \right)\xrightarrow{n\to\infty}0 
			\end{align}
			since $d_1\sim\rho_{\norm{\cdot}_{C^1}}$ and $q_n\xrightarrow{\rho_{\norm{\cdot}_{C^1}}}0.$ According to Proposition \ref{Prop_density}, the $d_H^{\left(d_1 \right) }-$limit set $D_0$ is $\tilde{d}=\rho_{\norm{\cdot}_{\infty}}-$dense in $X$\rev{. Indeed, $\|h\|_\infty\le\|h\|_{C^1}$, so the approximants constructed above also converge uniformly.}
\rev{Since $q_n\in X$ and $K$ is $d_1$-dense in $X$, $\operatorname{dist}_{d_1}(q_n,K)=0$ for every $n$. Thus the Hausdorff distance in the preceding computation is zero for each $n$.}
		\end{example}
		\begin{prop}
			Let $\left(X,\tilde{d} \right) $ be a metric space and $\left(X,d_s \right)_{s\in S} $ be an increasing family of metric spaces such that $d_s\xrightarrow{\text{pw.}}\tilde{d}$ on $X$.  Let $\left( D_n\right)_{n\in\N}\subset\mathcal{K}_{d_{s^*}}(X) $, for some $s^*\in S$, such that $D_n\xrightarrow{d^{\left(d_{s^*} \right) }_H}D_0\in\mathcal{K}_{d_{s^*}}(X)$. If $\bigcup_{n\in\N}D_n$, is $d_{s^*}-$compact and $D_0$ is $\tilde{d}-$closed, then $D_0$ is $\tilde{d}-$compact.
		\end{prop}
			\begin{proof}
			\rev{Applying Lemma} \ref{basic_d_hlemma}, we obtain that $D_n\xrightarrow{d_H^{\left(\tilde{d} \right) }}D_0\in\mathcal{K}_{\tilde{d}}(X). $ From Proposition \ref{compactness_r_1} \rev{we obtain} that $\bigcup_{n\in\N}D_n$ is $\tilde{d}-$compact. Combining the last with the fact that $D_0$ is $\tilde{d}-$closed, we obtain from Corollary \ref{main_cor_4}, that $D_0$ is $\tilde{d}-$compact.
		\end{proof}
		\begin{example}
			Let $X:=[0,1]$ and we define the following family of metrics $d_s,\ s\in S:=\left( 0,1\right]  $ on $X$,
			\begin{gather}
				d_s\left( x,y\right):=\rev{(1+s)|x-y|},\ x,y\in X,\ s\in S. 
			\end{gather}
			\rev{Since positive multiples of the Euclidean metric are metrics and $\sup_{x,y\in[0,1]}s|x-y|=s$,} $\left(d_s \right)_{s\in S} $ is an increasing family of metrics that converges pointwise to the \rev{Euclidean} metric $\tilde{d}:=\rho_{\abs{\cdot}}$ on $X$. Furthermore, we notice that $d_1$ is Lipschitz \rev{equivalent to} the \rev{Euclidean} metric $\rho_{\abs{\cdot}}.$  \rev{Indeed, on $[0,1]$ we have \[\rho_{|\cdot|}(x,y)\le d_1(x,y)=2\rho_{|\cdot|}(x,y).\]} Next, we define the sequence $\left(D_n\right)_{n\in \N} $ as follows:
			\begin{gather}
				D_n:=\left\lbrace 0,\frac{1}{\lceil\frac{n}{2}\rceil}\right\rbrace \bigcup\begin{cases}
					\left\lbrace\frac{1}{\frac{n}{2}+1} \right\rbrace,\ \text{if}\ n\ \text{is even}\nonumber\\
					\emptyset,\ \text{if}\ n\ \text{is odd},\nonumber 
				\end{cases}
			\end{gather}
			where $\lceil x \rceil $ is \rev{the least integer greater than or equal to $x$.} We observe that for each $n\in\N$, the set $D_n$ is finite, thus $D_n$ is $d_1-$bounded subset of $X$. Moreover, $\cup_{n\in\N}D_n=\{0\}\cup\left\lbrace \frac{1}{k}:\ k\in\N\right\rbrace $ is $\rho_{\abs{\cdot}}-$compact, thus  $d_1-$compact, since $d_1\sim \rho_{\abs{\cdot}} $. Finally, we confirm that  $D_n\xrightarrow{d_H^{\left(\rho_{\abs{\cdot}} \right) }}D_0:=\left\lbrace 0 \right\rbrace $, since $d_H^{\left(\rho_{\abs{\cdot}} \right) }\left( D_n,D_0\right)=\frac{1}{\lceil\frac{n}{2}\rceil}\xrightarrow{n\to\infty}0. $ Consequently, it holds\footnote{\rev{The following assertion holds}: Let $\left(X,\rho_1 \right) $ and $\left(X,\rho_2 \right) $ be two metric spaces, such that \rev{$a\rho_1\le\rho_2\le b\rho_1$ on $X\times X$ for some $a,b>0$}. Then the following hold:
				\begin{itemize}
					\item[(i)] $\mathcal{K}_{\rho_1}(X)=\mathcal{K}_{\rho_2}(X)\equiv\mathcal{K}(X)$.
					\item[(ii)] For any sequence of sets $\left( D_n\right)_{n\in\N} $ in $\mathcal{K}(X)$ and $D_0\in\mathcal{K}(X)$, it holds that $D_n\xrightarrow{d_H^{\left(\rho_1 \right) }}D_0$ if and only if $D_n\xrightarrow{d_H^{\left(\rho_2 \right) }}D_0.$ 
\rev{Indeed, the two comparisons give the same bounded sets. Taking the infimum over the second set in each point-to-set distance, then the supremum over the first set, and repeating in the other direction gives $a\,d_H^{(\rho_1)}(A,B)\le d_H^{(\rho_2)}(A,B)\le b\,d_H^{(\rho_1)}(A,B)$.}
				\end{itemize} } that $D_n\xrightarrow{d_H^{\left(d_1\right) }}D_0 $, since $d_1$ is Lipschitz \rev{equivalent to} $ \rho_{\abs{\cdot}} $. It is clear that $D_0$ is $d_1-$compact in $X$, as a finite subset of $X$.			
\rev{Here $d_1=2\rho_{|\cdot|}$, hence $d_H^{(d_1)}(D_n,D_0)=2/\lceil n/2\rceil$. The singleton $D_0$ is also $\tilde d$-closed and $\tilde d$-compact, as required.}
		\end{example}
			\begin{prop}
			Let $\left(X,\tilde{d} \right) $ be a metric space and $\left(X,d_s \right)_{s\in S} $ be an increasing family of metric spaces such that $d_s\xrightarrow{\text{pw.}}\tilde{d}$ on $X$. If $\left( D_n\right)_{n\in\N}\subset\mathcal{K}_{d_{s^*}}(X) $ is a sequence of $d_{s^*}-$separable subsets of $X$, for some $s^*\in S$, such that $D_n\xrightarrow{d^{\left(d_{s^*} \right) }_H}D_0\in\mathcal{K}_{d_{s^*}}(X)$, then  $D_0$ is $\tilde{d}-$separable subset of $X$.
		\end{prop}
		\begin{proof}
		Let $\left( D_n\right)_{n\in\N}\subset\mathcal{K}_{d_{s^*}}(X) $ be a sequence of $d_{s^*}-$separable subsets of $X$. \rev{That is,} for every $n\in\N$, the metric subspace $ \left(D_n,d_{s^*}|_{D_n} \right) $ is separable. Moreover, from the assumption, \rev{we obtain} that for all $n\in\N$ the family  $\left(d_s|_{D_n} \right)_{s\in S} $ is increasing and pointwise convergent to the metric $\tilde{d}|_{D_n}$. \rev{Applying Corollary} \ref{incr_separability}, we obtain that for all $n\in\N$, the metric spaces $\left( D_n, \tilde{d}|_{D_n}\right) $ are separable. \rev{That is,} for all $n\in\N$ the set $D_n$ is $\tilde{d}-$separable. Furthermore, from Lemma \ref{basic_d_hlemma}, we obtain that $D_n\xrightarrow{d_H^{\left(\tilde{d} \right) }}D_0\in\mathcal{K}_{\tilde{d}}(X). $ Finally, \rev{applying Corollary} \ref{main_cor_1}, \rev{we obtain} that $D_0$ is $\tilde{d}-$separable in $X$.
		\end{proof}
		\begin{example}
			Let $X=\R^2$ and we define the following metrics $d_s,\ s\in S:=\left(0,1 \right] $ on $X$,
			\begin{gather}
				d_s(x,y):=\norm{x-y}_2+s\norm{x-y}_{\infty},\ x,y\in X,\ s\in S\nonumber. 
			\end{gather}
			We notice that $\left(d_s \right)_{s\in S} $ is an increasing family of metrics that converges pointwise to the metric $\tilde{d}:=\rho_{\norm{\cdot}_2}$ on $X.$ Next, we define the following sequence $\left(D_n \right)_{n\in\N} $ of sets
			\begin{gather}
				D_n:=\left\lbrace \left(\frac{k}{n}, 0 \right):\ k=-n,-n+1,\dots,n-1,n \right\rbrace,\ n\in\N.\nonumber 
			\end{gather}
			We notice that for each $n\in\N$, the set $D_n$ is finite, therefore $D_n$ is $d_1-$bounded in $X$. Moreover, as a finite subset of $X$, it is $d_1-$separable in $X$. Also we can verify that $D_n\xrightarrow{d_H^{\left( d_1\right) }}D_0:=[-1,1]\times\left\lbrace 0\right\rbrace $, since $d_H^{\left(d_1 \right) }\left(D_n,D_0 \right)\rev{=\frac{1}{n}}\xrightarrow{n\to\infty}0. $ As we can see, $D_0$ is $\tilde{d}-$separable in $X$.
\rev{On the horizontal axis $d_1((t,0),(u,0))=2|t-u|$. Since $D_n\subset D_0$, the first directed distance is zero. Every point of $[-1,1]$ is within $1/(2n)$ in Euclidean distance of the nearest grid point, and equality holds at the midpoint of each mesh interval. Doubling the distance gives the asserted maximum $1/n$. The rational points of the segment form a countable $\tilde d$-dense subset.}
		\end{example}
		

	\end{document}